\documentclass[11pt]{amsart}
\usepackage{amsmath,amssymb,amsthm}
\usepackage{mathrsfs}
\usepackage{booktabs}
\usepackage[hmargin=0.73in,vmargin=0.65in]{geometry}
\usepackage[colorlinks=true,linkcolor=blue,citecolor=blue,urlcolor=blue]{hyperref}

\makeatletter
\def\thm@space@setup{\thm@preskip=4pt plus 2pt minus 1pt \thm@postskip=\thm@preskip}
\g@addto@macro\normalsize{\setlength\abovedisplayskip{5pt plus 2pt minus 2pt}\setlength\belowdisplayskip{5pt plus 2pt minus 2pt}\setlength\abovedisplayshortskip{2pt plus 2pt}\setlength\belowdisplayshortskip{3pt plus 2pt}}
\renewenvironment{proof}[1][\proofname]{\par\pushQED{\qed}\normalfont\topsep2\p@\@plus2\p@\relax\trivlist\item[\hskip\labelsep\itshape#1\@addpunct{.}]\ignorespaces}{\popQED\endtrivlist\@endpefalse}
\makeatother
\newtheorem{theorem}{Theorem}[section]
\newtheorem{proposition}[theorem]{Proposition}
\newtheorem{lemma}[theorem]{Lemma}
\newtheorem{corollary}[theorem]{Corollary}
\newtheorem{conjecture}[theorem]{Conjecture}
\theoremstyle{definition}
\newtheorem{definition}[theorem]{Definition}
\newtheorem{example}[theorem]{Example}
\theoremstyle{remark}
\newtheorem{remark}[theorem]{Remark}

\newcommand{\C}{\mathbb{C}}
\newcommand{\R}{\mathbb{R}}
\newcommand{\Z}{\mathbb{Z}}
\newcommand{\T}{\mathbb{T}}
\newcommand{\PP}{\mathbb{P}}
\newcommand{\A}{\mathscr{A}}
\newcommand{\Mcal}{\mathcal M}
\newcommand{\Pc}{\mathcal P}
\newcommand{\Log}{\operatorname{Log}}
\newcommand{\Arg}{\operatorname{Arg}}
\newcommand{\Fix}{\operatorname{Fix}}
\newcommand{\Area}{\operatorname{Area}}
\newcommand{\Vol}{\operatorname{Vol}}
\newcommand{\MV}{\operatorname{MV}}
\newcommand{\Id}{\operatorname{Id}}
\newcommand{\Crit}{\operatorname{Crit}}

\newcommand{\sign}{\operatorname{sign}}
\newcommand{\Sing}{\operatorname{Sing}}
\newcommand{\Res}{\operatorname{Res}}
\newcommand{\inn}{\operatorname{in}}
\newcommand{\Areg}{\Omega}
\newcommand{\Hm}{\mathcal H}
\newcommand{\RP}{\mathbb{RP}}
\numberwithin{table}{section}

\title[Real surfaces with amoebas of maximal volume]{Real surfaces with amoebas of maximal volume}

\author{Mounir Nisse}
\address{Department of Mathematics, Xiamen University Malaysia, Jalan Sunsuria, Bandar Sunsuria, 43900 Sepang, Selangor, Malaysia}
\email{mounir.nisse@gmail.com, mounir.nisse@xmu.edu.my}
\date{December 5, 2026}

\subjclass[2020]{Primary 14T20, 14P25; Secondary 32A60, 14P05, 14M25}

\keywords{Amoebas, coamoebas,  Harnack surfaces, multiHarnack varieties, twisted real structures, amoeba volume, mixed volume,  Bernstein--Kushnirenko theorem, Hadamard products, real algebraic surfaces, pentagram principle,  moduli space $\overline{\mathcal M}_{0,5}(\mathbb R)$}
 \thanks{This research is supported in part by Xiamen University Malaysia Research Fund (Grant no. XMUMRF/2025-C15/IMAT/0035).}

\begin{document}
\begin{abstract}
Mikhalkin proved $\Vol(\A(V))\le\frac12\Mcal(V)\le\frac12\pi^{2k}\alpha(V)$ for $k$-dimensional varieties $V\subset(\C^*)^{2k}$, where $\Mcal$ is the mass of the amoeba map and $\alpha$ the conj-degree. We show that every regular fibre of the amoeba map of a real surface $V\subset(\C^*)^4$ has a number of points divisible by four, so that $\Vol(\A(V))\le\frac14\pi^4\alpha(V)$, and call the surfaces attaining this bound Harnack surfaces; among real surfaces they are exactly Mikhalkin's multiHarnack ones. Using twisted real structures we give their local and global structure, classify the flat ones, and construct curved ones of higher degree, which give an affirmative answer, in the sense explained in the Introduction, to Mikhalkin's Problem~3.3 for complete intersections equivalent neither to linear spaces nor to products. For Hadamard products of real-rooted curves we prove the pentagram principle and its converse, compute the Bernstein number and $\alpha$, and obtain Harnack surfaces from blocks of arbitrary sizes. In an appendix we characterize Harnack surfaces topologically through the quotient by the real structure, describe completely real planes, compute Mikhalkin's number $\beta$ for Hadamard products, and prove that for pentagram products of lines and for line $\times$ blocks surfaces, in particular line $\times$ conic surfaces, the fibres of the parametrized amoeba map are the orbits of the Klein group and the interior critical values come only from real points.
\end{abstract}
\maketitle

\section{Introduction}\label{S:intro}

For a curve $C\subset(\C^*)^2$ with Newton polygon $\Delta$ the area of the amoeba $\A(C)=\Log(C)$ is at most $\pi^2\Area(\Delta)$ \cite{PR}, with equality exactly for simple Harnack curves up to multiplication by constants \cite{MR}. For a $k$-dimensional variety $V\subset(\C^*)^{2k}$ the volume of the amoeba is finite, as proved by Madani and the author \cite{MN13a}, and its finiteness characterizes algebraicity among generic analytic varieties \cite{MN15}. Mikhalkin \cite{Mik} introduced the \emph{conj-degree} $\alpha(V)=V\cdot\operatorname{conj}(V)$, the number of points of $V\cap u\overline V$ for generic $u$, and the \emph{multivolume} $\Mcal(V)=\int N\,dx$, $N(x)$ being the number of points of $V$ over $x$; we call them the intrinsic intersection number and the mass. He proved $\Mcal(V)\le\pi^{2k}\alpha(V)$ and $\Vol(\A(V))\le\frac12\Mcal(V)$ \cite[Lemma~6, Corollary~7]{Mik}, called $V$ \emph{multiHarnack} if $\Mcal(V)=\pi^{2k}\alpha(V)$ \cite[Definition~3.2]{Mik}, and asked whether multiHarnack varieties of higher degree exist \cite[Problem~3.3]{Mik}; for complete intersections with generic coefficients $\alpha(V)$ is a mixed volume \cite[Proposition~2]{Mik}. Proposition~2 and Theorem~1 of \cite{Mik} produce upper bounds for the volumes of amoebas of toric complete intersections in terms of the mixed volumes of the corresponding Newton polyhedra; such bounds were conjectured by the author in his talk at the memorial conference for Mikael Passare in the summer of 2013, as recorded in \cite[Remark~1.6]{Mik}. See also \cite{La,BK}.

Our main tool is the family of twisted real structures $\rho_\psi(z)=e^{i\psi}\bar z$, whose fixed points on $V$ form the fibre of the rolled coamoeba map over $\psi/2$ \cite[Proposition~13]{Mik}; these structures and the characterization of maximal volume through their fixed points appear in the companion paper \cite[Theorem~1.1]{Ni1}, and the mass formula $\Mcal(V)=4^{-k}\int\#\Fix(\rho_\psi|_V)\,d\psi$ of Section~\ref{S:prelim} is a reformulation of Mikhalkin's equality of the multivolumes of the amoeba and of the rolled coamoeba \cite[Lemma~4, Corollary~5]{Mik}, and the preliminary results of that section reformulate \cite{Mik,PR,MN13a,MN13b}, as indicated at each statement. For real surfaces, $k=2$, every regular fibre has a number of points divisible by four (Theorem~\ref{n0:T:mod4}), so $\Vol(\A(V))\le\frac14\pi^4\alpha(V)$, and Harnack surfaces are those attaining this bound (Definition~\ref{n1:D:harnack}); among real surfaces they are exactly the multiHarnack ones (Corollary~\ref{TC:C:mass}).

Sections~\ref{S:structure}--\ref{S:twisted} give the local and global structure of Harnack surfaces, the pair condition, and an example showing that the four-to-one property does not imply maximal mass (Theorem~\ref{n3:T:counter}). Sections~\ref{S:flat} and~\ref{S:curved} classify flat Harnack surfaces and construct curved ones from isogenies. Sections~\ref{S:hadamardreal}--\ref{S:blocks} treat Hadamard products of real-rooted curves: the pentagram principle and its converse (Theorem~\ref{n6:T:pentagram}, Corollary~\ref{C:principle}), the Bernstein number for unequal degrees (Theorem~\ref{T:unequalB}) and Harnack surfaces from blocks (Theorem~\ref{T:bothblocks}). Mikhalkin asks whether multiHarnack varieties of higher degree exist \cite[Problem~3.3]{Mik}; generic transverse intersections of hyperplanes are multiHarnack by \cite[Proposition~8]{Mik}, so the question concerns degree at least two, and products of simple Harnack curves are such varieties, so we understand the question, as in \cite[Corollary~3, Remark~3.4]{Mik}, for complete intersections in projective space which are neither monomially equivalent to linear spaces nor to products. In this sense the pentagram products, multiHarnack complete intersections of degrees $1$ and $2$ in $\PP^4$, and the curved surfaces of Theorem~\ref{n4:T:curved} answer it. Section~\ref{S:fourtoone} characterizes Harnack surfaces by the real points of their rotations and shows that arrangements with $|I|<B$ are not four-to-one under condition (F) (Theorems~\ref{TC:T:char}, \ref{FT:T:alpha}, \ref{FT:T:main}).

Appendix~\ref{H:intro} studies the topology of the amoeba map: the quotient by the real structure, the boundary, a criterion for interior critical values (Theorem~\ref{H:T:criterion}), real planes, pentagram and block Hadamard products, the value $\beta=4T/\delta^2$ (Theorem~\ref{H:T:betaHad}), and the line $\times$ blocks surfaces, for which Conjecture~\ref{FT:C:interior} holds (Theorem~\ref{H:T:lineblocks}).

Hadamard products of varieties were introduced in \cite{CMS} and studied in \cite{BCK,BCFL,FOW}. In \cite{Ni1,Ni2} ``volume-maximal'' refers to Mikhalkin's bound $\frac12\pi^{2k}\alpha$, never attained by real varieties for $k\ge2$, consistently with Theorem~\ref{n0:T:mod4}; real planes in $(\C^*)^4$, with their four-to-one amoeba map and volume $\pi^4/4$, are classified in \cite[Theorem~8.12]{Ni1}.

 \bigskip

\noindent{\it Acknowledgements.} The author acknowledges the use of the AI system Claude (Anthropic) for assistance in checking the computations of this paper; all of them are carried out by hand in the text. 


\section{Preliminaries}\label{S:prelim}

\subsection{Logarithmic tangent spaces and critical points}
Let $V\subset(\C^*)^{2k}$ be an irreducible algebraic variety of dimension $k$ with $\Vol(\A(V))>0$, $V^\circ$ its smooth locus and $\Sing V=V\setminus V^\circ$, a subvariety of dimension at most $k-1$. The map $\Log|_V$ is proper, since the fibres of $\Log$ on the torus are compact and $V$ is closed. For $z\in V^\circ$ the logarithmic tangent space $L_z\subset\C^{2k}$ is the image of $T_zV$ under $d\log$.

\begin{lemma}\label{L:logtangent}
A point $z\in V^\circ$ is critical for $\Log|_{V^\circ}$ if and only if $L_z$ contains a nonzero real vector. At a regular point there is a unique real linear map $R_z$ with $L_z=\{\xi+iR_z\xi:\xi\in\R^{2k}\}$; it satisfies $R_z^2=-\Id$ and $\det R_z=1$, and along a local section $s$ of $\Log|_{V^\circ}$ over a set of regular values, $d\Arg s=R_{s(x)}\,dx$.
\end{lemma}

The description of critical points is due to Mikhalkin for hypersurfaces \cite{Mi00} and for half dimensional varieties \cite[Proposition~9]{Mik}, where the critical points are the points at which $V$ is tangent to $z(\R^\times)^{2k}$, and to Madani and the author in arbitrary codimension, through the generalized logarithmic Gauss map \cite{MN13b}; we include the short proof in the form used below.

\begin{proof}
In logarithmic coordinates $\zeta=\log z$ we have $\Log=\operatorname{Re}\zeta$ and $\Arg=\operatorname{Im}\zeta$, so $d(\Log|_{V^\circ})$ at $z$ is the real linear map $\operatorname{Re}:L_z\to\R^{2k}$ between spaces of real dimension $2k$. Its kernel is $L_z\cap i\R^{2k}$, and since $L_z$ is a complex subspace, $i\eta\in L_z$ with $\eta$ real if and only if $\eta\in L_z$. This proves the first statement. At a regular point $\operatorname{Re}|_{L_z}$ is an isomorphism, and its inverse has the form $\xi\mapsto\xi+iR_z\xi$. As $i(\xi+iR_z\xi)=-R_z\xi+i\xi\in L_z$, it equals $\eta+iR_z\eta$ with $\eta=-R_z\xi$, so $-R_z^2\xi=\xi$. The eigenvalues of $R_z$ are $\pm i$ in conjugate pairs, so $\det R_z=1$. Along a section, $d\log s=dx+i\,d\Arg s$ lies in $L_{s(x)}$, so $d\Arg s=R_{s(x)}dx$.
\end{proof}

We write $\Crit\subset V^\circ$ for the critical locus, $CV=\Log(\Crit\cup\Sing V)$, $\Omega=\A(V)\setminus CV$ and $N(x)$ for the number of points of $V$ over $x$. The function $\det d(\Log|_{V^\circ})$ is real analytic and not identically zero, since $\Vol(\A(V))>0$, so $\Crit$ is a real analytic set of dimension at most $2k-1$; $\Sing V$ has real dimension at most $2k-2$. Hence $CV$ is a closed null set, by properness and Sard's theorem, and $N$ is finite and locally constant on $\Omega$. The sign of a point $z$ over $x\in\Omega$ is the orientation $o(R_z)$, that is, the sign of the Jacobian of $\Log|_{V^\circ}$ at $z$. The mass is $\Mcal(V)=\int_{\R^{2k}}N(x)\,dx$.

For $\psi\in\T^{2k}=(\R/2\pi\Z)^{2k}$ the twisted real structure $\rho_\psi(z)=e^{i\psi}\bar z$ is an antiholomorphic involution with $\Log\circ\rho_\psi=\Log$, whose fixed points are the points with $2\Arg z=\psi$, and $\rho_\psi(V)=e^{i\psi}\overline V$.

\subsection{The intrinsic intersection number}

Let $\T_u^{2k}=\{u\in(\C^*)^{2k}:|u_j|=1\}$ be the unit torus. It is Zariski dense, so a proper algebraic subset of $(\C^*)^{2k}$ meets it in a proper real analytic subset, which is null.

\begin{lemma}\label{L:transverse}
There are an integer $\alpha(V)\ge0$ and a proper Zariski closed set $Z\subset(\C^*)^{2k}$ such that for $u\notin Z$ the set $V\cap u\overline V$ consists of exactly $\alpha(V)$ points, each a smooth point of $V$ and of $u\overline V$, at which $V$ and $u\overline V$ meet transversally. In particular this holds for $u$ in the unit torus outside a null set. The number $\alpha(V)$ is invariant under translations and monomial changes of coordinates.
\end{lemma}

\begin{proof}
Let $\mu:V^\circ\times\overline V^\circ\to(\C^*)^{2k}$, $\mu(a,b)=ab^{-1}$, a morphism between varieties of dimension $2k$. For $u$ outside the closure $Z_1$ of $\Sing V\cdot\overline V^{-1}\cup V\cdot(\Sing\overline V)^{-1}$, which has dimension at most $2k-1$, the points of $V\cap u\overline V$ are the points $a$ with $(a,u^{-1}a)\in\mu^{-1}(u)$. If $\mu$ is not dominant, $V\cap u\overline V$ is empty for $u$ outside $Z_1$ and the closure of the image, and $\alpha(V)=0$. Otherwise $\mu$ is generically finite, and by generic smoothness in characteristic zero and generic finiteness there is a nonempty Zariski open set $U$ over which $\mu$ is finite and \'etale; the fibres over $U$ have a constant number $\alpha(V)$ of points. In logarithmic coordinates $d\mu$ at $(a,b)$ is $(\xi,\eta)\mapsto\xi-\eta$ on $L_a(V)\times L_b(\overline V)$, and the logarithmic tangent space of $u\overline V$ at $a=ub$ is $L_b(\overline V)$; so $d\mu$ is an isomorphism exactly when $L_a(V)+L_{u^{-1}a}(\overline V)=\C^{2k}$, that is, when the intersection is transverse at $a$. Take $Z$ to be the complement of $U\setminus Z_1$. Translations and torus automorphisms commute with conjugation up to replacing $u$ by its image, which gives the invariance.
\end{proof}

The number $\alpha(V)$ is Mikhalkin's conj-degree $V\cdot\operatorname{conj}(V)$ \cite[Section~1]{Mik}; Lemma~\ref{L:transverse} records the transversality we use.

A \emph{presentation} of $V$ is a system $f_1,\dots,f_k$ of Laurent polynomials with $V=\{f_1=\dots=f_k=0\}\cap(\C^*)^{2k}$ and $df_1,\dots,df_k$ independent along $V$; then $V$ is smooth. With $P_j$ the Newton polytope of $f_j$ we put $M_+=\MV(P_1,P_1,\dots,P_k,P_k)$, which depends on the presentation. The roots in $(\C^*)^{2k}$ of the \emph{special system} $f_j(z)=\overline{f_j}(u^{-1}z)=0$, $j=1,\dots,k$, are the points of $V\cap u\overline V$, because $\{\overline{f_1}=\dots=\overline{f_k}=0\}=\overline V$. By the theorem of Bernstein and Kushnirenko \cite{Be,Ku} the number of isolated roots counted with multiplicity is at most $M_+$, with equality if and only if no initial system of the special system at a weight $\xi\ne0$ has a root in the torus (Bernstein's Theorem~B). With Lemma~\ref{L:transverse} this gives $\alpha(V)\le M_+$ (for generic coefficients $\alpha(V)=M_+$, \cite[Proposition~2]{Mik}), and $\alpha(V)=M_+$ if and only if, for $u$ in the unit torus outside a null set, the special system has no root at infinity in this sense. We call a presentation \emph{sharp} if $M_+=\alpha(V)$.

\begin{definition}
$V$ satisfies condition (F) if every fibre of $\Log|_V$ is finite.
\end{definition}

\subsection{The mass as an average number of fixed points}

\begin{lemma}\label{n2:L:mass}
For every $\psi$ the regular fixed points of $\rho_\psi$ on $V^\circ$ are transverse points of $V\cap\rho_\psi(V)$. For almost every $\psi$ all fixed points of $\rho_\psi$ on $V$ are regular points of $V^\circ$, and their number is at most $\alpha(V)$, and at most $M_+$ for any presentation. Moreover
$\Mcal(V)=4^{-k}\int_{\T^{2k}}\#\Fix(\rho_\psi|_V)\,d\psi$.
\end{lemma}

\begin{proof}
At a regular fixed point $z$ the logarithmic tangent space of $\rho_\psi(V)$ is $\overline{L_z}=\{\eta-iR_z\eta\}$; a common vector $\xi+iR_z\xi=\eta-iR_z\eta$ forces $\xi=\eta$ and $2R_z\xi=0$, so $\xi=0$, and the intersection is transverse at $z$. The images under $2\Arg$ of $\Crit$ and of $\Sing V$ are null, since these sets have real dimension at most $2k-1$, so for almost every $\psi$ all fixed points are regular points of $V^\circ$; they lie in $V\cap e^{i\psi}\overline V$, which for almost every $\psi$ has $\alpha(V)$ points by Lemma~\ref{L:transverse}, and $\alpha(V)\le M_+$. The map $z\mapsto2\Arg z$ has, in the coordinates $x$ of local sections, the differential $2R_z$, of determinant $4^k$ by Lemma~\ref{L:logtangent}. The area formula on the regular part gives $\int\#\{z\text{ regular}:2\Arg z=\psi\}\,d\psi=4^k\int_\Omega N\,dx=4^k\Mcal(V)$, since $CV$ is null.
\end{proof}

\begin{corollary}\label{C:finite}
$\Vol(\A(V))\le\Mcal(V)\le\pi^{2k}\alpha(V)<\infty$, and $\Mcal(V)=\pi^{2k}\alpha(V)$ if and only if $\#\Fix(\rho_\psi|_V)=\alpha(V)$ for almost every $\psi$; we then say that $V$ has maximal mass.
\end{corollary}

\begin{proof}
$N\ge1$ on $\Omega$, which has full measure in $\A(V)$, and $\#\Fix\le\alpha(V)$ almost everywhere in $\T^{2k}$, of volume $(2\pi)^{2k}$.
\end{proof}

The fixed point sets of $\rho_\psi$ on $V$ are the fibres of the rolled coamoeba map, and the fibres of $\Log|_V$ are the fixed point sets of the involutions $\sigma_x$ of Section~\ref{H:S:setting}, by \cite[Proposition~13 and formulas~(2.1), (2.2)]{Mik}; so the mass formula of Lemma~\ref{n2:L:mass} is equivalent to the equality of the multivolumes of the amoeba and of the rolled coamoeba, \cite[Lemma~4 and Corollary~5]{Mik}. The inequality $\Mcal(V)\le\pi^{2k}\alpha(V)$ is \cite[Lemma~6]{Mik}, and maximal mass is the multiHarnack property of \cite[Definition~3.2]{Mik}. The finiteness of the amoeba volume of a $k$-dimensional variety in $(\C^*)^{2k}$ was proved by Madani and the author \cite{MN13a}.

\begin{lemma}\label{L:degree}
The proper map $\Log|_V$ has degree $0$: over every $x\in\Omega$ the numbers $N_+(x)$ and $N_-(x)$ of points of positive and negative sign are equal. In particular $N$ is even and $N\ge2$ on $\Omega$.
\end{lemma}

\begin{proof}
$V$ is an irreducible complex variety, so it has a fundamental class in Borel--Moore homology \cite[Chapter~19]{Fu}, and the proper map $\Log|_V$ has a degree, equal to $N_+(x)-N_-(x)$ at every $x\in\Omega$, since $\Sing V$ and $\Crit$ lie over the null set $CV$ and $\R^{2k}\setminus\Log(\Sing V)$ is connected, $\Log(\Sing V)$ having real dimension at most $2k-2$. By Corollary~\ref{C:finite} the amoeba has finite volume, so there are regular values with empty fibre, and the degree is $0$. A point of $\Omega$ lies in the amoeba, so its fibre is nonempty and $N\ge2$.
\end{proof}

Lemma~\ref{L:degree} and the resulting inequality $\Vol(\A(V))\le\frac12\Mcal(V)$ are due to Mikhalkin \cite[Corollary~7]{Mik}, who shows that the degree of the amoeba map is zero; we include the short proof since the equality $N_+=N_-$ is used repeatedly in Section~\ref{S:harnack}.

\begin{lemma}\label{L:loss}
Suppose that over some $x_0\in\Omega$ there are two distinct points $z,z'$ with $\det(R_z+R_{z'})\ne0$. Then there is a nonempty open set $\mathcal O\subset\T^{2k}$ such that $\#\Fix(\rho_\psi|_V)\le\alpha(V)-1$ for almost every $\psi\in\mathcal O$; in particular $V$ does not have maximal mass.
\end{lemma}

\begin{proof}
Over a small ball around $x_0$ in $\Omega$ there are local sections $s,s'$ of $\Log|_{V^\circ}$, distinct at every point, with $s(x_0)=z$, $s'(x_0)=z'$. By Lemma~\ref{L:logtangent}, $\Phi^+(x)=\Arg s(x)+\Arg s'(x)$ has the invertible differential $R_z+R_{z'}$ at $x_0$, so it maps a neighbourhood of $x_0$ diffeomorphically onto an open set $\mathcal O$. For $\psi\in\mathcal O$ and $x$ with $\Phi^+(x)=\psi$, the points $z_1=s(x)$, $z_1'=s'(x)$ have the same modulus and $\Arg z_1'=\psi-\Arg z_1$, so $z_1'=\rho_\psi(z_1)$, and $z_1$ is a nonfixed point of $V\cap\rho_\psi(V)$. For almost every $\psi$ this set has $\alpha(V)$ points and contains all fixed points.
\end{proof}

\subsection{Curves}

For curves, $k=1$, Lemma~\ref{L:degree} and Corollary~\ref{C:finite} give the area bound of Passare and Rullg\aa rd \cite{PR} once $\alpha$ is computed, as observed in \cite{Mik}.

\begin{corollary}\label{C:curves0}
Let $C\subset(\C^*)^2$ be an irreducible curve with Newton polygon $\Delta$ of positive area. Then $\alpha(C)=2\Area(\Delta)$ and $\Area(\A(C))\le\frac12\Mcal(C)\le\pi^2\Area(\Delta)$.
\end{corollary}

\begin{proof}
Let $f$ be a defining Laurent polynomial. For $u$ in the unit torus outside a null set the special system $f(z)=\overline f(u^{-1}z)=0$ has $\alpha(C)$ simple roots (Lemma~\ref{L:transverse}). For a weight $\xi\ne0$ the initial forms are monomials unless $\xi$ is an inner normal of an edge $E$ of $\Delta$; then $\inn_\xi f=z^mg(z^e)$ with $e$ the primitive direction of $E$ and $g$ a univariate polynomial with $g(0)\ne0$, and $\inn_\xi\overline f(u^{-1}z)=u^{-m}z^m\overline g(u^{-e}z^e)$. A common root in the torus requires $u^{e}=\tau/\sigma$ for a root $\tau$ of $g$ and a root $\sigma$ of $\overline g$, which excludes $u$ from finitely many cosets of a codimension-one subtorus, a null set. By Bernstein's Theorem~B, $\alpha(C)=\MV(\Delta,\Delta)=2\Area(\Delta)$. By Lemma~\ref{L:degree}, $N\ge2$ on $\Omega$, so $\Area(\A(C))\le\frac12\Mcal(C)\le\frac12\pi^2\alpha(C)$ by Corollary~\ref{C:finite}.
\end{proof}

\subsection{Conventions}
A variety is real if it is invariant under complex conjugation $\kappa$, and real up to translation if some $t^{-1}V$ is real; all statements extend to the second case, since translations preserve $\alpha$, the mass and the amoeba up to a translation. From Section~\ref{S:hadamardreal} on, $H$ and $H_-$ are the upper and lower half planes and $s(\lambda)=\sign\operatorname{Im}\lambda$.

Some letters are used with several meanings, each confined to a part of the paper. The letter $\sigma$ denotes a permutation (the oriented cell) in Sections~\ref{S:hadamardreal} and~\ref{S:converse}, the twisted real structures $\sigma_1,\sigma_2$ in Section~\ref{S:twisted}, and the real structure $\kappa|_V$ in the Appendix. The letter $\Delta$ denotes a Newton polygon or the standard simplex, and, in Sections~\ref{S:converse} and~\ref{H:S:pentagram}, the Jacobian factor $\Delta(\lambda,\mu)$ of Proposition~\ref{n7:P:jac}. The letter $B$ denotes the Bernstein number $B=T-2\omega_{\min}$ in Sections~\ref{S:blocks} and~\ref{S:fourtoone}, the matrix of an isogeny in Section~\ref{S:flat}, and the vector $B(\mu)$ of logarithmic derivatives in the Appendix. The letter $J$ denotes a complex structure in Sections~\ref{S:structure}--\ref{S:twisted} and the Jacobian determinant of $\Log\circ F$ from Section~\ref{S:fourtoone} on.

\section{Real surfaces, the mod $4$ theorem and Harnack surfaces}\label{S:harnack}

\begin{theorem}\label{n0:T:mod4}
Let $k$ be even and let $V\subset(\C^*)^{2k}$ be an irreducible variety of dimension $k$ with $\Vol(\A(V))>0$, real up to multiplicative translation. Then $N(x)$ is divisible by $4$ for every $x\in\Omega$. Consequently
$\Vol(\A(V))\le\tfrac14\Mcal(V)\le\tfrac14\pi^{2k}\alpha(V)$, and $\alpha(V)\le M_+$ for every presentation. In particular $N=2$ holds on no set of positive measure.
\end{theorem}

\begin{proof}
Let $t^{-1}V$ be real and $\kappa_t(z)=(t_j\bar z_j/\bar t_j)_j$, an antiholomorphic involution preserving $V$ and every fibre of $\Log$. In logarithmic coordinates $\kappa_t$ is $\zeta\mapsto\bar\zeta+\mathrm{const}$, so at a fixed point $z\in V^\circ$ it maps $L_z$ onto $\overline{L_z}$ and preserves $L_z$; hence $L_z=\overline{L_z}$ contains a nonzero real vector and $z$ is critical by Lemma~\ref{L:logtangent}. Thus $\kappa_t$ acts without fixed points on the fibres over $\Omega$. Being antiholomorphic on a complex manifold of even dimension $k$, $\kappa_t$ preserves the orientation, and $\Log\circ\kappa_t=\Log$, so it preserves signs and pairs the positive points of a fibre over $\Omega$, and the negative ones; their numbers $N_\pm$ are even. By Lemma~\ref{L:degree}, $N_+=N_-$ and $N=2N_+\equiv0\pmod4$. As $N\ge4$ on $\Omega$ and $CV$ is null, $\Vol(\A(V))\le\frac14\Mcal(V)$, and the rest is Corollary~\ref{C:finite} and Section~\ref{S:prelim}.
\end{proof}

Theorem~\ref{n0:T:mod4} is \cite[Corollary~5.10]{Ni1}, where it follows from the divisibility of the fibre counts by $2|\Gamma|$ for a finite symmetry group $\Gamma$ \cite[Theorem~5.9]{Ni1}; it is also \cite[Theorem~39.1]{Ni2}, proved there by a cobordism argument. We include the short proof above for completeness.

\subsection{Real planes}

A plane in $(\C^*)^4$ is the intersection of the torus with a projective plane $\overline\Pi\subset\PP^4$ not contained in a coordinate hyperplane. It is in general position if the five coordinate hyperplanes $\{Z_j=0\}$, $j=0,\dots,4$, cut $\overline\Pi$ in five lines $\ell_0,\dots,\ell_4$ no three of which are concurrent. For distinct $w_1,\dots,w_4\in\R$ put $F_w(\lambda,\mu)=\bigl((\lambda-w_j)(\mu-w_j)\bigr)_{j=1,\dots,4}$ and let $P_w$ be the closure of its image in the torus.

\begin{proposition}\label{P:plane}
Let $\Pi\subset(\C^*)^4$ be a real plane in general position. Then there are distinct $w_1,\dots,w_4\in\R$ and $c\in(\R^*)^4$ with $\Pi=c\,P_w$, and $F_w$ is symmetric in $(\lambda,\mu)$ and of degree two onto $P_w$. Moreover $N=4$ on $\Omega$, $\#\Fix(\rho_\psi|_\Pi)=1=\alpha(\Pi)$ for almost every $\psi$, $\Mcal(\Pi)=\pi^4$ and $\Vol(\A(\Pi))=\pi^4/4$. The presentation of $\Pi$ by two linear equations has $M_+=1$.
\end{proposition}

\begin{proof}
The dual points of the five lines $\ell_0,\dots,\ell_4$ are real, no three on a line, so a unique smooth real conic passes through them; dually, a unique smooth real conic $Q\subset\overline\Pi$ is tangent to the five lines, at real points. With a real isomorphism $\gamma:\PP^1\to Q$, $\gamma(\infty)\in\ell_0$, the map sending $\{\lambda,\mu\}$ to the intersection of the tangent lines at $\gamma(\lambda),\gamma(\mu)$, and $\{\lambda,\lambda\}$ to $\gamma(\lambda)$, is a real isomorphism $\operatorname{Sym}^2\PP^1\cong\overline\Pi$, under which the tangent line at $\gamma(w)$ is $\{q:q(w)=0\}$ in the space of binary quadrics. Let $w_j$ be the tangency parameter of $\ell_j$; then $w_0=\infty$, the $w_j$, $j\ge1$, are finite and distinct, $Z_j|_{\overline\Pi}$ is a real multiple of $q\mapsto q(w_j)$, and $Z_0|_{\overline\Pi}$ of the leading coefficient. For $q=(t-\lambda)(t-\mu)$ this gives $z_j=c_j(\lambda-w_j)(\mu-w_j)$ with $c_j\in\R^*$, so $\Pi=c\,P_w$, and $F_w$ has degree two. Multiplication by the real vector $c$ commutes with $\rho_\psi$ and translates the amoeba, so we may take $c=1$.

Let $z=F_w(\lambda,\mu)$ and $z'=F_w(\lambda',\mu')$ lie over the same point. Then $|\lambda-w_j||\mu-w_j|=|\lambda'-w_j||\mu'-w_j|$ for $j=1,\dots,4$, so the real polynomial $P(t)=(t-\lambda)(t-\bar\lambda)(t-\mu)(t-\bar\mu)-(t-\lambda')(t-\bar\lambda')(t-\mu')(t-\bar\mu')$, of degree at most three, vanishes at $w_1,\dots,w_4$ and is identically zero. So $\{\lambda,\bar\lambda,\mu,\bar\mu\}=\{\lambda',\bar\lambda',\mu',\bar\mu'\}$ as multisets, and $\{\lambda',\mu'\}$ is one of $\{\lambda^\pm,\mu^\pm\}$, where $\lambda^\pm\in\{\lambda,\bar\lambda\}$. If $\lambda$ is real, the real vector $(1/(\lambda-w_j))_j$ lies in $L_z$ and $z$ is critical, by Lemma~\ref{L:logtangent}, when $z$ is smooth and $dF_w$ is injective, that is, $\lambda\ne\mu$. If $\lambda=\mu$ or $\lambda=\bar\mu$, the fibre contains the real point $F_w(\lambda,\bar\lambda)$, which is critical, $L$ being conjugation invariant there as in the proof of Theorem~\ref{n0:T:mod4}. So over $x\in\Omega$ all fibre points have $\lambda,\mu\notin\R$, $\mu\notin\{\lambda,\bar\lambda\}$, and the fibre consists of the four points $F_w(\lambda^\pm,\mu^\pm)$, which are distinct because $F_w(\lambda,\mu)=F_w(\lambda',\mu')$ only if $\{\lambda,\mu\}=\{\lambda',\mu'\}$. Hence $N=4$ on $\Omega$.

Write $q(t)=t^2-s_1t+s_2$, so that $z_j=w_j^2-s_1w_j+s_2$ is affine in $s=(s_1,s_2)\in\C^2$. A point is fixed by $\rho_\psi$ if and only if $\operatorname{Im}(e^{-i\theta_j}z_j)=0$ for $\theta_j=\psi_j/2$, $j=1,\dots,4$: four real affine equations in $(\operatorname{Re}s_1,\operatorname{Im}s_1,\operatorname{Re}s_2,\operatorname{Im}s_2)$, whose linear part has the rows $(w_j\sin\theta_j,-w_j\cos\theta_j,-\sin\theta_j,\cos\theta_j)$. Its determinant $D(\theta)$ is real analytic and not identically zero: at $\theta=(\frac\pi2,\frac\pi2,0,0)$ it equals $\pm(w_2-w_1)(w_4-w_3)$. So for almost every $\psi$ there is exactly one solution $s$. It lies in the torus unless $z_j=0$ for some $j$; in that case the $j$-th equation holds for every $\theta_j$, and the set of such $\theta$ has dimension at most $2+1=3$, so it is null. Hence $\#\Fix(\rho_\psi|_\Pi)=1$ almost everywhere. By Lemma~\ref{n2:L:mass}, $\alpha(\Pi)\ge1$; and $\alpha(\Pi)\le1$, since two planes of $\PP^4$ whose intersection is finite meet in one point, while $\Pi\cap u\overline\Pi$ is finite for generic $u$ by Lemma~\ref{L:transverse}. Lemma~\ref{n2:L:mass} gives $\Mcal(\Pi)=4^{-2}(2\pi)^4=\pi^4$, and $N=4$ gives $\Vol(\A(\Pi))=\frac14\Mcal(\Pi)=\pi^4/4$. The two linear equations have Newton polytopes in the standard simplex, so $1=\alpha(\Pi)\le M_+\le1$.
\end{proof}

The plane $P_w$ is the case $v=w$ of the products $V_{w,v}$ of Section~\ref{SS:twolines}, and the value $\Vol(\A(\Pi))=\pi^4/4$ agrees with \cite[Theorem~1.2(ii)]{NP} for $k=2$ and with \cite[Corollary~5.12, Theorem~8.12]{Ni1}; for $k\ge3$ the argument of \cite[Proposition~5.3]{NP} does not apply to real $k$-planes in general position, see \cite{Ni1}. The amoeba volumes of real affine $k$-dimensional spaces in $(\C^*)^{2k}$ are also computed in \cite[Section~7]{MN15}, and the real planes of $(\C^*)^4$ are classified in \cite[Theorem~8.12]{Ni1}, with a four-to-one amoeba map and volume $\pi^4/4$, the plane $P_w$ being the symmetric square of a real line as in \cite[Theorem~7.1, Corollary~7.5]{Ni1}. The value $\pi^4/4$ lies between Mikhalkin's bounds $\pi^4/6\le\Vol(\A(\Pi))\le\pi^4/2$ for planes \cite[(3.1) and Problem~3.1]{Mik}. The values $\alpha(\Pi)=1$ and $\Mcal(\Pi)=\pi^4$ are the case $n=2$ of \cite[Proposition~8]{Mik}; the parametrization by $\operatorname{Sym}^2$ of the conic and the four-to-one property are what we use below.

\begin{example}\label{E:explicitplane}
For $w=(0,1,2,3)$ we have $z_j=(\lambda-w_j)(\mu-w_j)=w_j^2-w_js_1+s_2$ with $s=(\lambda+\mu,\lambda\mu)$, and eliminating $s$ gives
$P_w=\{z_1-2z_2+z_3=2,\ z_2-2z_3+z_4=2\}$, which in the coordinates $s$ is $\C^2$ minus the four lines $z_j(s)=0$. For $u\in\T^4$ and $v=u^{-1}$, $P_w\cap uP_w$ is the solution of a linear system with determinant $v_1v_2+3v_1v_4-4v_1v_3+3v_2v_3-4v_2v_4+v_3v_4$; for $u=(1,i,-1,-1)$ it equals $2-2i$, and the solution $(6,2+2i,4i,6i)$ lies in the torus, so $\alpha(P_w)=1$. The four points over $(\frac12\log5,\log2,\frac12\log5,\frac12\log20)$ are $F_w(\pm i,2\pm i)$, for instance $F_w(i,2+i)=(-1+2i,-2,-1-2i,2-4i)$. The columns of the Jacobian matrix of $\Log$ in the coordinates $s$ are, after multiplying the rows by $|z_j|^2$, values at $w_j$ of polynomials of degree at most three built from $q=t^2-s_1t+s_2$ and $\bar q$, and the resultant $\Res(q,\bar q)=\bar q(\lambda)\bar q(\mu)=4yy'|\lambda-\bar\mu|^2$ gives the Jacobian $12\,yy'|\lambda-\bar\mu|^2/\prod_j|z_j|^2$, with $y=\operatorname{Im}\lambda$, $y'=\operatorname{Im}\mu$. So $\Log|_{P_w}$ is critical exactly at the points with a real parameter and at the real points $F_w(\lambda,\bar\lambda)$, and $\Vol(\A(P_w))=\frac14\Mcal(P_w)=\pi^4/4$. The real point $F_w(i,-i)=(1,2,5,10)$ lies over $x_0=(0,\log2,\log5,\log10)$, which is also the image of the regular point $F_w(i,i)=(-1,-2i,3-4i,8-6i)$; so $x_0$ is a critical value in the interior of the amoeba, over which the fibre has three points (Theorem~\ref{FT:T:plane}).
\end{example}

\begin{corollary}\label{n0:C:sharp}
The bound of Theorem~\ref{n0:T:mod4} is attained for $k=2$ by every product $C_1\times C_2$ of simple Harnack curves with Newton polygons of positive area, and the natural presentation is sharp. By Proposition~\ref{P:plane} the same holds for real planes in general position.
\end{corollary}

\begin{proof}
For a product of simple Harnack curves, $\Vol(\A(V))=\Area(\A(C_1))\Area(\A(C_2))=\pi^4\Area(\Delta_1)\Area(\Delta_2)$ by \cite{MR}, while $\alpha(V)=\alpha(C_1)\alpha(C_2)=4\Area(\Delta_1)\Area(\Delta_2)$ by Corollary~\ref{C:curves0}, and $M_+=\MV(\Delta_1,\Delta_1,\Delta_2,\Delta_2)=4\Area(\Delta_1)\Area(\Delta_2)$.
\end{proof}

\subsection{Harnack surfaces}

From now on $k=2$, and $V\subset(\C^*)^4$ is an irreducible surface with $\Vol(\A(V))>0$, real up to multiplicative translation. Complex conjugation $\kappa$ satisfies $L_{\kappa z}=\overline{L_z}$ and $R_{\kappa z}=-R_z$.

\begin{definition}\label{n1:D:harnack}
$V$ is a \emph{Harnack surface} if $\Vol(\A(V))=\frac14\pi^4\alpha(V)$.
\end{definition}

The definition is intrinsic, and it allows singular surfaces; the line $\times$ conic surface of Section~\ref{n6:S:lineconic} is a singular Harnack surface.

\begin{theorem}\label{n1:T:char}
$V$ is a Harnack surface if and only if $N=4$ on $\Omega$ and $\#\Fix(\rho_\psi|_V)=\alpha(V)$ for almost every $\psi\in\T^4$. In that case $\Mcal(V)=\pi^4\alpha(V)$ and $\det(R_z+R_{z'})=0$ for every pair of distinct points $z,z'$ of every fibre over $\Omega$.
\end{theorem}

\begin{proof}
$N$ is locally constant on $\Omega$ and a positive multiple of $4$, so $\Vol(\A(V))\le\frac14\Mcal(V)$ with equality exactly when $N=4$ on $\Omega$, and $\Mcal(V)\le\pi^4\alpha(V)$ with equality exactly when $\#\Fix=\alpha(V)$ almost everywhere (Corollary~\ref{C:finite}). The last statement follows from Lemma~\ref{L:loss}.
\end{proof}

By Corollary~\ref{TC:C:mass} in Section~\ref{S:pair}, the condition $N=4$ on $\Omega$ in Theorem~\ref{n1:T:char} follows from the second one.

\section{Local and global structure of Harnack surfaces}\label{S:structure}

\subsection{The local structure}

\begin{lemma}\label{n1:L:split}
Let $R$ and $S$ be complex structures on $\R^4$ with $\det(R+S)=\det(R-S)=0$. Then $E=\ker(R+S)$ and $E'=\ker(R-S)$ are planes with $\R^4=E\oplus E'$, both invariant under $R$ and $S$, $S=-R$ on $E$, $S=R$ on $E'$, and $o(S)=-o(R)$. In particular, if $R$ and $S$ induce the same orientation, then $\det(R+S)$ and $\det(R-S)$ are not both zero.
\end{lemma}

\begin{proof}
Both kernels are nonzero since the determinants vanish. For $\xi\in E$ we have $S\xi=-R\xi$, so $SR\xi=-S^2\xi=\xi$ and $(R+S)R\xi=-\xi+SR\xi=0$; similarly $(R-S)R\xi=-\xi-SR\xi=0$ for $\xi\in E'$, where $SR\xi=S^2\xi=-\xi$. So $E$ and $E'$ are $R$-invariant, hence of even dimension, as $R$ has no real eigenvalue, and they are $S$-invariant since $S=\mp R$ on them. A vector $\xi\in E\cap E'$ satisfies $R\xi=-S\xi=-R\xi$, so $E\cap E'=0$. Hence $E$ and $E'$ are planes, $\R^4=E\oplus E'$, $S=-R$ on $E$ and $S=R$ on $E'$. For nonzero $\xi\in E$ and $\eta\in E'$, $R$ orients $\R^4$ by the basis $(\xi,R\xi,\eta,R\eta)$ and $S$ by $(\xi,-R\xi,\eta,R\eta)$, which gives the opposite orientation.
\end{proof}

\begin{theorem}\label{n1:T:local}
Let $V$ be a Harnack surface, real. Then the following hold.

Every regular fibre in the amoeba has the form $\{a,\kappa a,b,\kappa b\}$ with $a,\kappa a$ of one sign and $b,\kappa b$ of the other. The planes $E=\ker(R_a+R_b)$ and $E'=\ker(R_a-R_b)$ satisfy $\R^4=E\oplus E'$, the unordered pair $\{E,E'\}$ depends only on the base point $x$, and with $J=R_a|_E$, $J'=R_a|_{E'}$ one has $R_a=J\oplus J'$, $R_b=(-J)\oplus J'$, $R_{\kappa a}=(-J)\oplus(-J')$ and $R_{\kappa b}=J\oplus(-J')$.

On every ball $U\subset\Omega$ the four points of the fibres form four smooth sections $s_a,s_b,s_{\kappa a}=\kappa\circ s_a,s_{\kappa b}=\kappa\circ s_b$, and $E,E'$ are smooth integrable plane fields on $U$. Each of them is constant along the integral surfaces of the other.

Every $x_0\in U$ has a neighbourhood with coordinates $(s,t)\in B\times B'$, $B,B'$ balls in $\R^2$, in which $x=F(s)+G(t)$, the surfaces $\{t=\text{const}\}$ being tangent to $E$ and the surfaces $\{s=\text{const}\}$ tangent to $E'$. There are holomorphic curves $\Gamma_1=\Phi(B)$ and $\Gamma_2=\Psi(B')$ in $\C^4$, with $\operatorname{Re}\Phi=F$ and $\operatorname{Re}\Psi=G$, such that in logarithmic coordinates
$$\log s_a=\Phi(s)+\Psi(t),\quad \log s_b=\overline{\Phi(s)}+\Psi(t),\quad \log s_{\kappa a}=\overline{\Phi(s)}+\overline{\Psi(t)},\quad \log s_{\kappa b}=\Phi(s)+\overline{\Psi(t)},$$
for suitable branches of the logarithms. In particular, near every regular point, $V$ is the set of products $c_1c_2$ with $c_1$ in the curve germ $\exp\Gamma_1$ and $c_2$ in $\exp\Gamma_2$, and the amoeba is locally the sum $F(B)+G(B')$ of two surfaces.
\end{theorem}

\begin{proof}
Let $x\in\Omega$, so the fibre has four points. The involution $\kappa$ preserves fibres and signs (it is antiholomorphic on a surface and $\Log\circ\kappa=\Log$) and has no fixed point on a regular fibre, since its fixed points are real and hence critical. As $\Log|_V$ has degree $0$, the fibre has two points of each sign, so it is $\{a,\kappa a,b,\kappa b\}$. By Theorem~\ref{n1:T:char}, $\det(R_a+R_b)=\det(R_a+R_{\kappa b})=\det(R_a-R_b)=0$, and Lemma~\ref{n1:L:split} gives $E\oplus E'$ with $R_b=-J\oplus J'$; the other formulas follow from $R_{\kappa z}=-R_z$. Replacing $a$ by $\kappa a$ or $b$ by $\kappa b$ exchanges $E$ and $E'$, so $\{E,E'\}$ depends only on $x$.

Over a ball $U\subset\Omega$, $\Log|_V$ is a trivial four-sheeted covering, which gives the sections. Choose lifts $\alpha,\beta$ of $\arg s_a,\arg s_b$, so $d\alpha=R_a\,dx$, $d\beta=R_b\,dx$, and put $\Theta_\pm=\beta\pm\alpha$. Then $d\Theta_+=(R_a+R_b)dx$ has kernel $E$ and image $2R_a(E')=E'$, and $d\Theta_-$ has kernel $E'$ and image $E$. Both have constant rank $2$, so $E,E'$ are smooth; by the constant rank theorem the level sets of $\Theta_+$ are integral surfaces of $E$, and $E'(x)=T_{\Theta_+(x)}\Sigma_+$, where $\Sigma_+$ is the image surface, depends only on $\Theta_+(x)$, so $E'$ is constant along the integral surfaces of $E$; symmetrically for $\Theta_-$.

Charts of $\Sigma_\pm$ give $t=\phi_+(\Theta_+(x))$, $s=\phi_-(\Theta_-(x))$, local coordinates since $E\cap E'=0$, with inverse $X(s,t)$ on $B\times B'$. Then $\partial X/\partial s_i\in E(s)$ and $\partial X/\partial t_j\in E'(t)$, so each mixed derivative $\partial^2X/\partial s_i\partial t_j$ lies in $E(s)\cap E'(t)=0$, and $X=F(s)+G(t)$. Now $\alpha=\frac12(\Theta_+-\Theta_-)$ and $\beta=\frac12(\Theta_++\Theta_-)$ with $\Theta_-$ depending on $s$ and $\Theta_+$ on $t$. Put $\Phi=F-\frac i2\Theta_-$ and $\Psi=G+\frac i2\Theta_+$; then $\log s_a=X+i\alpha=\Phi+\Psi$ and $\log s_b=\overline\Phi+\Psi$, and $\kappa$ gives the other two. Since $\partial\Theta_-/\partial s_i=-2R_a\partial F/\partial s_i$, the vectors $\partial\Phi/\partial s_i=(1+iJ)\partial F/\partial s_i$ span the complex line $\{\xi+iJ\xi:\xi\in E\}$, so $\Phi(B)$ is a holomorphic curve, and likewise $\Psi(B')$. Indeed, after a complex linear change of coordinates of $\C^4$ in which the complex line $\{\xi+iJ\xi:\xi\in E\}$ at $s_0$ projects isomorphically onto the first coordinate axis, the surface $\Phi(B)$ is, near $\Phi(s_0)$, the graph of a $C^1$ map $g$ from an open set of $\C$ to $\C^3$; its tangent planes are complex lines, so $dg$ is complex linear at every point, that is, $g$ satisfies the Cauchy--Riemann equations and is holomorphic.
\end{proof}

\subsection{The global structure}

\begin{lemma}\label{n1:L:stab}
If $V$ is irreducible with $0<\Vol(\A(V))<\infty$, the group of $u\in\T^4$ with $uV=V$ is finite.
\end{lemma}

\begin{proof}
It is a closed subgroup of $\T^4$; if infinite it contains a circle $\{\exp(i\tau m)\}$, $m\in\Z^4\setminus0$, whose Zariski closure $\{\exp(\zeta m):\zeta\in\C\}$ preserves $V$, and then $\A(V)$ is invariant under the translations $x\mapsto x+\tau m$, $\tau\in\R$; a set of positive measure invariant under a one-parameter group of translations has infinite measure, by Fubini's theorem. The hypothesis $\Vol(\A(V))>0$ is necessary: a coset of a two-dimensional subtorus has an amoeba of volume zero and an infinite stabilizer.
\end{proof}

\begin{theorem}\label{n1:T:hadamard}
Let $V$ be an irreducible Harnack surface, real. Then there are a regular point $a\in V$, irreducible algebraic curves $D_1,D_2\subset V$ through $a$, transverse at $a$, and $\psi\in\T^4$, $u\in\T^4$, such that $V$ is the Zariski closure of the Hadamard product $a^{-1}D_1D_2=\{a^{-1}pq:p\in D_1,\ q\in D_2\}$, and $\rho_\psi(D_1)\subset V$ and $uD_2\subset V$. On the curves $D_1$ and $D_2$ near $a$ the map sending a point to the point of sign opposite to it in the same fibre and in the corresponding sheet is the restriction of $\rho_\psi$, respectively of the translation by $u$. The point $a$ can be chosen in a dense open subset of the regular part of $V$.
\end{theorem}

\begin{proof}
With the notation of Theorem~\ref{n1:T:local} near $x_0=\Log a$, let $c_1=\exp\Phi$, $c_2=\exp\Psi$ and $a=c_1(s_0)c_2(t_0)$. On the leaf $P=\{c_1(s)c_2(t_0)\}$ we have $s_b=\kappa(c_1(s))c_2(t_0)=\rho_\psi(c_1(s)c_2(t_0))$ with $e^{i\psi}=c_2(t_0)/\overline{c_2(t_0)}$, so $P\subset V\cap\rho_\psi(V)$; on $Q=\{c_1(s_0)c_2(t)\}$ we have $s_b=uc_1(s_0)c_2(t)$ with $u=\overline{c_1(s_0)}/c_1(s_0)$, so $uQ\subset V$. Since $\operatorname{Im}\Psi=\frac12\Theta_+$ and $\operatorname{Im}\Phi=-\frac12\Theta_-$, we have $e^{i\psi}=\exp(i\Theta_+)$ at $t_0$ and $u=\exp(i\Theta_-)$ at $s_0$, so $t_0\mapsto\psi$ and $s_0\mapsto u$ are maps of rank two into $\T^4$; the preimages of the finite stabilizer of Lemma~\ref{n1:L:stab} are therefore discrete, and we may choose $a$ off finitely many leaves so that $e^{i\psi}V\ne V\ne uV$. Then $V\cap\rho_\psi(V)$ and $V\cap u^{-1}V$ have dimension at most one, and by the identity principle $P$ lies in one irreducible curve $D_1$ of the first and $Q$ in one irreducible curve $D_2$ of the second; by analytic continuation $\rho_\psi(D_1)\subset V$ and $uD_2\subset V$. For $p\in P$, $q\in Q$ we have $a^{-1}pq=c_1(s)c_2(t)\in V$, so the Zariski closed set $\{(p,q)\in D_1\times D_2:a^{-1}pq\in V\}$ contains an open subset of the irreducible surface $D_1\times D_2$, hence equals it. The constructible set $a^{-1}D_1D_2\subset V$ contains an open subset of $V$, so its closure is $V$.
\end{proof}

For a real plane $V=c\,P_w$ in general position, Harnack by Proposition~\ref{P:plane}, the curves $D_1,D_2$ of Theorem~\ref{n1:T:hadamard} are lines, since the closures of $V$ and $e^{i\psi}V$ are distinct planes of $\PP^4$; so $V$ is the closure of a Hadamard product of two lines, and the foliations of Theorem~\ref{n1:T:local} are by pieces of lines.

\subsection{Flat Harnack surfaces}

\begin{lemma}\label{n1:L:rational}
Let $D\subset(\C^*)^4$ be an irreducible algebraic curve, let $W\subset\R^4$ be the real span of the vectors $v_p=(\operatorname{ord}_p z_1,\dots,\operatorname{ord}_p z_4)$ over the points $p$ at infinity of the normalization of $D$, and let $E\subset\R^4$ be a linear subspace with $\Log(D)\subset x+E$ for some $x$. Then $W$ is spanned by integer vectors, $W\subset E$, $\Log(D)\subset x+W$, and $D$ is contained in a coset of the subtorus with Lie algebra $W\otimes\C$.
\end{lemma}

\begin{proof}
For $\lambda\in E^\perp$, $\lambda\cdot\Log$ is constant on $D$, and near a point $p$ at infinity $\Log z=v_p\log|\tau|+O(1)$, so $\lambda\cdot v_p=0$ and $W\subset E$. For $m\in\Z^4\cap W^\perp$ the monomial $z^m$ has no zero or pole on the normalization, hence is constant, so $D$ lies in a coset of $\{z^m=1:m\in\Z^4\cap W^\perp\}$, with Lie algebra $W\otimes\C$, and $\Log(D)\subset x+W$.
\end{proof}

\begin{proposition}\label{n1:P:flat}
Let $V$ be an irreducible Harnack surface, real, and suppose that both plane fields $E$ and $E'$ of Theorem~\ref{n1:T:local} are constant on a nonempty open subset of $\Omega$. Then $E$ and $E'$ are spanned by integer vectors, and $V$ is the closure of $a^{-1}D_1D_2$ with $D_1$ in a coset of the two-dimensional subtorus $H_1$ with Lie algebra $E\otimes\C$ and $D_2$ in a coset of the subtorus $H_2$ with Lie algebra $E'\otimes\C$. The case $(E\cap\Z^4)\oplus(E'\cap\Z^4)=\Z^4$, in which $V$ is a product of two simple Harnack curves in suitable monomial coordinates, is the case $|G|=1$ of Theorem~\ref{n2:T:flat}.
\end{proposition}

\begin{proof}
Take $a$ in the open set as in Theorem~\ref{n1:T:hadamard}. The leaf $P\subset D_1$ satisfies $\Log P\subset\Log a+E$; for $\lambda\in E^\perp$ the pluriharmonic function $\lambda\cdot\Log$ is constant on $P$, hence on $D_1$. Lemma~\ref{n1:L:rational} gives a rational $W_1\subset E$, and $\dim\Log P=2$ forces $W_1=E$; similarly for $D_2$.
\end{proof}

\section{Maximal mass: the pair condition and finiteness}\label{S:pair}

Let $\Pc$, respectively $\Pc_c$, be the set of ordered pairs of distinct points $z,z'$ of $V$ with $\Log z=\Log z'$ in $\Omega$, respectively in $CV$, and $T_x=\Log^{-1}(x)$.

\begin{definition}
Condition (F'): $\dim\Pc_c\le2k-1$. Condition (F''): $\Phi^+(\Pc_c)$ is a null subset of $\T^{2k}$. The pair condition: $\det(R_z+R_{z'})=0$ for every $(z,z')\in\Pc$.
\end{definition}

Condition (F) implies (F'), since $CV$ is a closed subanalytic set of dimension at most $2k-1$ \cite{BM} and $\Pc_c\to CV$ then has finite fibres; and (F') implies (F''), since a subanalytic set is a countable union of analytic manifolds of no larger dimension \cite{BM}.

\begin{lemma}\label{n3:L:Pnull}
$\Phi^+(\Pc)$ is null if and only if the pair condition holds.
\end{lemma}

\begin{proof}
$d\Phi^+=R_z+R_{z'}$ on the $2k$-manifold $\Pc$. If the pair condition holds the image is null by Sard's theorem; otherwise $\Phi^+$ is a local diffeomorphism near some pair and the image contains an open set.
\end{proof}

\begin{theorem}\label{n3:T:exact}
$\Mcal(V)=\pi^{2k}\alpha(V)$ if and only if the pair condition and condition (F'') hold. In that case, for almost every $\psi$, every point of $V\cap\rho_\psi(V)$ is a regular fixed point of $\rho_\psi$. In particular, condition (F) and the pair condition imply maximal mass.
\end{theorem}

\begin{proof}
Let $E_3=2\Arg(\Crit\cup\Sing V)$ and $E_4$ be the null set of $\psi$ for which $V\cap e^{i\psi}\overline V$ does not consist of $\alpha(V)$ points, and let $\psi\notin E_3\cup E_4$. A nonfixed $z\in V\cap\rho_\psi(V)$ gives the pair $(z,\rho_\psi(z))\in\Pc\cup\Pc_c$ with $\Phi^+=\psi$, and conversely a pair $(z,z')\in\Pc\cup\Pc_c$ with $\Phi^+(z,z')=\psi$ has $z'=\rho_\psi(z)$. Hence $\#\Fix(\rho_\psi|_V)=\alpha(V)$ if $\psi\notin\Phi^+(\Pc\cup\Pc_c)$ and $\#\Fix(\rho_\psi|_V)\le\alpha(V)-1$ otherwise. By Lemma~\ref{n2:L:mass}, $\Mcal(V)=\pi^{2k}\alpha(V)$ if and only if $\Phi^+(\Pc\cup\Pc_c)$ is null, that is, by Lemma~\ref{n3:L:Pnull}, the pair condition and (F'') hold. The last statement follows since (F) implies (F'').
\end{proof}

\subsection{Maximal mass forces the four-to-one property}

\begin{theorem}\label{TC:T:pairfour}
Let $k=2$ and let $V$ be real up to multiplicative translation and satisfy the pair condition. Then every fibre over $\Omega$ has the form $\{a,\kappa a,b,\kappa b\}$ with $a,\kappa a$ of one sign and $b,\kappa b$ of the other, and $N=4$ on $\Omega$.
\end{theorem}

\begin{proof}
Over $x\in\Omega$ the involution $\kappa$ acts without fixed points and preserves signs (proof of Theorem~\ref{n0:T:mod4}; equivalently, $R_{\kappa z}=-R_z$ and $o(-R)=o(R)$ on $\R^4$), and there are as many positive as negative points (Lemma~\ref{L:degree}); let $a$ be positive. A positive point $c\notin\{a,\kappa a\}$ would give the pairs $(a,c)$ and $(a,\kappa c)$, so $\det(R_a+R_c)=\det(R_a-R_c)=0$, since $R_{\kappa c}=-R_c$, with $o(R_a)=o(R_c)$, contradicting the last statement of Lemma~\ref{n1:L:split}. So the positive points are $a,\kappa a$, and since $N_-=N_+=2$ the negative ones form a second orbit $\{b,\kappa b\}$.
\end{proof}

\begin{corollary}\label{TC:C:mass}
A surface $V\subset(\C^*)^4$ as in Section~\ref{S:harnack}, real up to multiplicative translation, has maximal mass if and only if it is a Harnack surface; in particular maximal mass implies $N=4$ on $\Omega$, and $V$ is a Harnack surface if and only if $\#\Fix(\rho_\psi|_V)=\alpha(V)$ for almost every $\psi$.
\end{corollary}

\begin{proof}
Maximal mass gives the pair condition by Lemma~\ref{L:loss}, hence $N=4$ on $\Omega$ by Theorem~\ref{TC:T:pairfour}, and $\Vol(\A(V))=\frac14\Mcal(V)=\frac14\pi^4\alpha(V)$. The converse is Theorem~\ref{n1:T:char}, and the last statement is Corollary~\ref{C:finite}.
\end{proof}

\subsection{Where condition (F') can fail}

\begin{proposition}\label{n3:P:strata}
Every fibre $V\cap T_x$ is a compact real analytic set of dimension at most $k$, and all its points of positive local dimension are critical. For $0\le d\le k$ let $S_d$ be the set of critical values whose fibre has dimension $d$. Then
$$\max_{1\le d\le k}\big(\dim S_d+2d\big)\le\dim\Pc_c\le\max\Big(\dim CV,\ \max_{1\le d\le k}(\dim S_d+2d)\Big),$$
where the left side is $-\infty$ if no fibre is infinite. In particular, since $\dim CV\le2k-1$, condition (F') holds if and only if $\dim S_d\le2k-1-2d$ for $1\le d\le k$; for surfaces, if and only if $S_2=\emptyset$ and $\dim S_1\le1$.
\end{proposition}

\begin{proof}
At a smooth point $z$ of $V\cap T_x$ the tangent space lies in $L_z\cap i\R^{2k}$, a totally real subspace of $L_z$, of dimension at most $k$; if it contains $i\eta\ne0$, then $\eta\in L_z$ is real and $z$ is critical. The sets $S_d$ are subanalytic, and over $S_d$ the pairs of distinct points of a fibre form a set with fibres of dimension $2d$ for $d\ge1$, finite for $d=0$. The dimension of a subanalytic set fibred over a subanalytic base lies between the dimension of the base plus the generic fibre dimension and the dimension of the base plus the largest fibre dimension, by the existence of a subanalytic stratification of the base over whose strata the map is a trivial fibration \cite{BM}, which gives both bounds.
\end{proof}

\subsection{Four-to-one does not imply (F')}

For a real number $b\notin\{0,1,-1\}$ let
$C_b=\{(z,w)\in(\C^*)^2:1+b(z+w)+zw=0\}$ and $L=\{(u,v)\in(\C^*)^2:1+u+v=0\}$.
On $C_b$ we have $w=M(z)$ with the M\"obius transformation $M(z)=-(1+bz)/(z+b)$, so $C_b$ is the graph of $M$ over $\C\setminus\{0,-b,-1/b\}$; it is smooth, real and irreducible, and its Newton polygon is the unit square.

\begin{lemma}\label{L:Cb}
The amoeba map of $C_b$ has exactly one infinite fibre, the fibre over $(0,0)$, which is the circle $K=\{(z,M(z)):|z|=1\}$; over every other point it has at most two points, so $N=2$ on $\Omega$. The pair condition holds, $\alpha(C_b)=2$, condition (F'') fails, and $\Mcal(C_b)<2\pi^2$, $\Area(\A(C_b))<\pi^2=\pi^2\Area([0,1]^2)$.
\end{lemma}

\begin{proof}
The fibre over $(x,y)$ is the set of $z$ with $|z|=e^x$ and $|1+bz|=e^y|z+b|$. Both are circles in the $z$-plane, the second one being a circle of Apollonius for the points $-1/b$ and $-b$, so they meet in at most two points unless they coincide. The circle $|z|=r$ is a circle of Apollonius for $-1/b,-b$ only if these points are inverse with respect to it, $r^2=(-1/b)(-b)=1$; and for $|z|=1$ we have $|1+bz|=|\bar z+b|=|z+b|$ since $b$ is real, so the circle $|z|=1$ coincides with the second circle exactly for $y=0$. This proves the statement on fibres; the points of $K$ are critical by Proposition~\ref{n3:P:strata}, so $(0,0)\notin\Omega$, and on $\Omega$, $N=2$ by Lemma~\ref{L:degree}. A fibre over $\Omega$ is $\{p,\kappa p\}$ and $R_{\kappa p}=-R_p$, which is the pair condition. By Corollary~\ref{C:curves0}, $\alpha(C_b)=2\Area([0,1]^2)=2$.

On $K$ put $z=e^{i\theta}$ and $M(e^{i\theta})=e^{iA(\theta)}$; $M$ maps the unit circle to itself, and $|A'(\theta)|=|M'(e^{i\theta})|=|b^2-1|/|e^{i\theta}+b|^2$ is not constant. On the pairs of distinct points of $K$, $\Phi^+=(\theta+\theta',A(\theta)+A(\theta'))$ has Jacobian determinant $A'(\theta')-A'(\theta)$, which is nonzero at some pair, so $\Phi^+(\Pc_c)$ contains an open set and (F'') fails. For $\psi$ in this open set there are $z\ne z'$ in $K$ with $z'=\rho_\psi(z)$, a nonfixed point of $C_b\cap\rho_\psi(C_b)$, so $\#\Fix(\rho_\psi|_{C_b})\le1$ for almost every such $\psi$, and Lemma~\ref{n2:L:mass} gives $\Mcal(C_b)<\pi^2\alpha(C_b)=2\pi^2$. As $N=2$ on $\Omega$, $\Area(\A(C_b))=\frac12\Mcal(C_b)<\pi^2$.
\end{proof}

\begin{theorem}\label{n3:T:counter}
Let $V=C_b\times L\subset(\C^*)^4$, $b\in\R\setminus\{0,\pm1\}$. Then $V$ is a smooth real complete intersection with $\alpha(V)=M_+(V)=2$, the amoeba map is four-to-one over $\Omega$, the pair condition holds, $V$ is the twisted-real Hadamard product of $C_b\times\{1\}$ and $\{1\}\times L$, condition (F'') fails, and $\Vol(\A(V))<\frac14\pi^4\alpha(V)$.
\end{theorem}

\begin{proof}
The real line $L$ has finite fibres, since the fibre over $(x,y)$ is the intersection of the circles $|u|=e^x$ and $|1+u|=e^y$, which do not coincide; so $N=2$ on its regular values, the pair condition holds as above, and Theorem~\ref{n3:T:exact} with Corollary~\ref{C:curves0} gives $\Mcal(L)=\pi^2\alpha(L)=\pi^2$ and $\Area(\A(L))=\pi^2/2$. The critical points of $\Log|_V$ are the pairs with a critical factor, so the regular fibres of $V$ are products of regular fibres, with $N=4$ and $R=(\pm J)\oplus(\pm J')$, and the pair condition holds. By Lemma~\ref{L:transverse} applied to the factors, $\alpha(V)=\alpha(C_b)\alpha(L)=2$, and $M_+=\MV(\Delta_1,\Delta_1,\Delta_2,\Delta_2)=4\Area([0,1]^2)\Area(\Lambda)=2$ for the unit triangle $\Lambda$. The factors $C_b\times\{1\}$ and $\{1\}\times L$ are real. Over $\{(0,0)\}\times\A(L)$ the fibres contain $K\times\{w\}$, so $\dim S_1=2$ and (F') fails by Proposition~\ref{n3:P:strata}; the pairs $((p,w),(p',w))$ with $p\ne p'$ in $K$ and $w$ a point of $L$ over a regular value $y$, followed along a local section $w(y)$, form a four-dimensional family on which $\Phi^+=(\Arg p+\Arg p',\,2\Arg w(y))$ has a block diagonal differential, invertible at suitable pairs by Lemma~\ref{L:Cb} and Lemma~\ref{L:logtangent}; so $\Phi^+(\Pc_c)$ contains an open set and (F'') fails. Finally $\Vol(\A(V))=\Area(\A(C_b))\Area(\A(L))<\pi^2\cdot\frac{\pi^2}2=\frac14\pi^4\alpha(V)$.
\end{proof}

\section{Twisted Hadamard products}\label{S:twisted}

\subsection{Twisted-real Hadamard products}

\label{n2:S:hadamard}

\begin{definition}\label{n2:D:twreal}
An irreducible algebraic curve $D\subset(\C^*)^n$ is \emph{twisted real} if $\rho_\varphi(D)=D$ for some $\varphi\in\T^n$, equivalently if $\overline D$ is a translate of $D$ by an element of the unit torus. A \emph{twisted-real Hadamard product} is the Zariski closure $V$ of $a_0^{-1}D_1D_2=\{a_0^{-1}pq:p\in D_1,\ q\in D_2\}$, where $a_0\in(\C^*)^4$ and $D_1,D_2\subset(\C^*)^4$ are twisted real for $\varphi_1,\varphi_2$, such that $V$ is a smooth surface with $\Vol(\A(V))>0$. We write $m(p,q)=a_0^{-1}pq$, a dominant map $D_1\times D_2\to V$ of some degree $\delta\ge1$, and $\rho_i=\rho_{\varphi_i}$.
\end{definition}

For a curve $D$ and a smooth point $p$ write $\ell(p)$ for the logarithmic tangent line of $D$ at $p$. Since $\rho_\varphi$ acts in logarithmic coordinates by $\zeta\mapsto i\varphi+\bar\zeta$, a twisted real curve satisfies $\ell(\rho_\varphi p)=\overline{\ell(p)}$.

\begin{proposition}\label{n2:P:split}
Let $V$ be a twisted-real Hadamard product with $N=4$ on $\Omega$. Then every regular fibre of $\Log|_V$ has the form $\{m(p,q),m(\rho_1p,q),m(p,\rho_2q),m(\rho_1p,\rho_2q)\}$ for almost every regular value, and $\det(R_z+R_{z'})=0$ for every pair of distinct points of every regular fibre. More precisely, at almost every regular value $x$ there are planes $E,E'$ with $\R^4=E\oplus E'$ and complex structures $J$ on $E$ and $J'$ on $E'$ such that the four points have $R=(\pm J)\oplus(\pm J')$, all four sign combinations occurring.
\end{proposition}

\begin{proof}
Let $B\subset D_1\times D_2$ be the Zariski closed set where $p$ or $q$ is singular or $dm$ is not injective, and $B'$ the union of its images under $\rho_1\times\Id$, $\Id\times\rho_2$, $\rho_1\times\rho_2$, of real dimension at most two. The set $V\setminus m((D_1\times D_2)\setminus B')$ has real dimension at most two. The coincidences $m(p,q)=m(\rho_1p,q)$ and $m(p,q)=m(p,\rho_2q)$ mean $p=\rho_1p$ or $q=\rho_2q$, sets of real dimension at most three in $V$; $m(p,q)=m(\rho_1p,\rho_2q)$ means $2\Arg z=\psi_0$ with $\psi_0=\varphi_1+\varphi_2-2\Arg a_0$, that is, $z$ is a fixed point of the antiholomorphic involution $\rho_{\psi_0}$; these points lie in $V\cap\rho_{\psi_0}(V)$, which is either a curve or, if $\rho_{\psi_0}(V)=V$, contains them as the fixed set of an antiholomorphic involution of $V$, totally real at smooth points; in both cases they form a set of real dimension at most two. Similarly $m(\rho_1p,q)=m(p,\rho_2q)$ is the same condition for $m(p,\rho_2q)$. All these sets have real dimension at most three, hence null images under $\Log$.

Over a regular value $x$ outside them, $z=m(p,q)$ with $(p,q)\notin B'$, and the four distinct points $m(p,q)$, $m(\rho_1p,q)$, $m(p,\rho_2q)$, $m(\rho_1p,\rho_2q)$ lie over $x$, so they form the fibre. Their logarithmic tangent planes are $\ell_1(p)\oplus\ell_2(q)$ and its partial conjugates. As $\operatorname{Re}$ is injective on $L_z$, $E=\operatorname{Re}\ell_1(p)$ and $E'=\operatorname{Re}\ell_2(q)$ give $\R^4=E\oplus E'$, and $\ell_1(p)=\{\xi+iJ\xi\}$ with $J$ a complex structure on $E$, because $i(\xi+iJ\xi)=-J\xi+i\xi\in\ell_1(p)$; similarly $J'$. Conjugation replaces $J$ by $-J$, so the four matrices are $(\pm J)\oplus(\pm J')$, and two distinct ones have singular sum. Finally, $\Omega$ is open, over each of its connected components the fibre is given by four continuous sections, and $z\mapsto R_z$ is continuous on the regular part; so the identities $\det(R_z+R_{z'})=0$, which hold over a dense subset of $\Omega$, hold over every regular value.
\end{proof}

\begin{theorem}\label{n2:T:hadamard4}
Let $V$ be a twisted-real Hadamard product satisfying condition (F), and suppose that $\Log|_V$ is four-to-one over $\Omega$. Then for almost every $\psi$ every point of $V\cap\rho_\psi(V)$ is a regular fixed point of $\rho_\psi$, $\#\Fix(\rho_\psi|_V)=\alpha(V)$, $\Mcal(V)=\pi^4\alpha(V)$ and
$\Vol(\A(V))=\tfrac14\pi^4\alpha(V)$.
If $V$ is real up to translation, it is a Harnack surface.
\end{theorem}

\begin{proof}
Proposition~\ref{n2:P:split} and Theorem~\ref{n3:T:exact} give the fixed points and the mass, and $N=4$ gives $\Vol(\A(V))=\frac14\Mcal(V)$.
\end{proof}

\subsection{Maximal mass and the four-to-one property}

By Corollary~\ref{TC:C:mass}, the converse of Theorem~\ref{n2:T:hadamard4} holds for every surface real up to translation, without condition (F) and without any Hadamard structure: maximal mass forces $N=4$ on $\Omega$. So for twisted-real Hadamard products real up to translation and satisfying condition (F), maximal mass and the four-to-one property over $\Omega$ are equivalent, and Theorem~\ref{n3:T:counter} shows that condition (F) cannot be dropped from Theorem~\ref{n2:T:hadamard4}.

\subsection{Closing the twisted-real gap}

\begin{definition}
A \emph{twisted Hadamard product} is a smooth surface $V\subset(\C^*)^4$ with $\Vol(\A(V))>0$ together with irreducible curves $D_1,D_2\subset(\C^*)^4$, a point $a\in(\C^*)^4$ and twisted real structures $\sigma_1=\rho_{\varphi_1}$, $\sigma_2=\rho_{\varphi_2}$, such that $V$ is the Zariski closure of $a^{-1}D_1D_2$ and
$a^{-1}\sigma_1(D_1)D_2\subset V$, $a^{-1}D_1\sigma_2(D_2)\subset V$ and $a^{-1}\sigma_1(D_1)\sigma_2(D_2)\subset V$.
\end{definition}

A twisted-real Hadamard product is a twisted Hadamard product with $\sigma_i(D_i)=D_i$.

\begin{lemma}\label{n3:L:continuation}
Let $V$ be an irreducible smooth real Harnack surface, and let $a$, $D_1$, $D_2$ be as in Theorem~\ref{n1:T:hadamard}. In the local notation of Theorems~\ref{n1:T:local} and~\ref{n1:T:hadamard}, with $a=c_1(s_0)c_2(t_0)$, put $e^{i\varphi_1}=c_2(t_0)/\overline{c_2(t_0)}$ and $e^{i\varphi_2}=c_1(s_0)/\overline{c_1(s_0)}$. Then $(V,D_1,D_2,a,\rho_{\varphi_1},\rho_{\varphi_2})$ is a twisted Hadamard product.
\end{lemma}

\begin{proof}
For $p=c_1(s)c_2(t_0)\in P$ and $q=c_1(s_0)c_2(t)\in Q$ we have $\sigma_1(p)=\overline{c_1(s)}c_2(t_0)$ and $\sigma_2(q)=c_1(s_0)\overline{c_2(t)}$, so $a^{-1}\sigma_1(p)q$, $a^{-1}p\sigma_2(q)$, $a^{-1}\sigma_1(p)\sigma_2(q)$ are the points $s_b$, $s_{\kappa b}$, $s_{\kappa a}$ of Theorem~\ref{n1:T:local}, in $V$. For every polynomial $f$ in the ideal of $V$, the function $(p,q)\mapsto f(a^{-1}\sigma_1(p)q)$ is real analytic on the connected smooth locus of $D_1\times D_2$ and vanishes on $P\times Q$, hence everywhere; the other inclusions are proved in the same way.
\end{proof}

\begin{proposition}\label{n3:P:split2}
Let $V$ be a twisted Hadamard product with $N=4$ on $\Omega$. Then the pair condition holds; more precisely, over almost every regular value the fibre consists of the four points $a^{-1}pq$, $a^{-1}\sigma_1(p)q$, $a^{-1}p\,\sigma_2(q)$, $a^{-1}\sigma_1(p)\sigma_2(q)$, with matrices $R=(\pm J)\oplus(\pm J')$ for a splitting $\R^4=E\oplus E'$.
\end{proposition}

\begin{proof}
We follow the proof of Proposition~\ref{n2:P:split}, computing the tangent planes of the companions directly. Let $z=a^{-1}pq$ be regular with $L_z=\ell_1(p)\oplus\ell_2(q)$ and $z'=a^{-1}\sigma_1(p)q$. The map $(p',q')\mapsto a^{-1}p'q'$ sends $\sigma_1(D_1)\times D_2$ into $V$, and $\sigma_1(D_1)$ has logarithmic tangent line $\overline{\ell_1(p)}$ at $\sigma_1(p)$. A vector of $\overline{\ell_1(p)}\cap\ell_2(q)$ has real part in $E\cap E'=0$, hence vanishes, so $\overline{\ell_1(p)}\oplus\ell_2(q)$ is a plane in the tangent space at $z'$, equal to $L_{z'}$ when $z'$ is regular; similarly for the other companions. The coincidences reduce, as there, to $p=\sigma_1(p)$, $q=\sigma_2(q)$, or to $2\Arg w=\mathrm{const}$ for a point $w$ of $V$, a set of real dimension at most two, and the rest of the proof is unchanged.
\end{proof}

Together, Theorem~\ref{n1:T:char}, Theorem~\ref{n3:T:exact}, Lemma~\ref{n3:L:continuation} and Proposition~\ref{n3:P:split2} show that a smooth surface with $\Vol(\A(V))>0$, real up to translation, is a Harnack surface if and only if the pair condition and (F'') hold (then $N=4$ on $\Omega$ by Theorem~\ref{TC:T:pairfour}), and that this is the case if and only if $V$ is a twisted Hadamard product with $N=4$ on $\Omega$ satisfying (F'').

\section{Flat Harnack surfaces}\label{S:flat}

\subsection{The classification}

Let $V$ be an irreducible smooth real Harnack surface which is flat, that is, $E,E'$ are constant on an open subset of $\Omega$. By Proposition~\ref{n1:P:flat}, $V$ is the closure of $a^{-1}D_1D_2$ with $D_i\subset g_iH_i$ for the subtori $H_1,H_2$ with Lie algebras $E\otimes\C$, $E'\otimes\C$. Let $b_1,b_2$ and $b_3,b_4$ be bases of $\Lambda_1=E\cap\Z^4$ and $\Lambda_2=E'\cap\Z^4$ and $B$ the matrix with columns $b_j$; since the $\Lambda_i$ are saturated, $s\mapsto(s_1^{b_{1j}}s_2^{b_{2j}})_j$ identifies $(\C^*)^2$ with $H_1$, similarly for $H_2$, and the multiplication $\mu:H_1\times H_2\to(\C^*)^4$ has matrix $B$, with $\Log\circ\mu=B\circ(\Log\times\Log)$.

\begin{lemma}\label{n2:L:isogeny}
The map $\mu$ is surjective with kernel $\{(g,g^{-1}):g\in G\}$, $G=H_1\cap H_2$, a finite subgroup of the unit torus of order $|\det B|=[\Z^4:\Lambda_1\oplus\Lambda_2]$. There are $c\in(\C^*)^4$ and irreducible curves $C_1\subset H_1$, $C_2\subset H_2$ with $V=c\,\mu(C_1\times C_2)$, and $\mu^{-1}(c^{-1}V)=\bigcup_{g\in G}(gC_1\times g^{-1}C_2)$.
\end{lemma}

\begin{proof}
$\mu(s,t)=1$ means $s=t^{-1}\in H_1\cap H_2$, and as $\det B\ne0$, $\mu$ is surjective with kernel of order $|\det B|$, consisting of roots of unity. With $C_i=g_i^{-1}D_i$ and $c=a^{-1}g_1g_2$, $a^{-1}D_1D_2=c\,\mu(C_1\times C_2)$, which is closed as $\mu$ is finite.
\end{proof}

Translate so that $c=1$, and let $G_0=\{g\in G:gC_1=C_1,\ gC_2=C_2\}$; $\mu^{-1}(V)$ has $r=|G|/|G_0|$ components $gC_1\times g^{-1}C_2$. Let $\Delta_i$ be the Newton polygon of $C_i$, $A_i=\Area(\A(C_i))$, $\alpha_i=\alpha(C_i)=2\Area(\Delta_i)$ and $N_i$ the fibre count of $C_i$.

\begin{lemma}\label{n2:L:flatnumbers}
For a flat surface $V=\mu(C_1\times C_2)$ as above,
$$\A(V)=B\big(\A(C_1)\times\A(C_2)\big),\qquad \Vol(\A(V))=|G|\,A_1A_2,\qquad \alpha(V)=\frac{|G|}{|G_0|^2}\,\alpha_1\alpha_2,$$
and $N(By)=N_1(y_1)N_2(y_2)/|G_0|$ for almost every $y=(y_1,y_2)$.
\end{lemma}

\begin{proof}
All components have the amoeba $\A(C_1)\times\A(C_2)$, since $G$ lies in the unit torus, which gives the first two formulas. As $\mu$ is $|G|$-to-one and the $r$ components contribute $rN_1N_2$ points over almost every $y$, $N(By)=rN_1N_2/|G|$. For $\alpha$, take $u$ generic with preimage $\tilde u=(u_1,u_2)$; then $\mu^{-1}(V\cap u\overline V)=\mu^{-1}(V)\cap\tilde u\overline{\mu^{-1}(V)}$ has $|G|\alpha(V)$ points and is the disjoint union over $r^2$ pairs of components of $(gC_1\cap u_1\overline{hC_1})\times(g^{-1}C_2\cap u_2\overline{h^{-1}C_2})$, each with $\alpha_1\alpha_2$ points; disjointness holds for generic $\tilde u$ since two components meet in a set of dimension at most one. So $|G|\alpha(V)=r^2\alpha_1\alpha_2$.
\end{proof}

\begin{lemma}\label{n2:L:invariant}
Let $C\subset(\C^*)^2$ be an irreducible curve invariant under a finite subgroup $G_0$ of the unit torus. Then
$\Area(\A(C))\le\frac{\pi^2\alpha(C)}{2|G_0|^2}$.
\end{lemma}

\begin{proof}
The quotient $q:(\C^*)^2\to(\C^*)^2/G_0$ is an isogeny with integer matrix $Q$, $|\det Q|=|G_0|$. For $C'=q(C)$ we have $C=q^{-1}(C')$, $\Area(\A(C'))=|G_0|\Area(\A(C))$, and $q^{-1}(C'\cap u'\overline{C'})=C\cap u\overline C$ since $\overline C$ is $G_0$-invariant, so $\alpha(C)=|G_0|\alpha(C')$. The bound $\Area(\A(C'))\le\frac12\pi^2\alpha(C')$ (Corollary~\ref{C:curves0}, \cite{PR}) gives the claim.
\end{proof}

\begin{theorem}\label{n2:T:flat}
Let $V$ be an irreducible smooth real Harnack surface which is flat, with the notation above. Then $V$ is a translate of $\mu(C_1\times C_2)$, where $C_1$ and $C_2$ are simple Harnack curves up to multiplication by constants, $G_0=\{1\}$, and
$\Vol(\A(V))=|G|\,\pi^4\Area(\Delta_1)\Area(\Delta_2)$ and $\alpha(V)=4|G|\Area(\Delta_1)\Area(\Delta_2)$.
For almost every $\psi$ the fixed points are counted on the two curves by
$$\#\Fix(\rho_\psi|_V)=\sum_{(\theta,\eta)}\#\Fix(\rho_\theta|_{C_1})\,\#\Fix(\rho_\eta|_{C_2}),$$
the sum running over the $|G|$ solutions $(\theta,\eta)\in\T^2\times\T^2$ of $B(\theta,\eta)=\psi$. Conversely, let $H_1,H_2$ be complementary rational two-dimensional subtori with $G=H_1\cap H_2$, let $C_i\subset H_i$ be simple Harnack curves up to multiplication such that no $g\ne1$ in $G$ preserves both, and suppose $V=\mu(C_1\times C_2)$ is smooth. Then $V$ is real up to translation, $N=4$ on $\Omega$, $\#\Fix(\rho_\psi|_V)=\alpha(V)$ for almost every $\psi$, and $V$ is a Harnack surface.
\end{theorem}

\begin{proof}
By Lemma~\ref{n2:L:isogeny} we may assume $V=\mu(C_1\times C_2)$; as $\mu$ is a covering and $V$ is smooth, $C_1,C_2$ are smooth and $G_0$-invariant. Lemmas~\ref{n2:L:flatnumbers} and~\ref{n2:L:invariant} give $\Vol(\A(V))=|G|A_1A_2\le\pi^4\alpha(V)/(4|G_0|^2)$, while Definition~\ref{n1:D:harnack} gives $\Vol(\A(V))=\frac14\pi^4\alpha(V)$. So $G_0=\{1\}$ and $A_i=\pi^2\Area(\Delta_i)$, using $\alpha_i=2\Area(\Delta_i)$ (Corollary~\ref{C:curves0}), and by \cite{MR} the $C_i$ are simple Harnack curves up to multiplication, without double points. The formulas follow from Lemma~\ref{n2:L:flatnumbers}. For the count, $2\Arg\mu(s,t)=B(2\Arg s,2\Arg t)$ and $B$ is a covering of $\T^4$ of degree $|G|$, so $\mu(s,t)$ is fixed by $\rho_\psi$ exactly when $s$ is fixed by $\rho_\theta$ and $t$ by $\rho_\eta$ for a preimage $(\theta,\eta)$ of $\psi$; $\mu$ is injective on $C_1\times C_2$ off a set of real dimension two since $G_0=\{1\}$.

Conversely, with $C_i=c_iC_i^\R$ and $C_i^\R$ real, $V=\mu(c_1,c_2)\mu(C_1^\R\times C_2^\R)$ is real up to translation. Simple Harnack curves have $N_i=2$ and maximal area \cite{Mi00,MR}, so Lemma~\ref{n2:L:flatnumbers} gives $N=4$ and $\Vol(\A(V))=\frac14\pi^4\alpha(V)$ with $\alpha(V)=|G|\alpha_1\alpha_2$. Simple Harnack curves have maximal area, hence maximal mass $\Mcal(C_i)=2A_i=\pi^2\alpha_i$, so $\#\Fix(\rho_\theta|_{C_i})=\alpha_i$ for almost every $\theta$ by Corollary~\ref{C:finite}, and the counting formula gives $\#\Fix(\rho_\psi|_V)=\alpha(V)$.
\end{proof}

\begin{example}\label{n2:E:index4}
Let $b_1=e_1+e_3$, $b_2=e_2+e_4$, $b_3=e_1-e_3$, $b_4=e_2-e_4$. The lattices $\Lambda_1=\Z b_1\oplus\Z b_2$ and $\Lambda_2=\Z b_3\oplus\Z b_4$ are saturated, $|\det B|=4$, and $G=\{(\epsilon_1,\epsilon_2,\epsilon_1,\epsilon_2):\epsilon_i=\pm1\}$. Take the Harnack lines $C_1=\{1+s_1+s_2=0\}$ and $C_2=\{1+t_1+t_2=0\}$, so that
$V=\{(s_1t_1,\ s_2t_2,\ s_1t_1^{-1},\ s_2t_2^{-1}):1+s_1+s_2=0,\ 1+t_1+t_2=0\}$.
The element $g=(\epsilon_1,\epsilon_2)$ maps $C_1$ to $\{1+\epsilon_1s_1+\epsilon_2s_2=0\}$, which meets $C_1$ in the torus only if $\epsilon=(1,1)$, as one sees by subtracting the equations. So $\mu$ is injective on $C_1\times C_2$, and being a closed immersion there, $V$ is a smooth real surface. Eliminating $t$ from $1+t_1+t_2=0$ and $1+z_3t_1+z_4t_2=0$ shows that $V$ is the graph $z_1=z_3(1-z_4)^2/(z_4-z_3)^2$, $z_2=z_4(z_3-1)^2/(z_4-z_3)^2$ over the open set $\{z_3\ne z_4,\ z_3\ne1,\ z_4\ne1\}$ of $(\C^*)^2$. By Theorem~\ref{n2:T:flat}, $N=4$, $\alpha(V)=4$ and $\Vol(\A(V))=4\cdot(\pi^2/2)^2=\pi^4=\frac14\pi^4\alpha(V)$. The cleared graph equations cut out $V$ together with $\{z_3=z_4=1\}$; a presentation with $\alpha=M_+$ is given in Theorem~\ref{n3:T:example}.
\end{example}

\subsection{Flat Harnack surfaces of every index}

\subsubsection*{The family of index $n+1$}
For $n\ge1$ let $\mu_n(s,t)=(s_1t_1,\ s_2,\ s_1t_1^{-n},\ t_2)$, with columns $b_1=(1,0,1,0)$, $b_2=(0,1,0,0)$, $b_3=(1,0,-n,0)$, $b_4=(0,0,0,1)$, spanning saturated lattices, and determinant $-(n+1)$; $G$ consists of the points $(\omega,1,\omega,1)$ with $\omega^{n+1}=1$.

\begin{theorem}\label{n4:T:An}
Let $n\ge1$, let $C_1=\{1+s_1+s_2=0\}$, and let $C_2=\{f_2(t_1,t_2)=0\}$ be a smooth curve with $f_2=\sum c_{ij}t_1^it_2^j$, $i,j\ge0$, Newton polygon $\Delta_2$ of positive area, and $d=\max\{i:c_{ij}\ne0\}$. Put
$g_1=z_1^nz_3-(-1)^{n+1}(1+z_2)^{n+1},\  g_2=\sum_{i,j}c_{ij}(-z_1)^i(1+z_2)^{d-i}z_4^j$.
Then $V=\mu_n(C_1\times C_2)$ is the complete intersection $\{g_1=g_2=0\}$ in $(\C^*)^4$, the scheme $\{g_1=g_2=0\}$ is isomorphic to $C_1\times C_2$ and hence smooth, and
$M_+(V)=\alpha(V)=2(n+1)\Area(\Delta_2)$.
If $C_2$ is a simple Harnack curve up to multiplication, $V$ is a Harnack surface with $\Vol(\A(V))=\frac12(n+1)\pi^4\Area(\Delta_2)$, flat, of index $n+1$, and it is a product of curves in no monomial coordinates.
\end{theorem}

\begin{proof}
Let $X=\{g_1=g_2=0\}$. On $X$, $(1+z_2)^{n+1}=\pm z_1^nz_3$ is a unit, and $\Theta(z)=(s,t)$ with $s_1=-(1+z_2)$, $s_2=z_2$, $t_1=-z_1/(1+z_2)$, $t_2=z_4$ maps $X$ to $C_1\times C_2$, since $1+s_1+s_2=0$ and $f_2(t)=(1+z_2)^{-d}g_2$. Conversely, for $(s,t)\in C_1\times C_2$ and $z=\mu_n(s,t)$, $z_1^nz_3=s_1^{n+1}$ and $1+z_2=-s_1$, so $g_1=0$, and $-z_1/(1+z_2)=t_1$ gives $g_2=(-s_1)^df_2(t)=0$. Then $\Theta\circ\mu_n=\Id$, and $\mu_n(\Theta(z))=(z_1,z_2,(-1)^{n+1}(1+z_2)^{n+1}z_1^{-n},z_4)\equiv z$ modulo $g_1$, so $X\cong C_1\times C_2$. The elements $(\omega,1)$, $\omega\ne1$, do not preserve $C_1$, so $G_0=\{1\}$ and $\alpha(V)=(n+1)\cdot2\Area(\Delta_2)$ by Lemma~\ref{n2:L:flatnumbers}.

By Bernstein's theorem $M_+(V)$ is the number of solutions of $h_1=h_1'=h_2=h_2'=0$ with generic coefficients on the supports $S_1,S_2$ of $g_1,g_2$. Here $h_1=az_1^nz_3+p(z_2)$, $h_1'=a'z_1^nz_3+p'(z_2)$ with $p,p'$ generic of degree $n+1$, and eliminating $z_1^nz_3$ gives $n+1$ nonzero roots $z_2$, each with $z_1^nz_3$ determined. The support $S_2$ consists of the points $(i,k,0,j)$, $c_{ij}\ne0$, $0\le k\le d-i$, so for fixed $z_2$ the polynomials $h_2,h_2'$ are generic in $(z_1,z_4)$ with the support of $f_2$, the map $(e_{ikj})_k\mapsto\sum_ke_{ikj}z_2^k$ being onto; they have $2\Area(\Delta_2)$ common zeros, and $z_3$ is then determined. So $M_+(V)=(n+1)\cdot2\Area(\Delta_2)$. If $C_2$ is Harnack, Theorem~\ref{n2:T:flat} gives the volume, and the index $|G|=n+1\ge2$ is a monomial invariant (see the end of the proof of Theorem~\ref{n3:T:example}).
\end{proof}

\subsubsection*{The family of index $4$}
Let $\mu(s,t)=(s_1t_1,\ s_2t_2,\ s_1t_1^{-1},\ s_2t_2^{-1})$, as in Example~\ref{n2:E:index4}, with $|G|=4$.

\begin{theorem}\label{n4:T:B}
Let $C_1=\{1+s_1+s_2=0\}$ and $C_2=\{f_2=0\}$ as in Theorem~\ref{n4:T:An}, with $d_1$ and $d_2$ the degrees of $f_2$ in $t_1$ and $t_2$. Put $\sigma_1=\frac12(z_2z_4-z_1z_3-1)$, $\sigma_2=\frac12(z_1z_3-z_2z_4-1)$ and
$$g_1=4z_1z_3-(z_2z_4-z_1z_3-1)^2,\qquad g_2=\sum_{i,j}c_{ij}\,z_1^iz_2^j\,\sigma_1^{d_1-i}\sigma_2^{d_2-j}.$$
Then $V=\mu(C_1\times C_2)$ is the complete intersection $\{g_1=g_2=0\}$, which is isomorphic as a scheme to $C_1\times C_2$, and $M_+(V)=\alpha(V)=8\Area(\Delta_2)$. If $C_2$ is simple Harnack up to multiplication, $V$ is a Harnack surface of index $4$ with $\Vol(\A(V))=2\pi^4\Area(\Delta_2)$.
\end{theorem}

\begin{proof}
On $X=\{g_1=g_2=0\}$, $g_1=4(z_1z_3-\sigma_1^2)$ and $\sigma_2=-1-\sigma_1$ give $\sigma_1^2\equiv z_1z_3$ and $\sigma_2^2\equiv z_2z_4$, so $\sigma_1,\sigma_2$ are units and $\Theta(z)=((\sigma_1,\sigma_2),(z_1/\sigma_1,z_2/\sigma_2))$ maps $X$ to $C_1\times C_2$, as $f_2(t)=\sigma_1^{-d_1}\sigma_2^{-d_2}g_2$. For $z=\mu(s,t)$ with $(s,t)\in C_1\times C_2$, $z_1z_3=s_1^2$, $z_2z_4=s_2^2$, so $\sigma_i=s_i$, $g_1=0$ and $g_2=s_1^{d_1}s_2^{d_2}f_2(t)=0$. Then $\Theta\circ\mu=\Id$ and $\mu(\Theta(z))=(z_1,z_2,\sigma_1^2/z_1,\sigma_2^2/z_2)\equiv z$. For $g\ne1$, $gC_1\cap C_1=\emptyset$, so $G_0=\{1\}$ and $\alpha(V)=8\Area(\Delta_2)$. For $M_+$ use the unimodular coordinates $(z_1,z_2,u,v)$, $u=z_1z_3$, $v=z_2z_4$: $g_1$ is a polynomial in $(u,v)$ with Newton polygon $2\Delta$, two generic ones having $4$ common zeros, and for each, two generic polynomials with the support of $g_2$ become generic polynomials in $(z_1,z_2)$ with Newton polygon $\Delta_2$, with $2\Area(\Delta_2)$ common zeros. So $M_+(V)=8\Area(\Delta_2)$.
\end{proof}

\subsection{Equations for the flat surface of index four}

We show that the surface $V=\mu(C_1\times C_2)$ of Example~\ref{n2:E:index4} is a complete intersection with $\alpha=M_+$. We first parametrize it.

\begin{lemma}\label{n3:L:param}
Put $t=t_1$. Every point of $V$ has the form
$z=\big(z_3t^2,\ z_4(1+t)^2,\ z_3,\ z_4\big),\  z_4(1+t)=1+z_3t$,
with $t\notin\{0,-1\}$ and $z_3\ne0$, and conversely every such point with all coordinates nonzero lies in $V$. On $V$ the parameter $t$ is the Laurent polynomial
$t=\frac{z_2z_3-z_1z_4-z_3z_4}{2z_3z_4}$.
\end{lemma}

\begin{proof}
For $z=\mu(s,t)$, $s_1=z_3t$, so $z_1=z_3t^2$, and with $s_2=-1-s_1$, $t_2=-1-t$ we get $z_4=(1+z_3t)/(1+t)$ and $z_2=z_4(1+t)^2$. Conversely such a $z$ is $\mu(s,t)$ with $s_1=z_3t$, $s_2=-1-s_1$, $t_2=-1-t$. Finally $z_2/z_4-z_1/z_3-1=2t$.
\end{proof}

\begin{theorem}\label{n3:T:example}
Let $Y(z)=z_2z_3-z_1z_4-z_3z_4$ and
$G_1=4z_1z_3z_4^2-Y^2,\  G_2=2z_3z_4^2-2z_3z_4+(z_4-z_3)Y$.
Then $V=\{G_1=G_2=0\}\cap(\C^*)^4$, and $G_1,G_2$ have linearly independent differentials at every point of $V$, so $V$ is a smooth complete intersection.  The Newton polytope $P_1$ of $G_1$ is the triangle $2\,\mathrm{conv}\{(0,1,1,0),(1,0,0,1),(0,0,1,1)\}$, of dimension two, and the Newton polytope $P_2$ of $G_2$ is the four-dimensional lattice polytope whose vertices are the seven exponents $(1,0,1,1)$, $(1,0,0,2)$, $(0,1,1,1)$, $(0,1,2,0)$, $(0,0,2,1)$, $(0,0,1,2)$, $(0,0,1,1)$. Their mixed volume is
$M_+(V)=\MV(P_1,P_2,P_1,P_2)=4=\alpha(V)$.
Consequently $V$ is a real smooth complete intersection Harnack surface with $\Vol(\A(V))=\pi^4=\frac14\pi^4M_+(V)$, it is flat with $|G|=4$, and no monomial change of coordinates in $GL_4(\Z)$ followed by a translation transforms it into a product of two curves.
\end{theorem}

\begin{proof}
If $z\in V$, Lemma~\ref{n3:L:param} gives $t=Y/(2z_3z_4)$ with $z_1=z_3t^2$ and $z_4(1+t)=1+z_3t$; multiplying by $4z_3z_4^2$ and $2z_3z_4$ gives $G_1=G_2=0$. Conversely, if $G_1=G_2=0$, put $t=Y/(2z_3z_4)$; then $z_1=z_3t^2$, $z_4(1+t)=1+z_3t$, and $2t=z_2/z_4-t^2-1$ gives $z_2=z_4(1+t)^2$, so $t\notin\{0,-1\}$ and $z\in V$.

For smoothness at a point with $z_3\ne z_4$: for fixed $(z_3,z_4)$, $G_2=0$ is a line in the $(z_1,z_2)$-plane with direction $(z_3,z_4)$, along which $z_2z_3-z_1z_4$ is constant, so $G_1$ is affine on it; it is not identically zero, since by Lemma~\ref{n3:L:param} $V$ has only one point over $(z_3,z_4)$, so it has a simple zero and $\partial(G_1,G_2)/\partial(z_1,z_2)$ is invertible. If $z_3=z_4$, $G_2=2z_3^2(z_3-1)$ forces $z_3=z_4=1$; there $\partial G_2/\partial z_3+\partial G_2/\partial z_4=2$ while $\partial G_2/\partial z_{1,2}=0$, and $(\partial G_1/\partial z_1,\partial G_1/\partial z_2)=(4+2Y,-2Y)\ne0$, so the differentials are independent.

The Newton polytopes are read off from the monomials of $G_1$ and $G_2$. By Bernstein's theorem \cite{Be}, $M_+=\MV(P_1,P_2,P_1,P_2)$ is the number of roots in $(\C^*)^4$ of a system $h_1=h_1'=h_2=h_2'=0$ with generic coefficients, $h_1,h_1'$ supported on the lattice points of $P_1$ and $h_2,h_2'$ on the seven exponents above, whose convex hull is $P_2$. Put $a=z_2z_3$, $b=z_1z_4$, $c=z_3z_4$. The lattice points of $P_1$ are the six exponents of the quadratic monomials in $a,b,c$, since $Y=a-b-c$ and $z_1z_3z_4^2=bc$; so $h_1,h_1'$ are generic quadratic forms in $(a,b,c)$, and $h_1=h_1'=0$ means that $(a:b:c)$ is one of four points of $\PP^2$, which for generic coefficients have nonzero coordinates. At such a point $z_2/z_4=a/c=r$ and $z_1/z_3=b/c=s$ are fixed and nonzero. Substituting $z_2=rz_4$, $z_1=sz_3$, the seven monomials of $h_2$ become $z_3z_4^2$, $z_3z_4$, $rz_3z_4^2$, $sz_3z_4^2$, $rz_3^2z_4$, $sz_3^2z_4$, $z_3^2z_4$, so $h_2=z_3z_4(\alpha z_4+\beta+\gamma z_3)$ with $\alpha,\beta,\gamma$ linear in the coefficients of $h_2$, and likewise $h_2'$. For generic coefficients the two affine equations $\alpha z_4+\gamma z_3+\beta=0$, $\alpha'z_4+\gamma'z_3+\beta'=0$ have exactly one common solution, and it lies in $(\C^*)^2$. Hence the system has $4\cdot1=4$ roots, all simple, and $M_+=\MV(P_1,P_2,P_1,P_2)=4$. By Lemma~\ref{n2:L:flatnumbers}, $\alpha(V)=4$, and Theorem~\ref{n2:T:flat} gives $N=4$ and $\Vol(\A(V))=\pi^4$, so $V$ is a Harnack surface. Finally, the pair $\{E,E'\}$ is determined by $V$, and a monomial change $\phi$ followed by a translation transforms it by $\phi$, preserving the index $[\Z^4:(E\cap\Z^4)\oplus(E'\cap\Z^4)]$, which is $1$ for products and $|G|=4$ for $V$.
\end{proof}

\section{Curved Harnack surfaces from isogenies}\label{S:curved}

\subsection{Isogenous images of planes}

\begin{proposition}\label{n4:P:isogeny}
Let $V\subset(\C^*)^4$ be a smooth irreducible real surface with $\Vol(\A(V))=\frac14\pi^4\alpha(V)$, let $\varphi(z)=z^A$ be the homomorphism of tori given by a nonsingular integer matrix $A$, with kernel $K$, and suppose that $kV\cap V=\emptyset$ for every $k\in K\setminus\{1\}$. Then $\varphi(V)$ is a smooth real surface, $N=4$ on the regular values of its amoeba, $\alpha(\varphi(V))=|K|\alpha(V)$, and $\Vol(\A(\varphi(V)))=\frac14\pi^4\alpha(\varphi(V))$.
\end{proposition}

\begin{proof}
$K$ is finite and lies in the unit torus, $\varphi$ is a finite covering, and $\varphi^{-1}(\varphi(V))=\bigsqcup_{k\in K}kV$, so $\varphi|_V$ is a proper injective immersion and $\varphi(V)$ is a smooth real surface. As $\Log\circ\varphi=A\circ\Log$, $\A(\varphi(V))=A(\A(V))$ has volume $|K|\Vol(\A(V))$ and the fibre over $Ax$ has $\frac1{|K|}\sum_kN_{kV}(x)=N_V(x)$ points. For generic $u=\varphi(\tilde u)$, $\varphi^{-1}(\varphi(V)\cap u\overline{\varphi(V)})=\bigcup_{k,k'}kV\cap\tilde uk'\overline V$ has $|K|^2\alpha(V)=|K|\alpha(\varphi(V))$ points.
\end{proof}

\begin{theorem}\label{n4:T:curved}
Let $P=\{z_3=\ell_3(z_1,z_2),\ z_4=\ell_4(z_1,z_2)\}$ be a real plane in general position in $(\C^*)^4$, with $\ell_3,\ell_4$ affine functions with real coefficients, and let $m_3,m_4\ge1$. Then
$V=\{z_3=\ell_3(z_1,z_2)^{m_3},\ z_4=\ell_4(z_1,z_2)^{m_4}\}$
is a smooth real complete intersection with $M_+(V)=\alpha(V)=m_3m_4$, and it is a Harnack surface, $\Vol(\A(V))=\frac14\pi^4m_3m_4$. For every $\psi$ outside a null set the twisted real structure $\rho_\psi$ has exactly $m_3m_4$ fixed points on $V$. If $m_3m_4\ge2$, $V$ is not monomially equivalent to a plane, and $V$ is not flat. Moreover $V$ is the closure of the Hadamard product $\varphi(a)^{-1}\varphi(D_1)\varphi(D_2)$, where $D_1,D_2$ are the leaf lines of $P$ through a regular point $a$ and $\varphi(z)=(z_1,z_2,z_3^{m_3},z_4^{m_4})$; for $(m_3,m_4)=(1,2)$ the curves $\varphi(D_i)$ are conics.
\end{theorem}

\begin{proof}
$V=\varphi(P)$, and $K=\{(1,1,\zeta_3,\zeta_4):\zeta_3^{m_3}=\zeta_4^{m_4}=1\}$. For $k\ne1$, $kP\cap P\subset\{\ell_3\ell_4=0\}$ is empty in the torus, so by Propositions~\ref{P:plane} and~\ref{n4:P:isogeny}, $V$ is smooth and real with $\alpha(V)=m_3m_4$ and $\Vol(\A(V))=\frac14\pi^4m_3m_4$, and Theorem~\ref{n1:T:char} gives the number of fixed points; the equations $z_3-\ell_3^{m_3}$, $z_4-\ell_4^{m_4}$ are graphs, so their differentials are independent. Generic $h_1,h_1'$ on the support of the first are $az_3+p$, $a'z_3+p'$ with $p,p'$ generic of Newton polygon $m_3\Delta$, and eliminating $z_3$ leaves a generic polynomial with Newton polygon $m_3\Delta$; similarly with $m_4\Delta$. They meet in $m_3m_4$ points, so $M_+(V)=m_3m_4$.

Since $\alpha$ is a monomial invariant and planes in general position have $\alpha\le1$, $V$ is not monomially a plane if $m_3m_4\ge2$. That $V$ is not flat follows from Lemma~\ref{L:notflat} below, applied to $A=\mathrm{diag}(1,1,m_3,m_4)$. Finally $\varphi$ is a homomorphism, so the description of planes after Theorem~\ref{n1:T:hadamard} gives the Hadamard product, and for $(m_3,m_4)=(1,2)$ the image of a line is a conic.
\end{proof}

\begin{lemma}\label{L:notflat}
Let $P=c\,P_w$ be a real plane in general position, let $\varphi(z)=z^A$ be an isogeny given by a nonsingular integer matrix $A$ with $kP\cap P=\emptyset$ for $k\in\ker\varphi\setminus\{1\}$, and $V=\varphi(P)$. Then no monomial $z^m$, $m\ne0$, is constant on a leaf curve of $V$, and $V$ is not flat.
\end{lemma}

\begin{proof}
By Proposition~\ref{P:plane}, $P$ is the closure of the Hadamard product of the lines $L_1=\{F_w(\lambda,\mu_0)\}$ and $L_2=\{F_w(\lambda_0,\mu)\}$, since $F_w(\lambda,\mu)=F_w(\lambda,\mu_0)F_w(\lambda_0,\mu)/F_w(\lambda_0,\mu_0)$ coordinatewise, and the fibres of $\Log|_P$ over $\Omega$ are obtained by conjugating $\lambda$ or $\mu$; so, by Proposition~\ref{n2:P:split}, along which the logarithmic tangent plane of $P$ splits as the sum of the logarithmic tangent lines of these two families of lines, the leaf curves of $P$ in Theorem~\ref{n1:T:local} are pieces of the lines $\{\mu=\mu_0\}$ and $\{\lambda=\lambda_0\}$, and the leaf curves of $V$ are their images under $\varphi$, as $\Log\circ\varphi=A\circ\Log$ and $\varphi$ is a local biholomorphism. On $\{\mu=\mu_0\}$, $\mu_0\notin\R$, write $\varphi(z)_i=z^{A_i}$, with $A_i$ the $i$-th row of $A$, so that $\varphi(z)^m=z^{mA}$ for a row vector $m\in\Z^4$; then $\varphi(z)^m=\mathrm{const}\cdot\prod_j(\lambda-w_j)^{m'_j}$ with $m'=mA$, and $m'\ne0$ when $m\ne0$ since $A$ is nonsingular; since the $w_j$ are distinct, this function has a zero or a pole at some $w_j$ and is not constant. The same holds for $\{\lambda=\lambda_0\}$. If $V$ were flat, Proposition~\ref{n1:P:flat} would give $m\ne0$ with $z^m$ constant on a leaf curve of $V$, a contradiction.
\end{proof}

\subsection{Block-triangular isogenies}

\begin{theorem}\label{n5:T:triangular}
Let $P=\{z_3=\ell_3(z_1,z_2),\ z_4=\ell_4(z_1,z_2)\}$ be a real plane in general position, $c_1,\dots,c_4\in\Z$ and $d_3,d_4\ge1$. Then
$V=\{z_3=z_1^{c_1}z_2^{c_2}\ell_3^{d_3},\ z_4=z_1^{c_3}z_2^{c_4}\ell_4^{d_4}\}$
is the image of $P$ under the isogeny with matrix $\begin{pmatrix}I&0\\C&D\end{pmatrix}$, $D=\mathrm{diag}(d_3,d_4)$. It is a smooth real complete intersection and a curved Harnack surface with $M_+=\alpha=d_3d_4$.
\end{theorem}

\begin{proof}
The kernel is $\{(1,1,\zeta_3,\zeta_4):\zeta_3^{d_3}=\zeta_4^{d_4}=1\}$, and $kP\cap P=\emptyset$ for $k\ne1$, so Proposition~\ref{n4:P:isogeny} applies with $\alpha=d_3d_4$; the equations are graphs, the monomial factor $z_1^{c_1}z_2^{c_2}$ only translates the Newton polygons and does not change the elimination of $z_3,z_4$, so $M_+=d_3d_4$ as for Theorem~\ref{n4:T:curved}; and $V$ is curved by Lemma~\ref{L:notflat}, applied to the block-triangular matrix of the isogeny.
\end{proof}

\subsection{Mixing isogenies}
For $N=\begin{pmatrix}n_{11}&n_{12}\\n_{21}&n_{22}\end{pmatrix}$ not diagonal, the image $V=\{z_3=\ell_3^{n_{11}}\ell_4^{n_{12}},\ z_4=\ell_3^{n_{21}}\ell_4^{n_{22}}\}$ of the plane, with negative exponents cleared, is still smooth and, by Propositions~\ref{P:plane} and~\ref{n4:P:isogeny}, a Harnack surface with $\alpha=|\det N|$, because the kernel acts on $(z_3,z_4)$ only and $kP\cap P\subset\{\ell_3\ell_4=0\}$; it is curved by Lemma~\ref{L:notflat}. But the natural complete intersection presentations need not be sharp.

\subsubsection*{The row lattice}

\begin{proposition}\label{n7:P:lattice}
Let $U\in GL_2(\Z)$. The monomial change of coordinates $z_3\mapsto z_3^{u_{11}}z_4^{u_{12}}$, $z_4\mapsto z_3^{u_{21}}z_4^{u_{22}}$ maps the surface of $N$ to the surface of $UN$ and preserves $\alpha$ and the set of values of $M_+$ over presentations. Hence these quantities depend only on the row lattice $\Lambda_N=\Z^2N$. If $\Lambda_N=d_1\Z\oplus d_2\Z$ is rectangular, then $M_+=\alpha$ is attained.
\end{proposition}

\begin{proof}
A torus automorphism commutes with the real structures and transforms Newton polytopes unimodularly. On the surface $z^U=\ell^{UN}$. If $\Lambda_N$ is rectangular, $UN$ is diagonal for some $U$, a negative diagonal entry is made positive by the monomial change $z_i\mapsto z_i^{-1}$, and Theorem~\ref{n5:T:triangular} applies.
\end{proof}

\section{Hadamard products of real-rooted curves}\label{S:hadamardreal}

\subsection{A topological count of fixed points}\label{n6:S:count}

Let $R_j,S_j$ ($j=1,\dots,4$) be finite sets of real numbers, $p_j(\lambda)=\prod_{c\in R_j}(\lambda-c)$, $q_j(\mu)=\prod_{c\in S_j}(\mu-c)$, $F(\lambda,\mu)=(p_j(\lambda)q_j(\mu))_j$, and let $V$ be the closure of the image, assumed to be a surface, and $\delta$ the degree of $F$ onto $V$. Two real lines are the case $R_j=\{w_j\}$, $S_j=\{v_j\}$.

Let $\T=(\R/\pi\Z)^4$, oriented by $d\varphi_1\wedge\dots\wedge d\varphi_4$, $\theta_c(\lambda)=\arg(\lambda-c)$ for $c\in\R$, and $\Phi_R(\lambda)=(\sum_{c\in R_j}\theta_c(\lambda))_j\bmod\pi\in\T$, which maps $\R\setminus\bigcup R_j$ to $0$.

\subsubsection{Fixed points as solutions of an angle equation}

A point $z$ is fixed by $\rho_\psi$ exactly when $\arg z_j\equiv\psi_j/2\pmod\pi$. With $\vartheta=\psi/2$ and $\nu=\bar\mu$, $\theta_c(\mu)=-\theta_c(\nu)$, so $F(\lambda,\mu)$ is fixed if and only if
$$\Phi_R(\lambda)-\Phi_S(\nu)=\vartheta\quad\text{in }\T.\eqno(\dagger)$$
Solutions with $\lambda$ or $\nu$ real require $\vartheta$ in the null image of a surface, so for almost every $\psi$ all solutions have $\lambda,\nu\notin\R$.

Off a proper Zariski closed $Z\subset V$ each point has $\delta$ preimages, and the pairs $(z,\psi)$ with $z\in Z$ fixed by $\rho_\psi$ form a set of real dimension at most two, so for almost every $\psi$
$$\delta\cdot\#\Fix(\rho_\psi|_V)=\#\{(\lambda,\nu)\in(\C\setminus\R)^2:\ (\dagger)\text{ holds}\}.\eqno(\ddagger)$$

\subsubsection{The closed cycle $Y_R$}

$\Phi_R$ extends continuously to the real oriented blow-up of $\overline H$ at $R=\bigcup R_j$ and $\infty$, a closed disc. On the boundary, the real intervals map to $0$; the small detour over a root $c$ from $c-\varepsilon$ to $c+\varepsilon$ maps onto $-\sum_{j:c\in R_j}e_j$, $e_j$ the $j$-th coordinate circle, as $\theta_c$ decreases from $\pi$ to $0$; and the large half circle maps onto $\delta_R(t)=(d_1t,\dots,d_4t)$, $0\le t\le\pi$, $d_j=\#R_j$. So $\partial\Phi_{R*}[H]=\delta_R-\sum_j\sum_{c\in R_j}e_j$. For $H_-$ with its complex orientation the same computation, with angles going from $0$ to $-\pi$ and from $\pi$ to $2\pi$, gives the same boundary, so $Y_R=\Phi_{R*}[H]-\Phi_{R*}[H_-]$ is a closed $2$-cycle, which at $\Phi_R(\lambda)$, $\lambda\notin\R$, is oriented by $s(\lambda)$ times the complex orientation. The support of $Y_R$ is the closure of the rolled coamoeba of the curve $\lambda\mapsto(p_j(\lambda))_j$; for the coamoebas of lines see \cite{NP}.

\begin{lemma}\label{n6:L:class}
In $H_2(\T;\Z)=\Lambda^2\Z^4$ we have $[Y_R]=\sum_{j<k}a_{jk}T_{jk}$, where $T_{jk}$ is the class of the coordinate subtorus in the directions $j,k$, oriented by $d\varphi_j\wedge d\varphi_k$, and
$a_{jk}=\sum_{c\in R_j}\sum_{c'\in R_k}\sign(c'-c)$.
\end{lemma}

\begin{proof}
It suffices to show $\int_{Y_R}d\varphi_j\wedge d\varphi_k=\pi^2a_{jk}$. The pull back of $d\varphi_j\wedge d\varphi_k$ is $\sum_{c\in R_j,c'\in R_k}d\theta_c\wedge d\theta_{c'}$. For $c<c'$, $\lambda\mapsto(\theta_c,\theta_{c'})$ is a diffeomorphism of $H$ onto the triangle $\{0<\theta_c<\theta_{c'}<\pi\}$ of area $\pi^2/2$, orientation preserving, as one checks at $c=-1$, $c'=1$, $\lambda=i$, where the Jacobian is $\frac12$. So $\int_Hd\theta_c\wedge d\theta_{c'}=\sign(c'-c)\pi^2/2$. Conjugation maps $H_-$ to $H$ reversing orientation and preserves $d\theta_c\wedge d\theta_{c'}$, so $\int_{H_-}=-\int_H$ and $\int_{Y_R}d\theta_c\wedge d\theta_{c'}=\sign(c'-c)\pi^2$.
\end{proof}

By Lemma~\ref{n6:L:class}, with $T_{jk}\cdot T_{lm}=\epsilon_{jklm}$, for $[Y_S]=\sum b_{jk}T_{jk}$ we get $I(R,S):=[Y_R]\cdot[Y_S]=a_{12}b_{34}+a_{34}b_{12}-a_{13}b_{24}-a_{24}b_{13}+a_{14}b_{23}+a_{23}b_{14}$.

\begin{theorem}\label{n6:T:count}
For almost every $\psi$, the solutions $(\lambda,\nu)\in(\C\setminus\R)^2$ of $(\dagger)$ counted with the signs
$$\epsilon(\lambda,\nu)=s(\lambda)\,s(\nu)\,\sign\det\bigl[\partial_x\Phi_R(\lambda),\ \partial_y\Phi_R(\lambda),\ \partial_x\Phi_S(\nu),\ \partial_y\Phi_S(\nu)\bigr],$$
where $\partial_x,\partial_y$ are the derivatives along the real and imaginary directions, add up to $I(R,S)$. Consequently
$\#\Fix(\rho_\psi|_V)\ \ge\ |I(R,S)|/\delta\ \text{for almost every }\psi$,
and the number of fixed points is congruent to $I(R,S)$ modulo $2$ when $\delta=1$.
\end{theorem}

\begin{proof}
The solutions of $(\dagger)$ are the intersections of $Y_R$ and $\vartheta+Y_S$. By Sard's theorem almost every $\vartheta$ is a regular value of $(\lambda,\nu)\mapsto\Phi_R(\lambda)-\Phi_S(\nu)$, so the cycles meet transversally, and for almost every $\vartheta$ the one-dimensional boundary pieces are avoided. The local intersection number at a solution is $\epsilon(\lambda,\nu)$ by the description of the orientations, and their sum is $I(R,S)$. The bound and the parity follow, with $(\ddagger)$.
\end{proof}

\subsection{Products of two real lines}\label{SS:twolines}

Let $w,v\in\R^4$ have distinct coordinates and $V_{w,v}=\{z_j=(\lambda-w_j)(\mu-v_j),\ j=1,\dots,4\}$. With $W=(1,\lambda,\mu,\lambda\mu)$ we have $z=MW$ with
$$M=\begin{pmatrix}w_1v_1&-v_1&-w_1&1\\ \vdots&\vdots&\vdots&\vdots\\ w_4v_4&-v_4&-w_4&1\end{pmatrix}.$$

\begin{proposition}\label{n5:P:rank}
$\det M=0$ if and only if there is a real M\"obius transformation $g$ with $v_j=g(w_j)$ for all $j$; then $g$ is unique and $M$ has rank three.
If $g$ is affine, $v_j=aw_j+b$, then $V_{w,v}=a\,P_w$ is a real plane in general position and the map $(\lambda,\mu)\mapsto z$ has degree two. If $g$ is not affine, $V_{w,v}$ is a smooth quadric surface in the hyperplane $\{r\cdot z=0\}$ through the origin, where $r\ne0$ and $rM=0$, and the parametrization is injective. If $\det M\ne0$, $V_{w,v}$ is the hyperplane--quadric section $\{h\cdot z=1,\ Q(z)=0\}$ with $h$ the first row of $M^{-1}$ and $Q(z)=(M^{-1}z)_1(M^{-1}z)_4-(M^{-1}z)_2(M^{-1}z)_3$, and the parametrization is injective. In the last two cases, that is off the affine locus $\{v_j=aw_j+b\}$, each of the five coordinate hyperplanes of $\PP^4$ meets $\overline{V_{w,v}}$ in two lines.
\end{proposition}

\begin{proof}
With $\hat W=(\lambda_0\mu_0,\lambda\mu_0,\lambda_0\mu,\lambda\mu)$ the map $(\lambda,\mu)\mapsto\hat W$ is the Segre isomorphism of $\PP^1\times\PP^1$ onto the smooth quadric $Q_0=\{W_1W_4=W_2W_3\}\subset\PP^3$, and $\overline{V_{w,v}}$ is the image of $Q_0$ under the linear map $L(\hat W)=(\hat W_1,M\hat W)$ to $\PP^4$. A vector $c=(c_0,c_1,c_2,c_3)$ lies in $\ker M$ exactly when $v_j(c_0w_j-c_1)=c_2w_j-c_3$ for all $j$. If $c\ne0$, then $(c_0,c_1)\ne0$, since otherwise $c_2w_j=c_3$ at four distinct points; and $(c_2,c_3)$ is not proportional to $(c_0,c_1)$, since otherwise $v_j$ would take the same value for the at least three $j$ with $c_0w_j\ne c_1$. So $g(x)=(c_2x-c_3)/(c_0x-c_1)$ is a real M\"obius transformation, its numerator and denominator have no common zero, hence $c_0w_j\ne c_1$ for all $j$ and $v_j=g(w_j)$. Conversely $v_j=(aw_j+b)/(cw_j+d)$ gives the kernel vector $(c,-d,a,-b)$. Two independent kernel vectors would give two M\"obius maps agreeing at four points, which coincide; so $\ker M$ is a line and $g$ is unique.

The map $g$ is affine exactly when $c_0=0$. If $g$ is affine, $\mu-aw_j-b=a(\mu'-w_j)$ with $\mu'=(\mu-b)/a$, so $z=a\,F_w(\lambda,\mu')$ and $V_{w,v}=a\,P_w$; the five lines of $P_w$ are tangent to one smooth conic, so no three are concurrent, and Proposition~\ref{P:plane} applies. If $g$ is not affine, $\ker L=\{\hat W:\hat W_1=0,\ M\hat W=0\}=0$ since $\ker M$ is spanned by $c$ with $c_0\ne0$, so $L$ maps $\PP^3$ isomorphically onto the hyperplane $\{r\cdot Z=0\}$ of $\PP^4$, and $\overline{V_{w,v}}=L(Q_0)$ is a smooth quadric surface, injectively parametrized. If $\det M\ne0$, $W=M^{-1}z$ satisfies $W_1=1$ and $W_1W_4=W_2W_3$, which characterize the image, with $\lambda=W_2$, $\mu=W_3$. Off the affine locus $L$ is injective on $Q_0$ and maps the sections $\{\lambda=w_j\}\cup\{\mu=v_j\}$ of $Z_j=0$, and $\{\lambda_0=0\}\cup\{\mu_0=0\}$ of $Z_0=0$, to pairs of lines.
\end{proof}

In the affine case $V_{w,v}$ is a translate of the Hadamard square of a line, which is a plane by \cite[Theorem~3.4]{BCK}; the degree of Hadamard products of linear spaces is computed in \cite[Theorem~6.8]{BCK}. Quadric surfaces of $\PP^3$ which are Hadamard products of two lines are studied in \cite{ABO}, where they are shown to be smooth and tangent to all coordinate planes; this is the phenomenon behind the last statement of Proposition~\ref{n5:P:rank}.

\subsection{The cells of $\overline{\Mcal}_{0,5}(\R)$ and the pentagram theorem}\label{n6:S:lines}

Assume $w_1<w_2<w_3<w_4$ and put $w_0=v_0=\infty$. Then $w$ and $v$ are points of $\Mcal_{0,5}(\R)$, whose $12$ connected components, the \emph{cells}, are indexed by the dihedral orders of the labels $0,\dots,4$, that is by the Hamiltonian cycles of $K_5$ \cite{De}. The cell of $w$ is $(0,1,2,3,4)$. We encode the position of $v$ by the permutation $\sigma$, $\sigma_j$ the rank of $v_j$ among $v_1,\dots,v_4$ counted from $0$, and call $\sigma$ an \emph{oriented cell}. The substitution $v\mapsto-v$, which reverses the cyclic order, realizes $\sigma\mapsto3-\sigma$ and does not change the cell; so each of the $12$ cells corresponds to two of the $24$ oriented cells.

Two Hamiltonian cycles of $K_5$ share $e=5,3,2$ or $0$ edges; $e=5$ is the pentagon type and $e=0$ the pentagram type, since the complement of a Hamiltonian cycle is the star $(0,2,4,1,3)$. Relative to the cell of $w$ there are one pentagon cell, five cells with $e=3$, five with $e=2$ and one pentagram cell, $(0,3,1,4,2)$, whose two oriented cells are $\sigma=(1,3,0,2)$ and $\sigma=(2,0,3,1)$.

For two lines $a_{jk}=\sign(w_k-w_j)=1$ for $j<k$ and $b_{jk}=\sign(\sigma_k-\sigma_j)$, so $I=b_{34}+b_{12}-b_{24}-b_{13}+b_{23}+b_{14}$ depends only on the oriented cell $\sigma$, and changes sign under $\sigma\mapsto3-\sigma$. Evaluating this formula for the $24$ oriented cells gives $I=\pm2$ for the two oriented cells of the pentagon cell and for the ten oriented cells of the five cells with $e=2$, $I=0$ for the ten oriented cells of the five cells with $e=3$, and $I=4$ for $\sigma=(1,3,0,2)$, $I=-4$ for $\sigma=(2,0,3,1)$, the two oriented cells of the pentagram cell.

Off the affine locus $V_{w,v}$ is a smooth quadric surface in a hyperplane, $\delta=1$, and $\alpha(V_{w,v})=4$: $\alpha\le4$ by B\'ezout's theorem in $\PP^4$, and equality holds by Theorem~\ref{FT:T:alpha}, whose proof uses only Lemma~\ref{L:noinfinity}, the computation of $\Sigma(v)$ in the proof of Theorem~\ref{T:unequalB} and the theorem of Sturmfels and Tevelev, and none of the results of the present section, so that the forward reference is not circular. In the pentagram type, which is the case used below, equality also follows directly: $\#\Fix(\rho_\psi|_V)\ge|I|=4$ by Theorem~\ref{n6:T:count}, and $\#\Fix(\rho_\psi|_V)\le\alpha(V)\le4$. On the affine locus, which meets only the pentagon cell (Theorem~\ref{T:signall}), $V$ is a plane and $\delta=2$.

\begin{corollary}\label{n6:C:lines}
Off the affine locus, $\#\Fix(\rho_\psi|_V)\ge|I|$ for almost every $\psi$. In the pentagram type $\#\Fix(\rho_\psi|_V)=4=\alpha(V)$ for almost every $\psi$, so $\Mcal(V)=\pi^4\alpha(V)$. In the pentagon type and in the types with $e=2$ there are at least two fixed points, which is half of $\alpha$.
\end{corollary}

\begin{proof}
The first statement is Theorem~\ref{n6:T:count} with $\delta=1$. In the pentagram type $|I|=4$, and $\#\Fix\le\alpha=4$ always, so equality holds. The last statement is $|I|=2$.
\end{proof}

\subsubsection{Four-to-one in the pentagram type}

Let $(\lambda_1,\mu_1)$, $(\lambda_2,\mu_2)$ with nonreal coordinates have the same image under $\Log\circ F$. The four points $(\lambda_1^{(\pm)},\mu_1^{(\pm)})$ obtained by conjugating coordinates have the same image, and $F$ is injective, so the fibre has at least four points. The equations $|\lambda_1-w_j||\mu_1-v_j|=|\lambda_2-w_j||\mu_2-v_j|$ read $f(w_j)=g(v_j)$, $j=0,\dots,4$, with $f(t)=|t-\lambda_1|^2/|t-\lambda_2|^2$ and $g(s)=|s-\mu_2|^2/|s-\mu_1|^2$, smooth on $\R\PP^1$ with $f(\infty)=g(\infty)=1$.

The numerator and denominator of $f$ are real quadratics without real roots, so either they are equal and $f\equiv1$, which means $\lambda_2\in\{\lambda_1,\bar\lambda_1\}$, or $f$ has degree $2$ and, by Riemann--Hurwitz, exactly two critical points, which must be its maximum and minimum on $\R\PP^1$; then $f$ is strictly monotone on the two arcs between them, and we call it unimodal. The same holds for $g$, and $f\equiv1$ if and only if $g\equiv1$, since $|v_j-\mu_2|^2-|v_j-\mu_1|^2$ is affine in $v_j$.

If $f\equiv g\equiv1$, $(\lambda_2,\mu_2)$ is one of the four points. Otherwise $c_j=f(w_j)=g(v_j)$ is a cyclic sequence which is unimodal along the cyclic order of the $w_j$ and along that of the $v_j$, and takes no value three times.

\begin{lemma}\label{n6:L:arcs}
Let $C$ and $C'$ be two Hamiltonian cycles of $K_5$ with no common edge, that is, a pentagon and its pentagram. There is no sequence $(c_0,\dots,c_4)$ of real numbers, taking no value three or more times and not constant, which is unimodal along both $C$ and $C'$.
\end{lemma}

\begin{proof}
For unimodal sequences every superlevel set $\{j:c_j\ge t\}$ is an arc. An arc of $C$ with two or three vertices is not an arc of $C'$, since an edge of $C$ is not an edge of $C'$. So the superlevel sets have $0,1,4$ or $5$ elements, and the size jumps by at least $3$ at some value, which is then taken three times.
\end{proof}

\begin{theorem}\label{n6:T:pentagram}
Let $V=V_{w,v}$ be a Hadamard product of two real lines of pentagram type. Then $V$ is a smooth hyperplane--quadric section of $(\C^*)^4$, two points $F(\lambda,\mu)$ and $F(\lambda',\mu')$ with nonreal parameters have the same image under $\Log$ only if $\lambda'\in\{\lambda,\bar\lambda\}$ and $\mu'\in\{\mu,\bar\mu\}$, the fibre of the amoeba map over every regular value consists of exactly four points, $\#\Fix(\rho_\psi|_V)=4$ for almost every $\psi$, and $\alpha(V)=M_+(V)=4$. Consequently $\Vol(\A(V))=\pi^4=\frac14\pi^4M_+(V)$ and $V$ is a Harnack surface.
\end{theorem}

\begin{proof}
A real M\"obius transformation preserves the cyclic order of four points of $\R\PP^1$ up to reversal; we compare the finite labels only, since a M\"obius transformation need not fix $\infty$. The cyclic order of $v_1,\dots,v_4$ is $(1,4,2,3)$, up to reversal, for both oriented pentagram cells, which differs from the order $(1,2,3,4)$ of $w$ even up to reversal. So $v$ is not a M\"obius image of $w$, and $V$ is the smooth complete intersection $\{h\cdot z=1,\ Q=0\}$. The statement on nonreal parameters follows from Lemma~\ref{n6:L:arcs}. Over a regular value every point of the fibre is regular, so its parameters are nonreal by Lemma~\ref{L:logtangent}, a real $\lambda$ putting the real vector $(1/(\lambda-w_j))_j$ into the logarithmic tangent plane, and similarly for $\mu$; hence the fibre over a regular value consists of exactly four points. For the fibres through arbitrary parameters, including those with a real coordinate, see Theorem~\ref{H:T:pentagram}(a). The fixed point count follows from Corollary~\ref{n6:C:lines}. The Newton polytopes of $h\cdot z-1$ and $Q$ lie in $\Delta$ and $2\Delta$, so $M_+(V)\le\MV(\Delta,\Delta,2\Delta,2\Delta)=4\le\alpha$. Hence $\Vol(\A(V))=\frac14\Mcal(V)=\pi^4$.
\end{proof}

\section{The converse of the pentagram principle}\label{S:converse}

\label{n7:S:conv0}

\subsection{The Jacobian of the amoeba map}

Let $D=H\times H$ and $G=\Log\circ F:D\to\R^4$. Write $\lambda=x+iy$, $\mu=x'+iy'$, $y,y'>0$, $P_j=|\lambda-w_j|^2$ and $Q_j=|\mu-v_j|^2$.

\begin{proposition}\label{n7:P:jac}
The Jacobian determinant of $G$ with respect to $(x,y,x',y')$ is
$$\det dG=\frac{y\,y'}{\prod_jP_jQ_j}\,\Delta(\lambda,\mu),\qquad \Delta=\det\bigl[\,w_jQ_j,\ Q_j,\ v_jP_j,\ P_j\,\bigr]_{j=1,\dots,4},$$
where the bracket denotes the $4\times4$ matrix whose $j$-th row is written. In particular $\det dG$ and $\Delta$ have the same sign on $D$.
\end{proposition}

\begin{proof}
The $j$-th row of $dG$ is $((x-w_j)/P_j,y/P_j,(x'-v_j)/Q_j,y'/Q_j)$. Taking out $y,y'$, subtracting $x/y$ times the second column from the first and $x'/y'$ times the fourth from the third, changing signs, and multiplying the rows by $P_jQ_j$ gives the formula.
\end{proof}

A vector $(h,k)\in\C^2$ lies in $\ker dG$ exactly when $\phi(w_j)=-\gamma(v_j)$, $j=0,\dots,4$, with $\phi(t)=\operatorname{Re}(h/(\lambda-t))$, $\gamma(s)=\operatorname{Re}(k/(\mu-s))$, which vanish at $\infty$; as $\phi(t)=(\operatorname{Re}(h\bar\lambda)-t\operatorname{Re}h)/|t-\lambda|^2$, $\phi\equiv0$ only for $h=0$.

\subsection{The limits $\lambda\to w_a$}

Fix $a\in\{1,2,3,4\}$ and let the other three labels in increasing order be $(j_1,j_2,j_3)$. Put $u_j=w_j-w_a$ and
$$E_a(\mu)=\det\Bigl[\frac{Q_j}{u_j},\ v_j,\ 1\Bigr]_{j=j_1,j_2,j_3}=\sum_{\mathrm{cyc}}\frac{Q_j}{u_j}\,(v_k-v_l),$$
the sum running over the cyclic rotations $(j,k,l)$ of $(j_1,j_2,j_3)$.

\begin{lemma}\label{n7:L:limit}
As $\lambda\to w_a$ in $H$, $\Delta(\lambda,\mu)$ converges, uniformly for $\mu$ in compact subsets of $\overline H$, to $\epsilon_aQ_a\prod_{j\ne a}u_j^2\,E_a(\mu)$ with a sign $\epsilon_a=\pm1$ independent of $\mu$. Consequently, if $E_a$ takes both signs on $H$, then $\Delta$ takes both signs on $D$.
\end{lemma}

\begin{proof}
As $\lambda\to w_a$, $P_a\to0$ and $P_j\to u_j^2$ for $j\ne a$, so the row $a$ of the matrix of $\Delta$ tends to $(w_aQ_a,Q_a,0,0)$. Expanding along it gives $\pm Q_a(w_aM_1-M_2)$, with $M_1,M_2$ the minors of the other rows without the first or second column, and $w_aM_1-M_2=\pm\det[(w_a-w_j)Q_j,v_ju_j^2,u_j^2]_{j\ne a}=\pm\prod_{j\ne a}u_j^2E_a$. As $Q_a>0$ on $H$, opposite signs of $E_a$ at two points give opposite signs of $\Delta$ for $\lambda$ near $w_a$.
\end{proof}

Since $Q_j=A-2x'v_j+v_j^2$ with $A=|\mu|^2$, the function $E_a$ is affine in $(A,x')$, and it extends continuously to the real axis, where it equals the polynomial $e_a(t)=\det[(t-v_j)^2/u_j,\ v_j,\ 1]_{j\ne a}$ of degree at most two. If $e_a$ takes both signs on $\R$, then $E_a$ takes both signs on $H$, and by Lemma~\ref{n7:L:limit} the function $\Delta$ takes both signs on $D$. Exchanging the roles of $\lambda$ and $\mu$, and of $w$ and $v$, gives the same statements for the limits $\mu\to v_a$, with the polynomial $e_a^*(t)=\det[(t-w_j)^2/(v_j-v_a),\ w_j,\ 1]_{j\ne a}$; this exchange is a diffeomorphism of $D$ composed with a linear isomorphism of the target, so it preserves sign changes and folds of the Jacobian.

\subsection{A sign criterion}\label{SS:criterion}

We keep $w_1<w_2<w_3<w_4$ and the permutation $\sigma$ of Section~\ref{n6:S:lines}. For $a\in\{1,2,3,4\}$ let $J=\{1,2,3,4\}\setminus\{a\}$, ordered increasingly, and put
$$\delta_a=\det\bigl[w_j,\ v_j,\ 1\bigr]_{j\in J},\qquad P_a=\prod_{i<j,\ i,j\in J}(v_j-v_i),\qquad \eta_a=\sign\prod_{j\in J}(v_j-v_a).$$
For three distinct nodes $x_j$ and values $y_j$, $j\in J$, we use the second divided difference $y[x]=\sum_{j\in J}y_j/\omega_j'$ with $\omega'_j=\prod_{i\in J,\,i\ne j}(x_j-x_i)$, and the identity $\det[y_j,x_j,1]_{j\in J}=-y[x]\prod_{i<j}(x_j-x_i)$, which is the Lagrange form of the Vandermonde expansion; a function of the form $y_j=\alpha+\beta x_j$ has $y[x]=0$.

\begin{lemma}\label{L:ea}
The polynomial $e_a$ takes both signs on $\R$ if and only if $\delta_aP_a\prod_{j\in J}(w_j-w_a)<0$, and $e_a^*$ takes both signs on $\R$ if and only if $\eta_a\delta_a>0$. If $\delta_a=0$, neither of them takes both signs.
\end{lemma}

\begin{proof}
Put $u_j=w_j-w_a$ and $\omega'_j=\prod_{i\in J,i\ne j}(v_j-v_i)$. By the identity above, $e_a(t)=-P_a\,q(t)$ with $q(t)=\sum_{j\in J}\rho_j(t-v_j)^2$ and $\rho_j=1/(u_j\omega'_j)$. Write $q(t)=Rt^2-2St+T_0$ with $R=\sum\rho_j$, $S=\sum\rho_jv_j$, $T_0=\sum\rho_jv_j^2$; then $K:=RT_0-S^2=\sum_{i<j}\rho_i\rho_j(v_i-v_j)^2$. If $R\ne0$, $q$ takes both signs exactly when its discriminant $4(S^2-RT_0)$ is positive, that is $K<0$; if $R=0$, then $K=-S^2$ and $q$ is affine, nonconstant exactly when $K<0$. So in all cases $q$, hence $e_a$, takes both signs if and only if $K<0$. For $J=\{i,j,k\}$ we have $\omega'_i\omega'_j=-(v_i-v_j)^2(v_k-v_i)(v_k-v_j)$, so the term of $K$ indexed by $\{i,j\}$ is $-u_k/(u_iu_ju_k\,\omega'_k)$, and $K=-\bigl(\prod_Ju_j\bigr)^{-1}u[v]$, where $u[v]$ is the divided difference of $j\mapsto u_j$ on the nodes $v_j$. As $u_j=w_j-w_a$, $u[v]=w[v]=-\delta_a/P_a$. Hence $K=\delta_a/(P_a\prod_Ju_j)$, which gives the first statement and shows that $K=0$ when $\delta_a=0$. For $e_a^*$ exchange $w$ and $v$: the determinant becomes $\det[v_j,w_j,1]=-\delta_a$, the product $\prod_{i<j}(w_j-w_i)$ is positive, and $\prod_J(v_j-v_a)$ has the sign $\eta_a$, so the condition reads $-\delta_a\eta_a<0$.
\end{proof}

\begin{lemma}\label{L:parity}
For every $a$, $(-1)^{a-1}\sign P_a=\sign(\sigma)\,\eta_a$.
\end{lemma}

\begin{proof}
The sign of $\sigma$ is $(-1)^{\mathrm{inv}}$, where $\mathrm{inv}$ counts the pairs $i<j$ with $v_i>v_j$. The pairs not containing $a$ contribute $\sign P_a$. Let $x$ be the number of $j<a$ with $v_j<v_a$. The pairs containing $a$ which are inversions are the $a-1-x$ labels $j<a$ with $v_j>v_a$ and the $\sigma_a-x$ labels $j>a$ with $v_j<v_a$, where $\sigma_a$ is the number of $j$ with $v_j<v_a$; their number is congruent to $a-1+\sigma_a$ modulo $2$. Since $\eta_a=(-1)^{\sigma_a}$, we get $\sign(\sigma)=\sign P_a\,(-1)^{a-1}\eta_a$.
\end{proof}

Since $\prod_J(w_j-w_a)$ has the sign $(-1)^{a-1}$, Lemmas~\ref{L:ea} and~\ref{L:parity} say that $e_a$ takes both signs if and only if $\sign(\sigma)\,\eta_a\delta_a<0$, and $e_a^*$ if and only if $\eta_a\delta_a>0$. We also need the sign of $\delta_a$ when the values $v_j$, $j\in J$, are not monotone in the order of the labels. For $J=\{j_1<j_2<j_3\}$ the identity
$\delta_a=(w_{j_2}-w_{j_1})(v_{j_3}-v_{j_2})+(w_{j_3}-w_{j_2})(v_{j_1}-v_{j_2})$
shows that $\delta_a>0$ if $v_{j_2}$ is the smallest of the three values, and $\delta_a<0$ if it is the largest.

\begin{theorem}\label{T:signall}
Let $(w,v)$ lie in a cell which is not of pentagram type, and suppose that $v$ is not of the form $v_j=cw_j+c'$, $j=1,\dots,4$. Then for some $a\in\{1,2,3,4\}$ one of the polynomials $e_a$, $e_a^*$ takes both signs on $\R$, and $\det dG$ takes both signs on $D$. The excluded affine locus meets only the pentagon cell, that is, the oriented cells $\sigma=(0,1,2,3)$ and $(3,2,1,0)$.
\end{theorem}

\begin{proof}
An affine map $t\mapsto ct+c'$ preserves or reverses the order of the four values, so the affine locus lies in the oriented cells $\sigma=(0,1,2,3)$ and $(3,2,1,0)$, which form the pentagon cell. If $\sigma$ is even, the criterion above shows that $e_a$ or $e_a^*$ takes both signs as soon as $\delta_a\ne0$. The four minors $\delta_a$ of the $4\times3$ matrix $[w,v,\mathbf 1]$ all vanish exactly when this matrix has rank two, that is, since $w$ and $\mathbf 1$ are independent, when $v$ lies in the span of $w$ and $\mathbf 1$; this is the affine locus. So the even oriented cells are settled.

If $\sigma$ is odd, both conditions read $\eta_a\delta_a>0$. There are twelve odd permutations of $\{0,1,2,3\}$, two of which, $(1,3,0,2)$ and $(2,0,3,1)$, are the oriented cells of the pentagram cell; the other ten are $(0,1,3,2)$, $(0,2,1,3)$, $(0,3,2,1)$, $(1,0,2,3)$, $(1,2,3,0)$ and their images under $\sigma\mapsto3-\sigma$. The substitution $v\mapsto-v$, that is $\mu\mapsto-\mu$, realizes $\sigma\mapsto3-\sigma$ and changes the signs of both $\delta_a$ and $\eta_a$, so it preserves the condition $\eta_a\delta_a>0$, and it suffices to treat the five permutations listed. For $\sigma=(0,1,3,2)$ take $a=2$: the ranks of $v_1,v_3,v_4$ are $0,3,2$, so the middle value is the largest and $\delta_2<0$, while $v_2$ has rank $1$, so $\eta_2=\sign\bigl((v_1-v_2)(v_3-v_2)(v_4-v_2)\bigr)=-1$. For $\sigma=(0,2,1,3)$ take $a=1$: the ranks of $v_2,v_3,v_4$ are $2,1,3$, so $\delta_1>0$, and $v_1$ is the smallest value, so $\eta_1=1$. For $\sigma=(0,3,2,1)$ take $a=2$: the ranks of $v_1,v_3,v_4$ are $0,2,1$, so $\delta_2<0$, and $v_2$ is the largest value, so $\eta_2=-1$. For $\sigma=(1,0,2,3)$ take $a=3$: the ranks of $v_1,v_2,v_4$ are $1,0,3$, so $\delta_3>0$, and $v_3$ has rank $2$, so $\eta_3=\sign\bigl((v_1-v_3)(v_2-v_3)(v_4-v_3)\bigr)=1$. For $\sigma=(1,2,3,0)$ take $a=1$: the ranks of $v_2,v_3,v_4$ are $2,3,0$, so $\delta_1<0$, and $v_1$ has rank $1$, so $\eta_1=-1$. In all five cases $\eta_a\delta_a>0$, for every configuration of the cell. The sign change of $\det dG$ follows from Lemma~\ref{n7:L:limit} and its version for $\mu\to v_a$, since $\det dG$ and $\Delta$ have the same sign by Proposition~\ref{n7:P:jac}.
\end{proof}

In the odd oriented cells the argument uses only the orders; on the affine locus every $e_a$ and $e_a^*$ has a double root, since $\delta_a=0$ gives $K=0$; and in the two oriented pentagram cells all the inequalities $\eta_a\delta_a>0$ fail, in accordance with Theorem~\ref{n6:T:pentagram}.

\subsection{From a sign change to the failure of four-to-one}

\begin{lemma}\label{n7:L:fold}
Assume that $(w,v)$ is off the affine locus. Suppose that at a point $z_0\in D$ the differential $dG$ has rank $3$, $\det dG(z_0)=0$, and the derivative of $\det dG$ along a kernel vector of $dG(z_0)$ is not zero. Then there is a nonempty open set $U\subset\R^4$ over which every fibre of $\Log|_V$ has at least $8$ points, $\Vol(\A(V))<\frac14\Mcal(V)$, and $V$ is not a Harnack surface.
\end{lemma}

\begin{proof}
These are Whitney's conditions for a fold, introduced in \cite{Wh} for maps of the plane and valid for maps between manifolds of the same dimension \cite{GG}: near $z_0$, $G(u)=(u_1,u_2,u_3,u_4^2)$ in suitable coordinates, so the points $G(u)$ with $u_4\ne0$ small form an open set $U$ with two preimages near $z_0$. Each preimage gives four points of $V$ by conjugating the parameters, and $F$ is injective off the affine locus by Proposition~\ref{n5:P:rank}, so the fibres over $U$ have at least $8$ points, and $\frac14\Mcal(V)\ge\Vol(\A(V))+\Vol(U)$.
\end{proof}

\subsection{The fold condition near the roots}\label{SS:foldlimit}

Let $(w,v)$ be as in Theorem~\ref{T:signall}, $a$ the label it provides, and exchange $\lambda$ and $\mu$ if necessary, so that $e_a$ takes both signs on $\R$. The zero set of $E_a=\alpha_0|\mu|^2-2\alpha_1\operatorname{Re}\mu+\alpha_2$ in $H$ is then a half circle $\Gamma_a$ orthogonal to $\R$ whose endpoints are the two roots of $e_a$, or, if $\alpha_0=0$, the vertical half line over the root of $e_a$. The gradient $(2\alpha_0\operatorname{Re}\mu-2\alpha_1,\ 2\alpha_0\operatorname{Im}\mu)$ does not vanish on $\Gamma_a$, so $E_a$ changes sign transversally across $\Gamma_a$. For $\mu\in\Gamma_a$ consider the linear system in $(h_0,k_0)\in\R\times\C$
$$\frac{h_0}{w_a-w_j}+\operatorname{Re}\frac{k_0}{\mu-v_j}=0,\qquad j\ne a,\eqno(\ast)$$
which has a solution unique up to a factor (Lemma~\ref{L:kernelclosed}), let $\Delta_a=\lim_{\lambda\to w_a}\Delta$ as in Lemma~\ref{n7:L:limit}, and define the limiting fold function $F_a(\mu)=h_0\,\partial_x\Delta(w_a,0,\mu)+d\Delta_a(\mu)(k_0)$, where $x=\operatorname{Re}\lambda$.

\begin{proposition}\label{P:foldlimit}
If $F_a(\mu^*)\ne0$ at a point $\mu^*\in\Gamma_a$, then for every small $\varepsilon>0$ the map $G$ has a fold at a point $z_\varepsilon\in D$ with $|z_\varepsilon-(w_a+i\varepsilon,\mu^*)|=O(\varepsilon)$. Consequently, if $(w,v)$ is off the affine locus, $V$ is not a Harnack surface.
\end{proposition}

\begin{proof}
With $\lambda=w_a+\zeta$, $\zeta=x-w_a+iy$, the entry $P_a=|\zeta|^2$ is of second order, so $\Delta=\Delta_a(\mu)+(x-w_a)\partial_x\Delta(w_a,0,\mu)+O(|\zeta|^2)$ and $\partial_y\Delta=O(y)$. As $\Delta_a=\epsilon_aQ_a\prod_{j\ne a}u_j^2E_a$ vanishes transversally along $\Gamma_a$, the zero set $Z$ of $\Delta$ contains a point $z_\varepsilon$ with $\lambda=w_a+i\varepsilon+O(\varepsilon^2)$, $\mu=\mu^*+O(\varepsilon)$. A normalized kernel vector $(h,k)$ of $dG$ at $z_\varepsilon$ has $\operatorname{Im}h=O(\varepsilon)$ by the equation $j=a$, whose coefficient is of size $1/\varepsilon$, and the other equations converge to $(\ast)$, of rank $2$; so $(h,k)\to(h_0,k_0)$. Since $\det dG$ is a positive multiple of $\Delta$, the fold condition is $d\Delta(h,k)\ne0$, and $d\Delta(h,k)\to F_a(\mu^*)$. Lemma~\ref{n7:L:fold} concludes.
\end{proof}

\subsection{A closed form of the limiting fold function}\label{SS:closedform}

For the cyclic rotations $(j,k,l)$ of the increasing triple of labels different from $a$ put $c_j=v_k-v_l$, so that $E_a=\sum_{\mathrm{cyc}}c_jQ_j/u_j$, and define $E_a^{(2)}=\sum_{\mathrm{cyc}}c_jQ_j/u_j^2$ and $\Pi_a=\prod_{j\ne a}u_j^2$.

\begin{lemma}\label{L:kernelclosed}
At every point $\mu=x'+iy'$ of $\Gamma_a$ the system $(\ast)$ has rank $2$, its solutions are the multiples of $(1,\kappa_1+i\kappa_2)$, where $A'+B't$ is the affine function with $A'+B'v_j=Q_j(\mu)/u_j$ for $j\ne a$, $\kappa_1=-B'$ and $\kappa_2=(A'+B'x')/y'$, and $dQ_j(\mu)(k_0)=2Q_j(\mu)/u_j$ for $j\ne a$.
\end{lemma}

\begin{proof}
For $k=\kappa_1+i\kappa_2$, $\operatorname{Re}(k/(\mu-v_j))=(\kappa_1(x'-v_j)+\kappa_2y')/Q_j$, so with $h_0=1$ the equations $(\ast)$ say that the affine function $t\mapsto(\kappa_1x'+\kappa_2y')-\kappa_1t$ takes the values $Q_j/u_j$ at the three points $v_j$, which is possible exactly when $E_a(\mu)=\det[Q_j/u_j,v_j,1]=0$. If $h_0=0$, an affine function vanishes at three points, so $k_0=0$. Finally $dQ_j(\mu)(k)=2(\kappa_1(x'-v_j)+\kappa_2y')=2Q_j/u_j$.
\end{proof}

\begin{proposition}\label{P:closedform}
On $\Gamma_a$, with $h_0=1$, $F_a(\mu)=4\,\epsilon_a\,Q_a(\mu)\,\Pi_a\,E_a^{(2)}(\mu)$.
\end{proposition}

\begin{proof}
Subtracting $w_a$ times the second column from the first, the rows of the matrix of $\Delta$ become $(u_jQ_j,Q_j,v_jP_j,P_j)$ for $j\ne a$ and $(0,Q_a,v_aP_a,P_a)$; on $y=0$, $P_a=(x-w_a)^2$, so expanding along the row $a$ gives $\Delta(x,0,\mu)=\epsilon_aQ_aM(x,\mu)+O((x-w_a)^2)$ with $M=\det[u_jQ_j,v_jP_j,P_j]_{j\ne a}$ and $P_j=(w_j-x)^2$. At $x=w_a$, dividing the row $j$ by $u_j^2$ gives $M=\Pi_aE_a$. Since $\partial_xP_j=-2u_j$, the derivative $\partial_xM$ is the sum over $j$ of the determinants with the row $j$ replaced by $(0,-2u_jv_j,-2u_j)$; after dividing the rows by $u_i^2$ and writing $(Q_j/u_j,v_j,1)=(0,v_j,1)+\frac{Q_j}{u_j}(1,0,0)$ we get $\partial_xM=-2\Pi_aE_a\sum_j1/u_j+2\Pi_aE_a^{(2)}$, which is $2\Pi_aE_a^{(2)}$ on $\Gamma_a$. On $\Gamma_a$ also $d\Delta_a(k_0)=\epsilon_a\Pi_aQ_a\,dE_a(k_0)$, and $dE_a(k_0)=\sum c_j\,dQ_j(k_0)/u_j=2E_a^{(2)}$ by Lemma~\ref{L:kernelclosed}. Adding gives the formula.
\end{proof}

\begin{lemma}\label{L:E2nonzero}
$E_a^{(2)}$ vanishes at most at one point of $\Gamma_a$.
\end{lemma}

\begin{proof}
For weights $\omega_j$, $\sum\omega_jc_jQ_j$ is the affine function of $(A,x')$ with coefficients $$L(\omega)=\Bigl(\sum\omega_jc_j,\ -2\sum\omega_jc_jv_j,\ \sum\omega_jc_jv_j^2\Bigr),$$ and $L$ is injective, its matrix being a Vandermonde matrix of the distinct $v_j$ with columns multiplied by $c_j\ne0$. The weights $(1/u_j)$ and $(1/u_j^2)$ are independent since the $u_j$ are distinct and nonzero, so $E_a^{(2)}$ is not a multiple of $E_a$, and its zero line in the $(A,x')$-plane meets the line $\{E_a=0\}$, which contains $\Gamma_a$, in at most one point.
\end{proof}

\begin{theorem}\label{T:fullconverse}
Let $(w,v)$ be a configuration off the affine locus in a cell which is not of pentagram type. Then the amoeba map of $V_{w,v}$ has a fold at a point with nonreal parameters, it is not four-to-one on a nonempty open set, $\Vol(\A(V_{w,v}))<\frac14\Mcal(V_{w,v})$, and $V_{w,v}$ is not a Harnack surface.
\end{theorem}

\begin{proof}
The configuration is not on the affine locus, so Theorem~\ref{T:signall} applies and $\Gamma_a$ is a nonempty half circle or half line. By Lemma~\ref{L:kernelclosed}, Proposition~\ref{P:closedform} and Lemma~\ref{L:E2nonzero}, and since $Q_a>0$ and $\Pi_a>0$, $F_a$ vanishes at most at one point of $\Gamma_a$; choose $\mu^*$ with $F_a(\mu^*)\ne0$ and apply Proposition~\ref{P:foldlimit}.
\end{proof}

\begin{corollary}\label{C:principle}
Let $w,v\in\R^4$ have distinct coordinates. Then $V_{w,v}$ is a Harnack surface if and only if the pair of cells is of pentagram type or $v$ lies on the affine locus $v_j=aw_j+b$; in the second case $V_{w,v}$ is a real plane.
\end{corollary}

\begin{proof}
Theorems~\ref{n6:T:pentagram} and~\ref{T:fullconverse}, and Propositions~\ref{n5:P:rank} and~\ref{P:plane}.
\end{proof}

\section{Blocks: maximal mass, four-to-one and double points}\label{S:blocks}

\subsection{Line $\times$ conic surfaces}\label{n6:S:lineconic}

Let $V=\{z_j=(\lambda-w_j)(\mu-a_j)(\mu-b_j)\}$ with twelve distinct real numbers. The conic is in block position if the intervals $[\min(a_j,b_j),\max(a_j,b_j)]$ are pairwise disjoint; with $\beta_j$ a point of the $j$-th interval, $b_{jk}=4\sign(\beta_k-\beta_j)$ and $I(R,S)=4I(\{w_j\},\{\beta_j\})$. The block position is of pentagram or pentagon type according to the pair $(w,\beta)$.

\begin{lemma}\label{n6:L:delta}
The map $F$ extends to the morphism $\PP^1\times\PP^1\to\PP^4$ given by the five forms $\lambda_0\mu_0^2$ and $(\lambda-w_j\lambda_0)(\mu-a_j\mu_0)(\mu-b_j\mu_0)$ of bidegree $(1,2)$, without base points. If $\overline V$ is not contained in a hyperplane, then $\delta=1$ and $\overline V$ has degree $4$.
\end{lemma}

\begin{proof}
A base point has $\lambda_0\mu_0^2=0$; for $\mu_0=0$ the forms are $(\lambda-w_j\lambda_0)\mu^2$, and for $\lambda_0=0$ they are $\lambda(\mu-a_j\mu_0)(\mu-b_j\mu_0)$, which have no common zero as the roots are distinct. So $\delta\deg\overline V$ is the self-intersection $2\cdot1\cdot2=4$ of the class of bidegree $(1,2)$, and a nondegenerate surface of $\PP^4$ has degree at least $3$.
\end{proof}

The six monomials $\lambda^i\mu^k$, $i\le1$, $k\le2$, embed $\PP^1\times\PP^1$ in $\PP^5$ as the quartic scroll $S(2,2)$, and $\overline V$ is its projection from the point given by the kernel of the $5\times6$ matrix of coefficients of the five forms.

For a general projection of a smooth surface $S\subset\PP^5$ to $\PP^4$ the double point formula \cite[Section~9.3]{Fu} gives one improper double point for $S=\PP^1\times\PP^1$, $H$ of bidegree $(1,2)$; our centre need not be general, so we do not use this count in proofs, but the double point class of \cite[Theorem~9.3]{Fu}, of degree $2$, shows that $\overline V$ is singular whenever it spans $\PP^4$. When the double point comes from a conjugate pair of nonreal parameters it lies in the torus and is an isolated real point; Theorem~\ref{n6:T:lcdouble} takes this as a hypothesis, and the following example shows that it happens.

Let $w=(-3,-1,1,3)$, $\beta=(-1,3,-3,1)$, $a_j=\beta_j-\frac25$, $b_j=\beta_j+\frac25$, a pentagram block position, the equations $\operatorname{Im}\bigl((it-w_j)(is-a_j)(is-b_j)\bigr)=t(a_jb_j-s^2)+2w_j\beta_js=0$ give $F(\frac{33}{10}i,\frac{11}5i)=F(-\frac{33}{10}i,-\frac{11}5i)=\frac1{25}(-663,1189,-1189,663)$, the real parts being $-w_j(a_jb_j-s^2)+2ts\beta_j$ with $t=\frac{33}{10}$, $s=\frac{11}5$.

The surface $\overline V$ spans $\PP^4$. A hyperplane containing it gives an identity $c_0+\sum_jc_j(\lambda-w_j)q_j(\mu)\equiv0$, with $q_j(\mu)=\mu^2-2\beta_j\mu+\beta_j^2-\frac4{25}$. The coefficient of $\lambda$ gives $\sum_jc_j=\sum_jc_j\beta_j=\sum_jc_j\beta_j^2=0$, which for the distinct values $\beta_j$ forces $c$ to be a multiple of $(1/\omega'_j)_j$ with $\omega'_j=\prod_{i\neq j}(\beta_j-\beta_i)$; here $\omega'=(16,48,-48,-16)$, so $c$ is a multiple of $(3,1,-1,-3)$. The coefficient of $\lambda^0\mu^2$ gives $\sum_jc_jw_j=0$, whereas $\sum_jc_jw_j=-20$ for $c=(3,1,-1,-3)$. Hence $c=0$, then $c_0=0$.

The two branches of $V$ through the double point $p=F(\zeta_1)$, $\zeta_1=(\frac{33}{10}i,\frac{11}5i)$, are transverse. By Theorem~\ref{H:T:blocks}(a), applied with $d=1$ and $e=2$, the Jacobian of $\Log\circ F$ does not vanish at $\zeta_1$; so $F$ is an immersion at $\zeta_1$, the branch $F(W)$, $W$ a small neighbourhood of $\zeta_1$, is smooth, and by Lemma~\ref{L:logtangent} its logarithmic tangent plane $L$ at $p$ satisfies $L\cap\R^4=0$. The other branch is $F(\hat W)$ with $\hat W=\{(\bar\lambda,\bar\mu):(\lambda,\mu)\in W\}$, the image of the first one under complex conjugation, since $F(\bar\lambda,\bar\mu)=\overline{F(\lambda,\mu)}$; as $p$ is real, its logarithmic tangent plane at $p$ is $\overline L$. The complex subspace $L\cap\overline L$ is invariant under conjugation, hence the complexification of $L\cap\overline L\cap\R^4=0$, and the two branches are transverse.

\begin{theorem}\label{n6:T:lcdouble}
Let $V$ be a line $\times$ conic surface which spans $\PP^4$ and whose double point is the image of a conjugate pair of nonreal parameters with transverse tangent planes. Then $V$ is not a complete intersection in $(\C^*)^4$, not even locally at the double point, and $\overline V$ is not a complete intersection in $\PP^4$. In particular no presentation of $V$ as a complete intersection exists, and $M_+(V)$ is not defined.
\end{theorem}

\begin{proof}
Near the double point $V$ is the union of two transverse smooth germs, $\{x=y=0\}$ and $\{u=v=0\}$ in local coordinates, with ideal $(xu,xv,yu,yv)$, whose four generators are independent in $\mathfrak m^2/\mathfrak m^3$; by Nakayama's lemma it needs four generators, so $V$ is not a local complete intersection at this point. This is the classical example of two planes in four-space meeting in a point; see \cite{Ha62}. A complete intersection, in $(\C^*)^4$ or in $\PP^4$, is a local complete intersection at each of its points, so neither $V$ nor $\overline V$ is one.
\end{proof}

\subsection{Root orders with $|I|=\alpha$}\label{n7:S:classif}

Let $p_j$ be real-rooted of degree $d$ with roots $R_j$ and $q_j$ real-rooted of degree $e$ with roots $S_j$, simple within each polynomial, and $V=\{z_j=p_j(\lambda)q_j(\mu)\}$. The fixed points of $\rho_\psi$ come from the solutions with $\lambda'=\bar\lambda$, $\mu'=\bar\mu$ of the system $p_j(\lambda)q_j(\mu)=e^{i\psi_j}p_j(\lambda')q_j(\mu')$, whose equations have the Newton polytope $K=\operatorname{conv}(A\cup A')$, $A=[0,d]\times[0,e]\times\{0\}^2$, $A'=\{0\}^2\times[0,d]\times[0,e]$, and $\operatorname{Vol}_4(K)=\frac{2!\,2!}{4!}\Area(A)\Area(A')$ gives the Bernstein number $B=4d^2e^2$. Here we used that $A,A'$ contain $0$ and lie in complementary planes, so that $K$ is the union of the products $rA\times(1-r)A'$, $0\le r\le1$. These surfaces may be singular; the results of Section~\ref{S:prelim} apply to them since they only require $V$ irreducible.

\begin{lemma}\label{n7:L:average}
Let $\mathcal T_R=R_1\times\cdots\times R_4$ and $\mathcal T_S=S_1\times\cdots\times S_4$ be the sets of transversals. Then $I(R,S)=\frac{1}{d^2e^2}\sum_{t\in\mathcal T_R,\ s\in\mathcal T_S}I(t,s)$, where $I(t,s)$ is the intersection number of the product of the lines with roots $t$ and $s$.
\end{lemma}

\begin{proof}
Each pair $(c,c')\in R_j\times R_k$ occurs in $d^2$ transversals, so $\sum_ta_{jk}(t)=d^2a_{jk}(R)$, similarly for $S$, and $I$ is bilinear.
\end{proof}

\begin{theorem}\label{n7:T:classif}
In the setting above, $|I(R,S)|\le4d^2e^2=B$, with equality if and only if both sides are in block position and the two block cycles are a pentagon and its pentagram. In that case the parametrization is birational, $\alpha(V)=4d^2e^2$, and $\#\Fix(\rho_\psi|_V)=\alpha(V)$ for almost every $\psi$, so $V$ has maximal mass.
\end{theorem}

\begin{proof}
For two lines $|I(t,s)|\le4$, with $I=\pm4$ exactly in the two oriented pentagram cells (Section~\ref{n6:S:lines}), so Lemma~\ref{n7:L:average} gives $|I|\le4d^2e^2$, with equality if and only if every pair of transversals is in the same oriented pentagram cell. Since $I(t,s)$ depends only on the relative order of the coordinates of $s$ with respect to those of $t$, for a fixed order of $s$ exactly one order of $t$ gives $I=4$ and exactly one gives $-4$. So equality forces all transversals $t$ to induce the same linear order on the four coordinates, which means that for $j\ne k$ all roots of $p_j$ lie on the same side of all roots of $p_k$, that is, block position; the same holds for $S$, and the two block orders form a pentagram pair. Conversely, block-pentagram position gives $|I|=4d^2e^2$.

Let $\delta$ be the degree of $F$ onto $V$. The $\alpha(V)$ points of $V\cap e^{i\psi}\overline V$ lift to $\delta^2\alpha(V)$ isolated solutions of the parameter system, so $\delta^2\alpha(V)\le B$. Each fixed point lifts to $\delta$ solutions with $\lambda'=\bar\lambda$, $\mu'=\bar\mu$, and by Theorem~\ref{n6:T:count} there are at least $|I|=B$ of these. Hence $\delta\,\#\Fix\ge B\ge\delta^2\alpha(V)\ge\delta^2\#\Fix$, which gives $\delta=1$ and $\#\Fix=\alpha(V)=B$.
\end{proof}

\subsection{Unequal degrees}\label{SS:unequal}

Let now $p_j$ be real-rooted of degree $d_j$ and $q_j$ real-rooted of degree $e_j$, with the roots in block position on both lines. The $j$-th equation of the complexified parameter system has the Newton polytope $K_j=\operatorname{conv}(A_j\cup A_j')$ with $A_j=\Box_j\times\{0\}^2$, $A'_j=\{0\}^2\times\Box_j$ and $\Box_j=[0,d_j]\times[0,e_j]$, and the Bernstein number is $B=\MV(K_1,K_2,K_3,K_4)$. The six splits of $\{1,2,3,4\}$ into a pair $\{j,k\}$ for the first factor and the complementary pair $\{l,m\}$ for the second carry the weights $\omega_{jk|lm}=d_jd_ke_le_m$; let $T$ be their sum and $\omega_{\min}$ their minimum. With the slopes $s_j=d_j/e_j$ and $\theta=e_1e_2e_3e_4$ we have $\omega_{jk|lm}=\theta s_js_k$, so $T=\theta\sum_{j<k}s_js_k$ and $\omega_{\min}=\theta s_{(1)}s_{(2)}$, the product of the two smallest slopes.

\begin{proposition}\label{P:unequalI}
In block position the intersection number $I$ of Theorem~\ref{n6:T:count} is a sum $\sum\pm\omega_{jk|lm}$ over the six splits. For a pentagram arrangement of the blocks exactly one sign is negative, and by relabelling the coordinates the negative split can be any of the six. Hence the pentagram arrangement whose negative split has the smallest weight has $|I|=T-2\omega_{\min}$, and $B\ge|I|$ for every arrangement.
\end{proposition}

\begin{proof}
In block position $a_{jk}=d_jd_k\sign(\beta_k-\beta_j)$ and $b_{lm}=e_le_m\sign(\gamma_m-\gamma_l)$, with $\beta,\gamma$ the block positions, so the six terms of $I$ are $\pm\omega_{jk|lm}$, with the signs of the case of two lines; in an oriented pentagram cell five of them are $+1$ and one is $-1$, since $I=\pm4$ there. A simultaneous permutation of the coordinates permutes the splits transitively and preserves the pentagram type. Finally $|I|\le B$, because $|I|$ is at most the number of fixed-point solutions of the parameter system, which are isolated solutions in the torus (Section~\ref{n7:S:classif}).
\end{proof}

\begin{theorem}\label{T:unequalB}
$B=\MV(K_1,K_2,K_3,K_4)=T-2\omega_{\min}$.
\end{theorem}

The proof uses a special system with the Newton polytopes $K_j$, a tropical count of its solutions, and a fan displacement. Let $a_j,a'_j$ be univariate polynomials of degree $d_j$ and $b_j,b'_j$ of degree $e_j$ with nonzero constant terms and generic coefficients, $t\in(\C^*)^4$ generic, and consider
$$H_j=a_j(\lambda)b_j(\mu)-t_j\,a'_j(\lambda')b'_j(\mu')=0,\qquad j=1,\dots,4.\eqno(\heartsuit)$$
The support of $H_j$ contains the vertices of $K_j$ and is contained in $K_j$.

\begin{lemma}\label{L:noinfinity}
For generic data the system $(\heartsuit)$ has no root at infinity in the sense of Bernstein: for every $\xi\in\R^4\setminus0$ the initial system $\operatorname{in}_\xi H_1=\dots=\operatorname{in}_\xi H_4=0$ has no root in $(\C^*)^4$. Consequently the roots of $(\heartsuit)$ in $(\C^*)^4$ are isolated and their number, counted with multiplicity, is $B$.
\end{lemma}

\begin{proof}
Let $\mathcal C$ be the affine space of data $(a_j,b_j,a'_j,b'_j,t_j)_{j=1,\dots,4}$. Each initial system is quasi-homogeneous for the weight $\xi$, so its set of roots in the torus is a union of orbits of the one-parameter group $\tau\mapsto\tau^\xi$, of positive dimension when nonempty. Fix $\xi$ and a point $\zeta=(\lambda,\lambda',\mu,\mu')$ of the torus. The monomials of $H_j$ are the $\lambda^i\mu^k$, with coefficient the product of the coefficients of $\lambda^i$ in $a_j$ and $\mu^k$ in $b_j$, and the $\lambda'^i\mu'^k$, with coefficient $-t_j$ times a product of coefficients of $a'_j$ and $b'_j$; distinct monomials of $H_j$ have coefficients which are distinct monomials in the data. Hence $\inn_\xi H_j(\zeta)$, a sum over the monomials of a face with the nonzero values $\zeta^m$ as weights, is a nonzero polynomial function on $\mathcal C$ depending only on the data of the $j$-th equation. The four functions depend on disjoint sets of variables, so the data with $\inn_\xi H_1(\zeta)=\dots=\inn_\xi H_4(\zeta)=0$ form a subvariety of codimension four of $\mathcal C$. The incidence variety of pairs (root of the initial system, data) therefore has dimension at most $4+\dim\mathcal C-4=\dim\mathcal C$, and its fibres over its image in $\mathcal C$ have positive dimension, so the image is contained in a proper Zariski closed subset. There are finitely many initial systems, and the last statement is Bernstein's Theorem~B \cite{Be}.
\end{proof}

Let $\mathcal A,\mathcal A'$ be the rational curves parametrized by $\lambda\mapsto(a_j(\lambda))_j$ and $\lambda'\mapsto(a'_j(\lambda'))_j$, and similarly $\mathcal B,\mathcal B'$. With the multiplicities of the parametrization, $\operatorname{Trop}\mathcal A$ is the balanced fan with the rays $\chi_j$ of weight $d_j$, where $\chi_1,\dots,\chi_4$ is the standard basis of $\R^4$, one for each root of $a_j$, and the ray $-d=-(d_1,\dots,d_4)$ of weight $1$, coming from $\lambda=\infty$; $\operatorname{Trop}\mathcal B$ has the rays $\chi_j$ of weight $e_j$ and $-e=-(e_1,\dots,e_4)$ of weight $1$, and the same holds for $\mathcal A',\mathcal B'$. For generic data the roots of $(\heartsuit)$ have $a'_j(\lambda')b_j(\mu)\ne0$, by the dimension count of Lemma~\ref{L:noinfinity} with one more condition, so their number is the degree of the monomial map $m(x,x',y',y)=(x_jy_j/(x'_jy'_j))_j$ on $\mathcal A\times\mathcal A'\times\mathcal B'\times\mathcal B$. By the theorem of Sturmfels and Tevelev \cite{ST} this degree is the multiplicity $\Sigma(v)$ at a generic $v\in\R^4$ of the pushforward of the product of the tropical curves under $(x,x',y',y)\mapsto x-x'-y'+y$: rays $r_1,r_2,r_3,r_4$ of the four curves contribute the product of their weights times $|\det(r_1,-r_2,-r_3,r_4)|$ when $v\in\operatorname{cone}(r_1,-r_2,-r_3,r_4)$. Grouping $(r_1,-r_2)$ and $(r_3,-r_4)$ gives pairs of cones of $\mathcal X=\operatorname{Trop}\mathcal A-\operatorname{Trop}\mathcal A'$, whose cones are $\operatorname{cone}(\chi_j,-\chi_k)$, $\operatorname{cone}(\chi_j,d)$, $\operatorname{cone}(-d,-\chi_k)$ of weights $d_jd_k$, $d_j$, $d_k$, and of $\mathcal Y=\operatorname{Trop}\mathcal B'-\operatorname{Trop}\mathcal B$, whose cones are $\operatorname{cone}(\chi_l,-\chi_m)$, $\operatorname{cone}(\chi_l,e)$, $\operatorname{cone}(-e,-\chi_m)$ of weights $e_le_m$, $e_l$, $e_m$; $\Sigma(v)$ is the fan displacement formula for the stable intersection of $\mathcal X$ and $\mathcal Y$, independent of the generic $v$ \cite{FS}. Both sides of Theorem~\ref{T:unequalB} are continuous in real positive $(d,e)$ and are multiplied by $c_1c_2c_3c_4$ when each pair $(d_j,e_j)$ is multiplied by $c_j>0$, the left side because the mixed volume is multilinear and continuous. Rational data become integral after scaling, and all data are limits of rational data with distinct slopes, so it suffices to compute $\Sigma(v)$ for one generic $v$ and integral data with distinct slopes.

\begin{proof}[Proof of Theorem~\ref{T:unequalB}]
Relabel so that $s_1<s_2<s_3<s_4$ and take $v=\sum_i\beta_ie_i\chi_i$ with $\beta=(2\epsilon,\epsilon,-1,-\kappa)$, $\epsilon>0$ small and $\kappa$ large; the factors $e_i>0$ do not change the signs of the coordinates of $v$, which are $(+,+,-,-)$, and they give the lines below the intercepts $\beta_i$. A pair $\operatorname{cone}(\chi_j,-\chi_k)$, $\operatorname{cone}(\chi_l,-\chi_m)$ contributes when $v\in\operatorname{cone}(\chi_j,-\chi_k,-\chi_l,\chi_m)$, that is, $j,m\in\{1,2\}$ and $k,l\in\{3,4\}$; these four pairs have determinant $\pm1$ and contribute $\omega_{13|24}+\omega_{14|23}+\omega_{23|14}+\omega_{24|13}=\theta(s_1s_3+s_1s_4+s_2s_3+s_2s_4)$. The other pairs do not contribute; we write the points of the cones they span with positive coefficients $a,b,c,f,\gamma$, the second cone entering with the sign it has in the formula for $\Sigma(v)$. If exactly one of the two cones is of the form $\operatorname{cone}(\chi_j,-\chi_k)$ or $\operatorname{cone}(\chi_l,-\chi_m)$, these points are $a\chi_j-b\chi_k-c\chi_l-fe$, $a\chi_j-b\chi_k+ce+f\chi_m$, $a\chi_j+\gamma d-c\chi_l+f\chi_m$ and $-\gamma d-b\chi_k-c\chi_l+f\chi_m$. Since $d$ and $e$ have positive coordinates, all the coordinates of the first and of the last vector except possibly one are negative, and all the coordinates of the second and of the third except possibly one are positive; here the indices $j,k,l,m$ need not be distinct, and a coincidence of indices only changes the coordinate that may have the other sign. The pairs $\operatorname{cone}(\chi_j,d)$, $\operatorname{cone}(-e,-\chi_m)$ and $\operatorname{cone}(-d,-\chi_k)$, $\operatorname{cone}(\chi_l,e)$ give the points $a\chi_j+\gamma d+ce+f\chi_m$ and $-\gamma d-b\chi_k-c\chi_l-fe$, all of whose coordinates are positive, respectively negative. As $v$ has two positive and two negative coordinates, none of these cones contains $v$.

It remains to treat the pairs $\operatorname{cone}(-d,-\chi_k)$, $\operatorname{cone}(-e,-\chi_m)$ and $\operatorname{cone}(\chi_j,d)$, $\operatorname{cone}(\chi_l,e)$. The first contributes when $v=-\gamma d-b\chi_k+ce+f\chi_m$ with $\gamma,b,c,f>0$. The coordinate $i$ of $v+\gamma d-ce$ is $e_i(\beta_i+s_i\gamma-c)$. With the lines $\ell_i=\{(\gamma,c):c=s_i\gamma+\beta_i\}$ of the $(\gamma,c)$-plane and the two indices $i,i'$ outside $\{k,m\}$, this says that $p=\ell_i\cap\ell_{i'}$ lies in the open quadrant $\gamma,c>0$, above $\ell_k$ and below $\ell_m$, and the contribution is $d_ke_m|d_ie_{i'}-d_{i'}e_i|=\theta\,s_k|s_i-s_{i'}|$. The second kind of pair corresponds in the same way to points in the quadrant $\gamma,c<0$, and does not occur: the slopes increase and the $\beta_i$ decrease with $i$, so every $p_{ii'}$, $i<i'$, has $\gamma=(\beta_i-\beta_{i'})/(s_{i'}-s_i)>0$. The point $p_{12}$, with $\gamma$ close to $0$, lies above $\ell_3$ and $\ell_4$; $p_{14}$, with $\gamma$ of order $\kappa$, lies below $\ell_2$ and $\ell_3$; $p_{23}$ lies above $\ell_1$, as $(s_2-s_1)\gamma-\epsilon>0$, and above $\ell_4$; $p_{34}$, with $\gamma=(\kappa-1)/(s_4-s_3)$, lies above $\ell_1$ and $\ell_2$; these do not contribute. The point $p_{13}$, with $\gamma=(1+2\epsilon)/(s_3-s_1)$, lies below $\ell_2$, which exceeds $\ell_1$ by $(s_2-s_1)\gamma-\epsilon>0$, and above $\ell_4$, and contributes $\theta s_4(s_3-s_1)$. The point $p_{24}$, with $\gamma=(\epsilon+\kappa)/(s_4-s_2)$, lies above $\ell_1$ and below $\ell_3$, the difference being $-(s_3-s_2)\gamma+1+\epsilon<0$, and contributes $\theta s_1(s_4-s_2)$. The total is
$$\theta\bigl(s_1s_3+s_1s_4+s_2s_3+s_2s_4\bigr)+\theta\bigl(s_4(s_3-s_1)+s_1(s_4-s_2)\bigr)=\theta\Bigl(\sum_{j<k}s_js_k-2s_1s_2\Bigr)=T-2\omega_{\min}.$$
By Lemma~\ref{L:noinfinity} this number is $B$.
\end{proof}

\begin{corollary}\label{C:unequalmass}
For real-rooted factors of degrees $d_j,e_j$ in the pentagram block arrangement of Proposition~\ref{P:unequalI} whose negative split has the smallest weight, the parametrization is birational, $\alpha(V)=T-2\omega_{\min}$ and $\#\Fix(\rho_\psi|_V)=\alpha(V)$ for almost every $\psi$, so $V$ has maximal mass. Moreover $T-2\omega_{\min}$ is the maximum of $|I|$ over all block arrangements.
\end{corollary}

\begin{proof}
Here $|I|=B$, and the last paragraph of the proof of Theorem~\ref{n7:T:classif} applies verbatim. The maximum follows from $|I|\le B$.
\end{proof}

\subsection{Blocks of arbitrary sizes}\label{SS:bothblocks}

Let now both factors be in block position, with $p_j$ of degree $d_j$ and $q_j$ of degree $e_j$, and with the block cycles forming a pentagram pair. The curves $D_1=\{(p_j(\lambda))_j\}$ and $D_2=\{(q_j(\mu))_j\}$ are real, hence twisted real, and $V$ is the closure of $D_1D_2$.

\begin{theorem}\label{T:bothblocks}
Suppose that $|I|=B$: for blocks of equal sizes $d,e$ this holds in every pentagram block arrangement (Theorem~\ref{n7:T:classif}), and in general in the arrangement whose negative split has the smallest weight (Corollary~\ref{C:unequalmass}). Then the parametrization is birational, $\#\Fix(\rho_\psi|_V)=\alpha(V)=B$ for almost every $\psi$, the amoeba map is four-to-one over $\Omega$, and $V$ is a Harnack surface with $\Vol(\A(V))=\frac14\pi^4B$; for equal sizes $\Vol(\A(V))=\pi^4d^2e^2$.
\end{theorem}

\begin{proof}
Theorem~\ref{n7:T:classif} and Corollary~\ref{C:unequalmass} give birationality and $\#\Fix=\alpha(V)=B$, and Corollary~\ref{TC:C:mass} gives $N=4$ on $\Omega$ and the Harnack property.
\end{proof}

For a line times blocks of size $e$ the parametrization extends, as in Lemma~\ref{n6:L:delta}, to a base-point-free morphism $f:\PP^1\times\PP^1\to\PP^4$ given by forms of bidegree $(1,e)$, finite since this class is ample. The double point class $\mathbb D(f)$ of \cite[Theorem~9.3]{Fu} is determined by Chern classes, so its degree does not depend on the particular projection: with $d=2e$, $H\cdot K=-2-2e$, $K^2=8$ and $\chi(\mathcal O)=1$ it is $2(2e-3)(e-1)$, twice the number of improper double points of a general projection. For $e\ge2$ this is not zero, while $\mathbb D(f)=0$ for a closed embedding; so $f$ is not a closed embedding. As $f$ is finite and birational onto $\overline V$ (Theorem~\ref{T:bothblocks}), Zariski's main theorem shows that $\overline V$ is not normal, in particular singular. Whether a singular point lies in the torus depends on the roots; in the example of Section~\ref{n6:S:lineconic} it does.

\section{Rotations and the four-to-one property}\label{S:fourtoone}

\subsection{Real points of rotations}\label{S:topological}

For $\theta\in\T^4$ call $e^{i\theta}V$ the rotation of $V$ by $\theta$. Its real points correspond to the fixed points of $\rho_{-2\theta}$ on $V$ by $w\mapsto e^{-i\theta}w$: for $z=e^{-i\theta}w$ one has $\rho_{-2\theta}(z)=e^{-i\theta}\bar w$, which equals $z$ exactly when $w$ is real. Likewise $X_\theta=e^{i\theta}V\cap\overline{e^{i\theta}V}$ corresponds to $V\cap\rho_{-2\theta}(V)$, so for $\theta$ outside a null set it has $\alpha(V)$ points (Lemma~\ref{L:transverse}), complex conjugation acts on it, and its fixed points are the real points of $e^{i\theta}V$.

\begin{theorem}\label{TC:T:char}
Let $V\subset(\C^*)^4$ be an irreducible real surface with $\Vol(\A(V))>0$. Then $V$ is a Harnack surface if and only if almost every rotation $e^{i\theta}V$ has exactly $\alpha(V)$ real points, that is, if and only if the zero-dimensional real variety $X_\theta$ is maximal, $\dim H_0(X_\theta\cap\R^4;\mathbb{F}_2)=\dim H_0(X_\theta;\mathbb{F}_2)$, for almost every $\theta$. If $V$ is a smooth complete intersection with a sharp presentation $(f_1,f_2)$, this says that for almost every $\theta$ all $M_+$ solutions of the system $f_k(e^{-i\theta}w)=\overline{f_k}(e^{i\theta}w)=0$, $k=1,2$, are real.
\end{theorem}

\begin{proof}
Since $\theta\mapsto-2\theta$ is a covering of degree $16$ of $\T^4$, the condition on rotations is equivalent to $\#\Fix(\rho_\psi|_V)=\alpha(V)$ for almost every $\psi$, that is to maximal mass (Corollary~\ref{C:finite}), and Corollary~\ref{TC:C:mass} applies. The equations $f_k(e^{-i\theta}w)=0$ define $e^{i\theta}V$, and $\overline{f_k}(e^{i\theta}w)=\overline{f_k(e^{-i\theta}\bar w)}$, so the system defines $X_\theta$; up to $z=e^{-i\theta}w$ it is the special system with $u=e^{-2i\theta}$, which has $\alpha(V)=M_+$ solutions for a sharp presentation.
\end{proof}

If $V=tV_0$ with $V_0$ real, Theorem~\ref{TC:T:char} applies to $V_0$, and $V$ is a Harnack surface if and only if $V_0$ is one, since translations preserve $\alpha$, the mass and the volume of the amoeba; the real points of the rotations of $V$ are then to be taken with respect to the real structure $\kappa_t$ of the proof of Theorem~\ref{n0:T:mod4}.

In the language of \cite{Mik}, Theorem~\ref{TC:T:char} says that $V$ is a Harnack surface if and only if almost every fibre of the rolled coamoeba map $\Arg_\pi|_V$ has $\alpha(V)$ points, the largest number allowed by \cite[Theorem~1]{Mik}.

This is the counterpart of Mikhalkin's characterization of simple Harnack curves by the $M$-property \cite{Mi00}, imposed on $X_\theta$ rather than on the real part of $V$: the surfaces $V_{w,v}$ of Theorem~\ref{T:fullconverse} have smooth closures with maximal real part $\R\PP^1\times\R\PP^1$ without being Harnack.

\subsection{Hadamard products with $|I|<B$}\label{FT:SS:setting}

We compute $\alpha$ for every root arrangement and show that the arrangements with $|I|<B$, unlike those of Theorem~\ref{T:bothblocks}, are not four-to-one under condition (F).

Let $p_1,\dots,p_4\in\R[\lambda]$ and $q_1,\dots,q_4\in\R[\mu]$ be real-rooted of degrees $d_j,e_j\ge1$, with sets of roots $R_j,S_j$, all roots simple, $R_j\cap R_k=\emptyset$ and $S_j\cap S_k=\emptyset$ for $j\ne k$. Put $U=\{(\lambda,\mu)\in\C^2:p_j(\lambda)q_j(\mu)\ne0\ \forall j\}$, $F(\lambda,\mu)=(p_j(\lambda)q_j(\mu))_j$, let $V$ be the Zariski closure of $F(U)$ in $(\C^*)^4$, assume $\Vol(\A(V))>0$, and let $\delta$ be the degree of $F:U\to V$. Let $D=H\times H$, and let the Klein group $\mathcal K$ act on $U$ by $\kappa_1(\lambda,\mu)=(\bar\lambda,\mu)$, $\kappa_2(\lambda,\mu)=(\lambda,\bar\mu)$; the set $U'$ of parameters with nonreal coordinates is the disjoint union of the quadrants $\sigma D$, $\sigma\in \mathcal K$. In the real coordinates $(\operatorname{Re}\lambda,\operatorname{Im}\lambda,\operatorname{Re}\mu,\operatorname{Im}\mu)$, which give the complex orientation, put
$G=\Log\circ F$, $\Theta=\Arg\circ F\bmod\pi:U\to(\R/\pi\Z)^4$ and $J=\det dG$.
Let $I=I(R,S)$ be the intersection number of Section~\ref{S:hadamardreal}, and $\omega_{jk|lm}$, $T$, $\omega_{\min}$ and $B=T-2\omega_{\min}$ as in Section~\ref{SS:unequal}. The fixed points of $\rho_\psi$ with nonreal parameters correspond to the points of $\Theta^{-1}(\psi/2)\cap U'$. In Theorem~\ref{n6:T:count} they are written with $\nu=\bar\mu$ and counted with $s(\lambda)s(\nu)$ times the sign of the Jacobian of $(\lambda,\nu)\mapsto\Arg p(\lambda)-\Arg q(\nu)$; the substitution $\nu=\bar\mu$ changes both $s$ and the orientation, so Theorem~\ref{n6:T:count} reads: for almost every $\theta\in(\R/\pi\Z)^4$,
$$\sum_{\zeta\in\Theta^{-1}(\theta)\cap U'}s(\lambda)s(\mu)\sign\det d\Theta(\zeta)=I ,\eqno(\clubsuit)$$
with $\zeta=(\lambda,\mu)$; only $|I|$ will matter, so the global sign convention plays no role.

\begin{theorem}\label{FT:T:alpha}
In the setting of Subsection~\ref{FT:SS:setting}, $\delta^2\alpha(V)=T-2\omega_{\min}=B$, whatever the positions of the roots.
\end{theorem}

\begin{proof}
Since $V$ is real, the points of $V\cap u\overline V=V\cap uV$ are the points $F(\lambda,\mu)=uF(\lambda',\mu')$, that is, the images of the fibre over $u$ of $M=\bigl(p_j(\lambda)q_j(\mu)/(p_j(\lambda')q_j(\mu'))\bigr)_j$. This map is the composite of the parametrizations of the closures $\mathcal A,\mathcal A,\mathcal B,\mathcal B$ of the curves $\lambda\mapsto(p_j(\lambda))_j$ and $\mu\mapsto(q_j(\mu))_j$ with the monomial map $m(x,x',y',y)=(x_jy_j/(x'_jy'_j))_j$. Since the roots are simple and only the $j$-th coordinate vanishes at a root of $p_j$, $\operatorname{Trop}\mathcal A$ has the ray $\chi_j$ (the $j$-th standard basis vector) of weight one for each root of $p_j$ and the ray $-(d_1,\dots,d_4)$ of weight one, and similarly for $\mathcal B$; these fans depend only on the degrees. By the theorem of Sturmfels and Tevelev \cite{ST} the degree of $M$ is the sum $\Sigma(v)$ of the proof of Theorem~\ref{T:unequalB}; applied to generic polynomials of the same degrees, the same theorem identifies $\Sigma(v)$ with the number of roots of $(\heartsuit)$, which is $B$ by Lemma~\ref{L:noinfinity}.

Let $\mathcal E\subset V$ be the proper Zariski closed set over which $F$ has not exactly $\delta$ preimages. The $u$ with $(V\cap uV)\cap(\mathcal E\cup u\mathcal E)\ne\emptyset$ lie in $\mathcal E\cdot V^{-1}\cup V\cdot\mathcal E^{-1}$, of dimension at most three, so for generic $u$ each point of $V\cap uV$ gives exactly $\delta^2$ solutions of $M=u$, and $\#M^{-1}(u)=\delta^2\#(V\cap uV)$. The unit torus is Zariski dense, so for $u$ in it outside a null set $\#M^{-1}(u)=B$ and $\#(V\cap uV)=\alpha(V)$.
\end{proof}

\begin{corollary}\label{FT:C:delta}
$|I|\le B/\delta$; in particular $\delta=1$ if $|I|>B/2$.
\end{corollary}

\begin{proof}
For almost every $\psi$, $|I|/\delta\le\#\Fix(\rho_\psi|_V)\le\alpha(V)=B/\delta^2$ by Theorem~\ref{n6:T:count}, Lemma~\ref{n2:L:mass} and Theorem~\ref{FT:T:alpha}.
\end{proof}

\begin{lemma}\label{FT:L:jac}
On $U$, $\det d\Theta=\det dG$. Moreover $G\circ\sigma=G$ for $\sigma\in \mathcal K$, and $s(\lambda)s(\mu)J$ is invariant under $\mathcal K$ on $U'$.
\end{lemma}

\begin{proof}
Let $\mathbf J_0$ be multiplication by $i$ on tangent vectors of $\C^2$. As $F$ is holomorphic, $\omega=d\log F$ is complex linear, $\omega(\mathbf J_0v)=i\omega(v)$, and with $dG=\operatorname{Re}\omega$, $d\Theta=\operatorname{Im}\omega$ we get $d\Theta(v)=\operatorname{Re}(-i\omega(v))=dG(-\mathbf J_0v)$. So $d\Theta=dG\circ(-\mathbf J_0)$, and $-\mathbf J_0$, a pair of rotations by $-\pi/2$, has determinant one. The coefficients are real, so $|p_j(\bar\lambda)|=|p_j(\lambda)|$ and $G\circ\sigma=G$; as $\kappa_1,\kappa_2$ have Jacobian determinant $-1$, $J(\sigma\zeta)=\det(d\sigma)J(\zeta)$, and $s(\lambda)s(\mu)$ changes by the same sign.
\end{proof}

\begin{theorem}\label{FT:T:integral}
If $\delta=1$, then $\Mcal(V)=4\int_D|J|<\infty$ and $\pi^4I=4\int_DJ$. Hence $\pi^4|I|\le\Mcal(V)\le\pi^4\alpha(V)=\pi^4B$, and $\Mcal(V)=\pi^4|I|$ if and only if $J$ does not change sign on $D$.
\end{theorem}

\begin{proof}
The image under $G$ of the three-dimensional set $U\setminus U'$ is null, and so is the image of the proper Zariski closed set $\mathcal E'\subset U$ off which $F$ is injective. The image $F(U)$ is closed in the torus, since parameters leaving every compact subset of $U$ send a coordinate to $0$ or $\infty$, the roots of distinct $p_j$, and of distinct $q_j$, being distinct; so $V=F(U)$. Thus for almost every $x$ the fibre of $\Log|_V$ over $x$ is in bijection with $G^{-1}(x)\cap U'$, and the area formula and Lemma~\ref{FT:L:jac} give $\Mcal(V)=\int N=\int_{U'}|J|=4\int_D|J|$, finite by Corollary~\ref{C:finite}. The area formula for $\Theta$ on $U'$ with the bounded weight $s(\lambda)s(\mu)\sign\det d\Theta$, which applies since $\int_{U'}|\det d\Theta|=\int_{U'}|J|<\infty$, gives with $(\clubsuit)$
$$\int_{U'}s(\lambda)s(\mu)\det d\Theta=\int_{(\R/\pi\Z)^4}\ \sum_{\zeta\in\Theta^{-1}(\theta)\cap U'}s(\lambda)s(\mu)\sign\det d\Theta(\zeta)\,d\theta=\pi^4I,$$
and the left side is $4\int_DJ$ by Lemma~\ref{FT:L:jac}. Finally $\pi^4|I|=4|\int_DJ|\le4\int_D|J|$, with equality exactly when the real analytic function $J$ does not change sign, and $\Mcal\le\pi^4\alpha$ by Corollary~\ref{C:finite}.
\end{proof}

\begin{lemma}\label{FT:L:orient}
Let $D\subset\R^4$ be a connected open set and $G:D\to\R^4$ real analytic with finite fibres and $J=\det dG\not\equiv0$. If $\#G^{-1}(x)\le1$ for almost every $x$, then $J$ does not change sign on $D$.
\end{lemma}

\begin{proof}
Let $D_\pm=\{\pm J>0\}$. If $z_1\ne z_2$ in $D_+\cup D_-$ had $G(z_1)=G(z_2)$, the inverse function theorem would give an open set of points with two preimages; so $G$ is injective on $D_+\cup D_-$. Suppose $D_+\ne\emptyset\ne D_-$. As $D$ is connected and $J$ is a nonzero analytic function, some $z_1\in D$ has points of $D_+$ and of $D_-$ in each neighbourhood. The fibre of $x_1=G(z_1)$ is finite, so a closed ball $\bar B\subset D$ around $z_1$ has $G^{-1}(x_1)\cap\bar B=\{z_1\}$, and a ball $W$ around $x_1$ misses the compact set $G(\partial B)$; the Brouwer degree $\deg(G,B,x)$ is constant on $W$. Choose $z_\pm\in D_\pm$ so close to $z_1$ that $G$ maps a neighbourhood of $z_\pm$ diffeomorphically into $W$, and by Sard's theorem a regular value $x_\pm$ of $G|_B$ in this image, with preimage $z'_\pm\in D_\pm$ near $z_\pm$. All preimages of $x_\pm$ in $B$ are regular, hence in $D_+\cup D_-$ where $G$ is injective, so $\deg(G,B,x_\pm)=\sign J(z'_\pm)=\pm1$, a contradiction.
\end{proof}

\begin{lemma}\label{FT:L:finite}
The fibres of $F:U\to(\C^*)^4$ are finite.
\end{lemma}

\begin{proof}
Let $C$ be a component of positive dimension of $F^{-1}(z)$, $z\in(\C^*)^4$. If $\lambda=\lambda_0$ on $C$, then $p_1(\lambda_0)q_1(\mu)=z_1\ne0$ for all $\mu$, impossible. So the closure of $C$ in $\PP^1\times\PP^1$ maps onto the first factor and contains a point $(c,\mu_\infty)$ with $c\in R_1$; there $p_1(c)q_1(\mu_\infty)=z_1\ne0$ forces $\mu_\infty=\infty$. Along $C$ near $(c,\infty)$, $p_2(\lambda)\to p_2(c)\ne0$ and $q_2(\mu)\to\infty$, contradicting $p_2(\lambda)q_2(\mu)=z_2$.
\end{proof}

\begin{theorem}\label{FT:T:main}
In the setting of Subsection~\ref{FT:SS:setting} assume $\delta=1$ and condition (F). If $N=4$ on $\Omega$, then $|I|=\alpha(V)=B$. Consequently, if $|I|<B$, the amoeba map of $V$ has at least eight points in each fibre over a nonempty open set, $\Vol(\A(V))<\frac14\Mcal(V)$, $\pi^4|I|\le\Mcal(V)<\pi^4\alpha(V)$, and $V$ is not a Harnack surface.
\end{theorem}

\begin{proof}
Assume $N=4$ on $\Omega$, whose complement in the amoeba is null. Let $x\in\Omega$ lie outside the null set $G(U\setminus U')\cup G(\mathcal E')$ of the proof of Theorem~\ref{FT:T:integral}. For $\zeta\in G^{-1}(x)\cap D$ the four parameters $\sigma\zeta$, $\sigma\in \mathcal K$, give four distinct points over $x$ by Lemma~\ref{FT:L:jac} and the injectivity of $F$ off $\mathcal E'$, so $\#(G^{-1}(x)\cap D)\le1$, and this holds for almost every $x$. The fibres of $G|_D$ are finite by condition (F) and Lemma~\ref{FT:L:finite}, and $J\not\equiv0$ since otherwise $\Mcal(V)=0$ by Lemma~\ref{FT:L:jac} and Theorem~\ref{FT:T:integral}. Lemma~\ref{FT:L:orient} shows that $J$ has constant sign on $D$, and Theorem~\ref{FT:T:integral} gives $\Mcal(V)=\pi^4|I|$.

Over every $x\in\Omega$ the fibre consists of the four points $F(\sigma\zeta)$, $\sigma\in \mathcal K$, for one $\zeta\in D$: the fibre points are regular, so their parameters are nonreal by Lemma~\ref{L:logtangent}, as a real $\lambda$ puts the real vector $(p_j'(\lambda)/p_j(\lambda))_j$ into the logarithmic tangent plane. This plane is $\ell_1(\lambda)\oplus\ell_2(\mu)$ with $\ell_1(\lambda)=\C(p_j'(\lambda)/p_j(\lambda))_j$, $\ell_2(\mu)=\C(q_j'(\mu)/q_j(\mu))_j$, so, as in the proof of Proposition~\ref{n2:P:split}, the four complex structures are $(\pm\mathbf J_1)\oplus(\pm\mathbf J_2)$ and the pair condition holds. Condition (F) implies (F''), and Theorem~\ref{n3:T:exact} gives $\Mcal(V)=\pi^4\alpha(V)$. Hence $|I|=\alpha(V)$, which is $B$ by Theorem~\ref{FT:T:alpha}.

Let now $|I|<B$. Then $N\ne4$ somewhere on $\Omega$, where $N$ is locally constant, divisible by four (Theorem~\ref{n0:T:mod4}) and at least four; so $N\ge8$ on a nonempty open set and $\Mcal(V)>4\Vol(\A(V))$. If $\Mcal(V)=\pi^4\alpha(V)$, then $\#\Fix(\rho_\psi|_V)=\alpha(V)$ for almost every $\psi$ by Lemma~\ref{n2:L:mass}, and Corollary~\ref{TC:C:mass} would give $N=4$ on $\Omega$. So $\Mcal(V)<\pi^4\alpha(V)$, and $\Vol(\A(V))<\frac14\Mcal(V)<\frac14\pi^4\alpha(V)$.
\end{proof}

\begin{corollary}\label{FT:C:pentagram}
For real-rooted factors in a pentagram block arrangement whose negative split has weight $\omega_{jk|lm}>\omega_{\min}$, so that $|I|=T-2\omega_{jk|lm}<B$ by Proposition~\ref{P:unequalI}, and with $2|I|>B$, the parametrization has degree one, and if condition (F) holds the amoeba map is not four-to-one and $V$ is not a Harnack surface, while $\Mcal(V)\ge\pi^4(T-2\omega_{jk|lm})$.
\end{corollary}

\begin{proof}
Corollary~\ref{FT:C:delta} and Theorem~\ref{FT:T:main}.
\end{proof}

Without condition (F), if $\delta=1$, $|I|<B$ and $J$ changes sign across a fold point in the sense of Lemma~\ref{n7:L:fold}, the conclusions of Theorem~\ref{FT:T:main} still hold.

\begin{example}\label{FT:E:five}
For $p_j=\lambda-w_j$, $w=(-3,-1,1,3)$, and $q_1=\mu+2$, $q_2=(\mu-5.4)(\mu-6.6)$, $q_3=\mu+6$, $q_4=\mu-2$, a pentagram block arrangement with $e=(1,2,1,1)$, one has $T=9$, $B=7$ and $|I|=5$, so $\delta=1$ and $\alpha(V)=7$, while moving the block of size two to the label $1$ or $4$ gives $|I|=7=B$. By Corollary~\ref{FT:C:pentagram}, if this surface satisfies condition (F), its amoeba map is not four-to-one; whether condition (F) holds for it, or whether $J$ changes sign on $D$ across a fold point, is open (Section~\ref{S:open}).
\end{example}

\subsection{Critical values in the interior of the amoeba}\label{FT:SS:interior}

For a simple Harnack curve the critical values of the amoeba map are the images of the real points and lie on the boundary of the amoeba \cite{Mi00}. For surfaces this fails.

\begin{theorem}\label{FT:T:plane}
Let $\Pi=P_w$ be a real plane in general position, as in Proposition~\ref{P:plane}. Every fibre of $\Log|_\Pi$ has at most four points, and the set of critical values is the union of $\Log\{F_w(\lambda,\mu):\lambda\in\R\text{ or }\mu\in\R\}$, which lies in $\partial\A(\Pi)$, and of $\Log\{F_w(\lambda,\bar\lambda):\lambda\in H\}$, the image of the real points with nonreal parameters, which is a two-dimensional subset of the interior of $\A(\Pi)$ over which the fibres have three points.
\end{theorem}

\begin{proof}
For $v=w$ the determinant of Proposition~\ref{n7:P:jac} is $\Delta=\det[w_jQ_j,Q_j,w_jP_j,P_j]$, whose columns are the values at the $w_j$ of $tQ,Q,tP,P$, with $P(t)=(t-\lambda)(t-\bar\lambda)$, $Q(t)=(t-\mu)(t-\bar\mu)$. So $\Delta$ is the Vandermonde determinant of $w$ times, up to a fixed sign, the Sylvester determinant of $P,Q$, that is
$$\Delta=\pm\prod_{i<j}(w_j-w_i)\,|\lambda-\mu|^2|\lambda-\bar\mu|^2 .$$
In the coordinates $s=(\lambda+\mu,\lambda\mu)$, in which $z_j=w_j^2-s_1w_j+s_2$ is affine, the Jacobian of $\Log|_\Pi$ is $J/|\lambda-\mu|^2$, which does not vanish for $\lambda,\mu\in H$, also when $\lambda=\mu$. By the proof of Proposition~\ref{P:plane} the points over $\Log F_w(\lambda,\mu)$ correspond to the unordered pairs $\{\lambda^\pm,\mu^\pm\}$, $\lambda^\pm\in\{\lambda,\bar\lambda\}$, $\mu^\pm\in\{\mu,\bar\mu\}$, so there are at most four, the points with a real parameter and the real points $F_w(\lambda,\bar\lambda)$ are critical, and all other points are regular by the formula for $\Delta$. For $\lambda\in H$, $\Log F_w(\lambda,\bar\lambda)=\Log F_w(\lambda,\lambda)$, and $s\mapsto\Log z(s)$ is a local diffeomorphism at $(2\lambda,\lambda^2)$, so this point is interior; its fibre corresponds to the pairs $\{\lambda,\lambda\}$, $\{\bar\lambda,\bar\lambda\}$, $\{\lambda,\bar\lambda\}$. For $\lambda_0\in\R$, $\mu_0\in H$, $G=\Log\circ F_w$ is even in $y=\operatorname{Im}\lambda$, so $G=g(x,y^2,\mu)$ with $g$ analytic and $J=2y\det dg$; hence $\det dg(\lambda_0,0,\mu_0)=\lim_{y\to0}J/(2y)$ is a nonzero multiple of $|\lambda_0-\mu_0|^4$, $g$ is a local diffeomorphism, and the image of a neighbourhood of $(\lambda_0,\mu_0)$ is the image of a half space. The fibre over $\Log F_w(\lambda_0,\mu_0)$ consists of the images of $(\lambda_0,\mu_0)$, $(\lambda_0,\bar\mu_0)$ and their transposes, which have the same images of neighbourhoods, and $G$ is proper; so the point lies on $\partial\A(\Pi)$. Parameters with two distinct real coordinates are treated in the same way with $G=g(x,y^2,x',y'^2)$, and those with $\lambda=\mu$ real are limits of the previous ones, $\partial\A(\Pi)$ being closed.
\end{proof}

The four-to-one property of real planes and their volume are in \cite[Theorem~8.12]{Ni1}; the description of the critical values, and in particular of the surface of interior critical values coming from the real points with nonreal parameters, is what Theorem~\ref{FT:T:plane} adds.

\begin{conjecture}\label{FT:C:interior}
For every Harnack surface every fibre of the amoeba map has at most four points, and every critical value in the interior of the amoeba is the image of a real point.
\end{conjecture}

Mikhalkin \cite[Theorem~1]{Mik} shows that the amoeba map covers the amoeba at most $\beta(V)$ times, $\beta(V)=V\cdot\operatorname{conj}'(V)$ with $\operatorname{conj}'(z)=1/\bar z$; Conjecture~\ref{FT:C:interior} asks for the much smaller bound four on every fibre, regular or not.

\section{Open problems}\label{S:open}
It is not known whether the four-to-one property fails for pentagram block arrangements with $|I|<B$ without condition (F), and whether smooth Harnack surfaces exist among Hadamard products of curves of higher genus. For the second half of Conjecture~\ref{FT:C:interior}, the results of the appendix reduce the question to non real critical points of local degree one with a degenerate second order jet of the logarithmic Gauss map; for Hadamard products of real-rooted curves with $|I|=B$, where $J$ has constant sign on $D$ by Theorem~\ref{FT:T:integral}, these are the zeros of $J$ in $U'$, excluded for blocks of equal or proportional sizes and open for unequal slopes and for blocks with $d,e\ge2$ inside the hulls (Remark~\ref{H:R:blockcond}). One may also ask whether $\Lambda^{-1}(\operatorname{int}\A(V))$ always consists of two copies of $\operatorname{int}\A(V)$, which holds for simple Harnack surfaces and real planes, and whether the real part of a simple Harnack surface is maximal in the sense of the Smith--Thom inequality. The dual question of the minimal volume is treated in \cite{Ni2}.

\appendix

\section{The topology of Harnack surfaces and of real planes}\label{H:intro}

This appendix studies the amoeba map of a Harnack surface from the topological point of view: its critical values, the structure of its fibres, the quotient by the real structure, and the case of real planes in full detail. Throughout the appendix $V\subset(\C^*)^4$ is a smooth irreducible real surface, normalized by a translation so that $\overline V=V$ (Section~\ref{S:prelim}, Conventions), with $\Vol(\A(V))>0$; we write $\sigma=\kappa|_V$ for its real structure, $\R V=\Fix(\sigma)$ for its real part, and $C=\Crit$ for the critical locus of $\Log|_V$. As in Section~\ref{S:prelim}, $\Omega=\A(V)\setminus\Log(C)$ is the open set of regular values in the amoeba, of full measure. We write $V^\pm$ for the open sets of points of $\Log^{-1}(\Omega)\cap V$ at which the Jacobian of $\Log|_V$ is positive or negative, for the complex orientation of $V$ and the standard orientation of $\R^4$. The quotient $Q=V/\sigma$ is a topological $4$-manifold (Proposition~\ref{H:P:quotient}), and $\Log$ induces a proper map $\Lambda\colon Q\to\R^4$.

The main results are the topological characterization of Harnack surfaces through the quotient by the real structure (Theorem~\ref{H:T:topological}), the description of the boundary (Theorem~\ref{H:T:boundary}), the local behaviour at real points and folds, a criterion for interior critical values (Theorem~\ref{H:T:criterion}), and the complete study of real planes and of pentagram and block Hadamard products.

\subsection{Setting}\label{H:S:setting}

We use the following results of the main text. By Lemma~\ref{L:degree} the proper map $\Log|_V$ has degree zero, so over every $x\in\Omega$ there are as many points of positive sign as of negative sign. By Theorem~\ref{n0:T:mod4}, $N(x)\equiv0\bmod4$ on $\Omega$, so $\Vol(\A(V))\le\frac14\Mcal(V)\le\frac14\pi^4\alpha(V)$. By Theorem~\ref{n1:T:char} and Corollary~\ref{TC:C:mass}, $V$ is a Harnack surface if and only if it has maximal mass, $\Mcal(V)=\pi^4\alpha(V)$, and then $N=4$ on $\Omega$ and every fibre over $\Omega$ has the form $\{a,\sigma a,b,\sigma b\}$ with $a,\sigma a$ of one sign and $b,\sigma b$ of the other (Theorem~\ref{n1:T:local}). We say that $V$ has maximal mass if $\Mcal(V)=\pi^4\alpha(V)$.

We also use Mikhalkin's second intersection number $\beta(V)$ \cite[Definition~1.3, Theorem~1]{Mik}, which is always even \cite[Remark~2.1]{Mik}. Following \cite[Proposition~13]{Mik}, for $x\in\R^4$ let $\sigma_x(z)=(e^{2x_j}/\bar z_j)_j$, the antiholomorphic involution of $(\C^*)^4$ whose fixed point set is $\Log^{-1}(x)$; then $\sigma_x(V)=e^{2x}\,\overline V^{-1}$ with $\overline V^{-1}=\{1/\bar z:z\in V\}$, and the fibre of $\Log|_V$ over $x$ is the fixed point set of $\sigma_x$ on $V\cap\sigma_x(V)$.

\begin{lemma}\label{H:L:beta}
There are an integer $\beta(V)\ge0$ and a proper Zariski closed set $Z'\subset(\C^*)^4$ such that for $u\notin Z'$ the intersection $V\cap u\,\overline V^{-1}$ is transverse and consists of exactly $\beta(V)$ points. For $x$ outside a closed null subset of $\R^4$ the intersection $V\cap\sigma_x(V)$ is transverse and has exactly $\beta(V)$ points, and $N(x)\le\beta(V)$.
\end{lemma}

\begin{proof}
The proof of Lemma~\ref{L:transverse} applies verbatim with $\overline V$ replaced by the smooth surface $\overline V^{-1}$, whose logarithmic tangent space at $1/\bar z$ is $-\overline{L_z}$. The positive orthant $\R_{>0}^4$ is Zariski dense in $(\C^*)^4$, so $Z'\cap\R^4_{>0}$ is a proper real algebraic subset, closed and null, and so is its preimage under the diffeomorphism $x\mapsto e^{2x}$. The fibre over $x$ is contained in $V\cap\sigma_x(V)$.
 The argument uses only the smooth loci of $V$ and of $\overline V^{-1}$, as in Lemma~\ref{L:transverse}, so the lemma holds also for singular irreducible surfaces, which is how it is used for Hadamard products in Theorem~\ref{H:T:betaHad}.
\end{proof}

\begin{lemma}\label{H:L:real}
Every real point of $V$ is a critical point at which $d(\Log|_V)$ has rank two; more precisely the logarithmic tangent space $T_p=L_p$ at $p\in\R V$ is the complexification of the real plane $T_p\cap\R^4$.
\end{lemma}

\begin{proof}
In logarithmic coordinates $\sigma$ is $\zeta\mapsto\bar\zeta$, so it maps $T_p$ onto $\overline{T_p}$, and as $\sigma$ preserves $V$ and fixes $p$, $\overline{T_p}=T_p$. A conjugation invariant complex subspace is the complexification of its real points, so $\dim_\R(T_p\cap\R^4)=2$. The kernel of $d(\Log|_V)_p=\operatorname{Re}|_{T_p}$ is $T_p\cap i\R^4=i(T_p\cap\R^4)$, of dimension two.
\end{proof}

Let $\T^4$ be the compact torus and $\mathcal G$ the group of the maps $z\mapsto\theta z$ and $z\mapsto\theta\bar z$ with $\theta\in\T^4$. Every element of $\mathcal G$ satisfies $\Log\circ g=\Log$, and $\mathcal G_V=\{g\in\mathcal G:g(V)=V\}$ is the stabilizer of $V$.

\begin{proposition}\label{H:P:stab}
If $V$ is a Harnack surface, then $\mathcal G_V=\{\mathrm{id},\sigma\}$. In particular $V$ is not the preimage of another surface under an isogeny of degree at least two.
\end{proposition}

\begin{proof}
The subgroup $K=\mathcal G_V\cap\T^4$ is finite by Lemma~\ref{n1:L:stab}, and $\mathcal G_V$ is generated by $K$ and $\sigma$, since the product of two antiholomorphic elements is holomorphic; so $\Gamma=\mathcal G_V$ has order $2|K|$. Let $x\in\Omega$. An element $\theta\neq1$ of $K$ has no fixed point in $(\C^*)^4$, and an antiholomorphic element $g(z)=\theta\bar z$ of $\Gamma$ is a real structure of $V$, whose fixed points are critical by the argument of Lemma~\ref{H:L:real} applied to $g$, which in logarithmic coordinates is $\zeta\mapsto\bar\zeta+\mathrm{const}$. So $\Gamma$ acts freely on the fibre over $x$. Holomorphic elements preserve the orientation of $V$, and so do antiholomorphic ones, $V$ having complex dimension two; all elements satisfy $\Log\circ g=\Log$; so $\Gamma$ preserves the signs, and the number $N_+(x)$ of positive points is divisible by $|\Gamma|=2|K|$. By Lemma~\ref{L:degree} and Theorem~\ref{n1:T:char}, $N_+(x)=2$, hence $|K|=1$. If $V=\varphi^{-1}(W)$ for an isogeny $\varphi$ of degree at least two, its kernel, a nontrivial finite subgroup of the compact torus, lies in $K$.
\end{proof}

The divisibility of the fibre counts by $2|\Gamma|$ used in this proof is \cite[Theorem~5.9]{Ni1}.

The basic examples are the products of simple Harnack curves (Corollary~\ref{n0:C:sharp}) and the real planes in general position (Proposition~\ref{P:plane}).

\subsection{Critical points, folds and finite fibres}\label{H:S:crit}

For $p\in V$ let $T_p=L_p\subset\C^4$ be the logarithmic tangent space, $B_p$ a $4\times2$ matrix whose columns form a basis of $T_p$, $\delta(p)=-\det(B_p,\overline{B_p})$ and $\ell_p=T_p\cap\R^4$. Under a change of basis $B\mapsto Bg$ the number $\det(B,\bar B)$ is multiplied by $|\det g|^2>0$, and it is real: its conjugate is $\det(\bar B,B)$, which equals $\det(B,\bar B)$ because exchanging two blocks of two columns is an even permutation. So the sign and the zero set of $\delta$ are well defined, and locally $\delta$ is a real analytic function.

\begin{lemma}\label{H:L:crit}
(a) The critical locus is $C=\{\delta=0\}=\{p:\ell_p\neq0\}$, and the kernel of $d(\Log|_V)_p$ is $i\ell_p$.

\noindent(b) Let $C_2=\{p:\dim_\R\ell_p=2\}$. On $C_2$ the rank of $d(\Log|_V)$ is $2$, the function $\delta$ vanishes to second order, and $\Hm^3(\Log(C_2))=0$.

\noindent(c) Let $C_{\mathrm{sing}}=\{p\in C\setminus C_2:d\delta_p=0\}$ and $C_{\mathrm{reg}}=C\setminus(C_2\cup C_{\mathrm{sing}})$, a smooth real hypersurface of $V$. At $p\in C_{\mathrm{reg}}$ the map $\Log|_V$ is a Whitney fold if and only if $i\ell_p\not\subset T_pC$. The set $\Sigma$ of the points of $C_{\mathrm{reg}}$ which are not folds satisfies $\Hm^3(\Log(\Sigma))=0$.
\end{lemma}

\begin{proof}
(a) The kernel of $\operatorname{Re}|_{T_p}$ is $T_p\cap i\R^4=i\ell_p$, by Lemma~\ref{L:logtangent}. The determinant $\det(B,\bar B)$ vanishes exactly when $T_p\cap\overline{T_p}\neq0$; this complex subspace is conjugation invariant, so it is nonzero if and only if it contains a nonzero real vector, that is, if and only if $\ell_p\neq0$.

(b) After a permutation of the coordinates, which is real and changes $\delta$ at most by a sign, the subspaces near $T_p$ are the column spans of the matrices $\binom IZ$ with $Z=X+iY\in\C^{2\times2}$, and $\det\begin{pmatrix}I&I\\Z&\bar Z\end{pmatrix}=\det(\bar Z-Z)=\det(-2iY)=-4\det Y$, so that $\delta=4\det Y$ in this chart, up to a positive factor. A vector $\binom x{Zx}$ of the span is real if and only if $x$ is real and $Yx=0$, so $\ell\cong\ker Y$. On $C_2$ we have $Y=0$, so $\det Y$ vanishes to second order in $Z$, and $\delta$, the composite of $4\det Y$ with the logarithmic Gauss map, vanishes to second order on $V$. The kernel $i\ell_p$ has dimension two, so the rank is two. By the Sard type theorem of Federer \cite[Theorem~3.4.3]{Fe}, the image of the set where a smooth map has rank at most $\nu$ has vanishing $\Hm^s$-measure for $s>\nu$; with $\nu=2$, $s=3$ this gives $\Hm^3(\Log(C_2))=0$.

(c) At $p\in C_{\mathrm{reg}}$ the Jacobian vanishes to first order along the smooth hypersurface $C_{\mathrm{reg}}$ and the kernel is a line, so by Morin's criterion \cite{Mo}, see also \cite{Wh,GG}, $\Log|_V$ is a fold exactly where the kernel is transverse to the hypersurface. On $\Sigma$ the kernel is tangent to $C_{\mathrm{reg}}$, so $\Log|_{C_{\mathrm{reg}}}$ has rank at most two there, and Federer's theorem gives $\Hm^3(\Log(\Sigma))=0$.
\end{proof}

The stratification of the critical locus by the dimension of $\ell_p$ is Mikhalkin's stratification by the rank of critical points, \cite[Definition~3.5, Proposition~10]{Mik}, where the image $d\Log(\ell_p)$ is shown to have the dimension of $\ell_p$.

We say that $V$ satisfies condition (H) if $C_{\mathrm{sing}}$ has dimension at most $2$, and condition (H2) if $C_{\mathrm{sing}}\cup C_2$ has dimension at most $2$. By Lemma~\ref{H:L:real}, $\R V\subset C_2$. Products of simple Harnack curves satisfy (H2): for them $C=(\R C_1\times C_2)\cup(C_1\times\R C_2)$ and $\delta=\delta_1\delta_2$, up to a positive factor, where $\delta_i$ vanishes to first order on $\R C_i$ because the logarithmic Gauss map of a simple Harnack curve is totally real \cite{Mi00}; so $d\delta\neq0$ on $(\R C_1\times(C_2\setminus\R C_2))\cup((C_1\setminus\R C_1)\times\R C_2)$, $C_{\mathrm{sing}}=\emptyset$ and $C_2=\R C_1\times\R C_2=\R V$. Real planes satisfy (H2) by Proposition~\ref{H:P:Cstructure}.

\begin{lemma}\label{H:L:finite}
The set of points of $\R^4$ over which the fibre of $\Log|_V$ is infinite has Hausdorff dimension at most $2$.
\end{lemma}

\begin{proof}
Let $\mu(z)=(|z_1|^2,\dots,|z_4|^2)$, a polynomial map in the real coordinates with $\Log=\frac12\log\circ\mu$, and let $S\subset V$ be the set of points at which the fibre of $\mu|_V$ has positive local dimension. By Hardt's triviality theorem \cite[Theorem~9.3.2]{BCR}, there is a finite partition of $\mu(V)$ into semialgebraic sets $B_i$ over each of which $\mu|_V$ is semialgebraically trivial, with fibre $F_i$; the set $S$ corresponds over $B_i$ to $B_i\times F_i'$, where $F_i'$ is the set of points of positive local dimension of $F_i$, so $S$ is semialgebraic and $\dim S\ge\dim\mu(S)+1$. If $\dim S=4$, then $S$ contains a nonempty open subset $U$ of $V$ with $\dim\mu(U)\le3$, so the Jacobian of $\Log|_V$ vanishes on $U$, hence on the connected manifold $V$ by analyticity, and the volume vanishes. So $\dim\mu(S)\le2$, and the image of $\mu(S)$ under the diffeomorphism $\frac12\log$ has Hausdorff dimension at most $2$.
\end{proof}

We say that $V$ satisfies condition (F) if all fibres of $\Log|_V$ are finite, as in Section~\ref{S:prelim}.

\subsection{The quotient by the real structure}\label{H:S:quotient}

For $V=\mathbb{CP}^2$ with complex conjugation the quotient is the $4$-sphere, a classical result of Arnold, Kuiper and Massey \cite{Ar,Ku74,Ma73}; the following proposition is the local and Euler characteristic part of this picture for an arbitrary real surface. The local structure and the Euler characteristic formula are classical and go back to Arnold \cite{Ar}; we include the proof for completeness.

\begin{proposition}\label{H:P:quotient}
Let $V\subset(\C^*)^4$ be a smooth irreducible surface with $\overline V=V$, and let $\pi\colon V\to Q=V/\sigma$ be the quotient map. Then $Q$ is a connected orientable topological $4$-manifold, $\pi(\R V)$ is a closed locally flat topological surface in $Q$, $Q\setminus\pi(\R V)$ carries a unique smooth structure for which $\pi$ is a two sheeted covering over it, and the map $\Lambda\colon Q\to\R^4$ with $\Lambda\circ\pi=\Log|_V$ is continuous and proper. Moreover $\chi(V)=2\chi(Q)-\chi(\R V)$, where $\chi$ denotes the Euler characteristic with compact supports, which for manifolds of even dimension equals the ordinary Euler characteristic.
\end{proposition}

\begin{proof}
The metric $\sum_j|dz_j|^2/|z_j|^2$ is invariant under the conjugation, so its restriction to $V$ is a Kähler metric for which $\sigma$ is an isometry. Let $p\in\R V$. The exponential map $\exp_p$ of this metric is a diffeomorphism from a ball $B\subset T_pV$ onto a neighbourhood $U$ of $p$, and $\sigma\circ\exp_p=\exp_p\circ d\sigma_p$ because $\sigma$ is an isometry fixing $p$. The differential $d\sigma_p$ is an antilinear involution of $T_pV\simeq\C^2$, so in a suitable complex basis it is the coordinatewise conjugation. Hence $U/\sigma$ is homeomorphic to a neighbourhood of the origin in $\R^2\times(\R^2/\{\pm1\})$, where $\{\pm1\}$ acts on $y=(y_1,y_2)$ by $y\mapsto-y$. The map $y_1+iy_2\mapsto(y_1+iy_2)^2$ induces a continuous bijection from $\R^2/\{\pm1\}$ onto $\R^2$ which is proper, hence a homeomorphism. Therefore $Q$ is a topological $4$-manifold near $\pi(p)$, and $\pi(\R V)$ corresponds to $\R^2\times\{0\}$, which is locally flat. Off $\R V$ the involution acts freely and properly, so $Q\setminus\pi(\R V)$ is a smooth manifold and $\pi$ a two sheeted covering over it. The space $Q$ is connected because $V$ is.

The involution $\sigma$ preserves the orientation of $V$, so $Q\setminus\pi(\R V)$ inherits an orientation. Every loop in $Q$ can be pushed off the locally flat surface $\pi(\R V)$ of codimension two, so $\pi_1(Q\setminus\pi(\R V))\to\pi_1(Q)$ is onto; since the first Stiefel--Whitney class of $Q$ restricts to that of the orientable manifold $Q\setminus\pi(\R V)$, it vanishes, and $Q$ is orientable. The map $\Lambda$ is continuous by the universal property of the quotient, and proper because the preimage of a compact set $K$ is $\pi(\Log^{-1}(K)\cap V)$, the image of a compact set.

Compactly supported Euler characteristics are additive for decompositions into a closed set and its open complement, and multiplicative for finite coverings; all sets below are semialgebraic, so their compactly supported Euler characteristics are finite. We get $\chi_c(V)=\chi_c(\R V)+2\chi_c(Q\setminus\pi(\R V))$ and $\chi_c(Q)=\chi_c(Q\setminus\pi(\R V))+\chi_c(\R V)$, hence $\chi_c(V)=2\chi_c(Q)-\chi_c(\R V)$. For a manifold $M$ of dimension $d$, Poincaré duality with coefficients in $\Z/2$ gives $\chi_c(M)=(-1)^d\chi(M)$.
\end{proof}

We write $Q^\pm=\pi(V^\pm)$. These are open subsets of the smooth part of $Q$, and $\Lambda$ is a local diffeomorphism on them.

\subsection{The topological characterization}\label{H:S:topological}

\begin{theorem}\label{H:T:topological}
Let $V\subset(\C^*)^4$ be a smooth irreducible surface with $\overline V=V$ and $\Vol(\A(V))>0$. The following conditions are equivalent.

\smallskip
\noindent(a) The amoeba map is four-to-one over $\Areg$, that is, $N=4$ on $\Areg$.

\noindent(b) The restrictions $\Log|_{V^+}\colon V^+\to\Areg$ and $\Log|_{V^-}\colon V^-\to\Areg$ are two sheeted coverings, and $\sigma$ is the nontrivial deck transformation of each of them.

\noindent(c) The map $\Lambda$ restricts to homeomorphisms $Q^+\to\Areg$ and $Q^-\to\Areg$.

\noindent(d) The map $\Lambda$ is injective on $Q^+$ and on $Q^-$.
\smallskip

\noindent Every Harnack surface satisfies (a) to (d). Conversely, a surface satisfying (a) to (d) is a Harnack surface if and only if it has maximal mass, and Theorem~\ref{n3:T:counter} shows that maximal mass does not follow from (a). In particular, under (a), the open set $\Lambda^{-1}(\Areg)$ of $Q$, whose complement has measure zero, is the disjoint union of two copies of $\Areg$, distinguished by the orientation of $\Lambda$, and $\Log^{-1}(\Areg)\cap V$ is the disjoint union of two principal $\Z/2$-bundles over $\Areg$ with structure group $\{\mathrm{id},\sigma\}$, classified by two classes $w^\pm(V)\in H^1(\Areg;\Z/2)$.
\end{theorem}

\begin{proof}
Assume (a) and let $x\in\Areg$. The involution $\sigma$ preserves the fibre, acts on it without fixed points, since real points are critical (Lemma~\ref{H:L:real}), and preserves signs, since it is antiholomorphic on a surface and $\Log\circ\sigma=\Log$. By Lemma~\ref{L:degree} the fibre has two points of each sign, so the two positive points form one $\sigma$-orbit and the two negative points another. The map $\Log|_{V^+}\colon V^+\to\Areg$ is a local diffeomorphism, and it is proper, since $V^+$ is closed in the manifold $\Log^{-1}(\Areg)\cap V$, on which $\Log$ is proper over $\Areg$; all its fibres have exactly two points. A proper local diffeomorphism with fibres of constant cardinality two is a two sheeted covering. The involution $\sigma$ preserves $V^+$ and the fibres, and has no fixed point, so it is the nontrivial deck transformation. The same holds for $V^-$. This proves (b).

Assume (b). Then $Q^+=V^+/\sigma$, and the map $Q^+\to\Areg$ induced by $\Log$ is a continuous bijection, since the fibres of $\Log|_{V^+}$ are exactly the $\sigma$-orbits, and a local homeomorphism, since $V^+\to Q^+$ and $V^+\to\Areg$ are coverings; a bijective local homeomorphism is a homeomorphism. The same holds for $Q^-$, which proves (c). Trivially (c) implies (d).

Assume (d). Let $x\in\Areg$. The fibre $\Lambda^{-1}(x)$ consists of $N(x)/2$ points, because $\Log^{-1}(x)\cap V$ is a union of free $\sigma$-orbits, and the points of $\Lambda^{-1}(x)$ have well defined signs, since $\sigma$ preserves signs. By Lemma~\ref{L:degree} it contains as many points of each sign, and by (d) at most one of each sign. As $N(x)\geq4$ by Theorem~\ref{n0:T:mod4}, we get $N(x)/2=2$, which is (a).

A Harnack surface satisfies (a) by Theorem~\ref{n1:T:char}. Conversely, if (a) holds and $V$ has maximal mass, then $\#\Fix(\rho_\psi|_V)=\alpha(V)$ for almost every $\psi$ by Corollary~\ref{C:finite}, and Theorem~\ref{n1:T:char} shows that $V$ is a Harnack surface; and a Harnack surface has maximal mass. The surface of Theorem~\ref{n3:T:counter} is smooth, real, four-to-one over $\Areg$ and not of maximal mass. The final assertions follow from (b) and (c).
\end{proof}

\subsection{The boundary of the amoeba}\label{H:S:boundary}

\begin{lemma}\label{H:L:boundarygeneric}
Let $V$ satisfy (H). There is a subset $\mathcal B_0\subset\R^4$ with $\Hm^3(\mathcal B_0)=0$ such that for every critical value $x_0\notin\mathcal B_0$ the fibre over $x_0$ is finite and all its critical points are fold points whose image germs at $x_0$ are one and the same real analytic hypersurface germ $H$.
\end{lemma}

\begin{proof}
We take for $\mathcal B_0$ the union of five sets. The first is $\Log(C_2)$, of vanishing $\Hm^3$-measure by Lemma~\ref{H:L:crit}(b); it contains $\Log(\R V)$. The second is $\Log(C_{\mathrm{sing}})$, the image of a semianalytic set of dimension at most two under a smooth map, hence of Hausdorff dimension at most two by (H). The third is $\Log(\Sigma)$, of vanishing $\Hm^3$-measure by Lemma~\ref{H:L:crit}(c). The fourth is the set of points with an infinite fibre, of Hausdorff dimension at most two by Lemma~\ref{H:L:finite}. The fifth is the set of points lying on two distinct germs of fold images: the fold set $C_{\mathrm{reg}}\setminus\Sigma$ is a real analytic $3$-manifold with countably many components on which $\Log$ is an immersion, so the fold images form a countable union of embedded real analytic hypersurfaces, and two of them either coincide near a point or meet near it in a real analytic set of dimension at most two; so the fifth set is a countable union of sets of dimension at most two. Outside $\mathcal B_0$ the fibre is finite, its critical points lie in $C_{\mathrm{reg}}\setminus\Sigma$, and their image germs coincide.
\end{proof}

\begin{theorem}\label{H:T:boundary}
Let $V$ be a Harnack surface satisfying (H). For $\Hm^3$-almost every point $x_0\in\partial\A(V)$ the fibre of $\Log|_V$ over $x_0$ consists of exactly two points $p$ and $\sigma(p)$, with $p\notin\R V$. Both are fold points with the same image germ, a real analytic hypersurface $H$ through $x_0$; both folds open to the side of $H$ which lies in the amoeba, and near $x_0$ one has $N=4$ on that side and $N=0$ on the other. Each of the two folds joins a sheet of $V^+$ to a sheet of $V^-$, and $\sigma$ maps the two sheets meeting at $p$ to the two sheets meeting at $\sigma(p)$.
\end{theorem}

\begin{proof}
A regular point over $x_0\in\partial\A(V)$ would map a neighbourhood onto a neighbourhood of $x_0$, so every point over a boundary point is critical. Let $x_0\in\partial\A(V)\setminus\mathcal B_0$, with $\mathcal B_0$ as in Lemma~\ref{H:L:boundarygeneric}. The fibre is finite and consists of fold points $p_1,\dots,p_r$ with the same image germ $H$. By properness, the points of $V$ over a small neighbourhood of $x_0$ lie near $p_1,\dots,p_r$, and each fold contributes two preimages over the points on one side of $H$ and none over the other side. If two folds opened to different sides, every point near $x_0$ off $H$ would lie in $\A(V)$, and $x_0$ would be an interior point of the closed set $\A(V)$. So all folds open to the same side, $N=2r$ on that side near $x_0$, and $N=0$ on the other. The points of the first side near $x_0$ off the null set $\Log(C)$ lie in $\Omega$, where $N=4$, so $r=2$. The fibre is $\sigma$-invariant and contains no real point, since $x_0\notin\Log(\R V)$, so it is $\{p,\sigma p\}$ with $p\neq\sigma p$. At a fold the Jacobian changes sign along a curve transverse to the fold, because $\delta$ vanishes to first order; so the two preimages near $p$ over a point of the interior side have opposite signs. Finally $\sigma$ commutes with $\Log$ and preserves signs.
\end{proof}

Mikhalkin shows that the boundary of the amoeba of a half dimensional variety carries a one dimensional multifoliation on an open dense subset \cite[Lemma~11, Corollary~12]{Mik}; Lemma~\ref{H:L:boundarygeneric} and Theorem~\ref{H:T:boundary} describe, for Harnack surfaces, the fibres over almost every boundary point.

\subsection{Simple Harnack surfaces}\label{H:S:simple}

\begin{definition}\label{H:D:simple}
A Harnack surface $V$ is simple if $\Log(C)\subset\partial\A(V)$, that is, if $\Log|_V$ has no critical value in the interior of its amoeba. Since every point over a boundary point is critical, this is equivalent to $\Log(C)=\partial\A(V)$, and also to $C=V\cap\Log^{-1}(\partial\A(V))$.
\end{definition}

\begin{theorem}\label{H:T:simple}
Let $V\subset(\C^*)^4$ be a smooth irreducible surface with $\overline V=V$ which is a simple Harnack surface. Then $V\setminus C$ is the disjoint union of the two $\sigma$-invariant open sets $V^+$ and $V^-$, on which the Jacobian of $\Log|_V$ is positive and negative, and $\Log$ maps each of them onto $\operatorname{int}\A(V)$ as a two sheeted covering with deck transformation $\sigma$. Moreover the following hold.

\smallskip
\noindent(a) The quotient $Q$ is the union of the two open sets $Q^\pm=V^\pm/\sigma$, each mapped homeomorphically onto $\operatorname{int}\A(V)$ by $\Lambda$, and of the closed set $\pi(C)=\Lambda^{-1}(\partial\A(V))$; if moreover $V$ satisfies (H), then $\Lambda|_{\pi(C)}$ is injective over $\Hm^3$-almost every point of $\partial\A(V)$.

\noindent(b) For each connected component $U$ of $\operatorname{int}\A(V)$, the open set $V\cap\Log^{-1}(U)$ has two, three or four connected components, according to whether none, one or both of the classes $w^\pm(V)|_U$ vanish, and every component over which the covering is trivial is mapped homeomorphically onto $U$.

\noindent(c) $\chi(V)=2\chi(Q)-\chi(\R V)$ and $\chi(V)=4\chi(\operatorname{int}\A(V))+\chi_c(C)$.
\smallskip

\noindent Conversely, by Corollary~\ref{TC:C:mass}, a smooth irreducible surface with $\overline V=V$, $\Vol(\A(V))>0$, maximal mass and $\Log(C)\subset\partial\A(V)$ is a simple Harnack surface.
\end{theorem}

\begin{proof}
Since $\Log(C)\subset\partial\A(V)$ we have $\Areg=\operatorname{int}\A(V)$ and $\Log^{-1}(\Areg)\cap V=V\setminus C$, and a Harnack surface satisfies the conditions of Theorem~\ref{H:T:topological}; so the first statement is condition (b) of that theorem. For (a), $Q\setminus\pi(C)=Q^+\sqcup Q^-$, Theorem~\ref{H:T:topological}(c) gives the homeomorphisms, $\Lambda^{-1}(\partial\A(V))=\pi(C)$ because every point over a boundary point is critical, and the injectivity over almost every boundary point is Theorem~\ref{H:T:boundary}. For (b), the restriction of the two sheeted covering $V^+\to\operatorname{int}\A(V)$ to a component $U$ is trivial if and only if $w^+(V)|_U$ vanishes, in which case its total space has two components, each mapped homeomorphically onto $U$, and otherwise its total space is connected; the same holds for $V^-$. For (c), the first formula is Proposition~\ref{H:P:quotient}; the covering $V\setminus C\to\operatorname{int}\A(V)$ has four sheets, so $\chi_c(V\setminus C)=4\chi_c(\operatorname{int}\A(V))=4\chi(\operatorname{int}\A(V))$, the last equality by Poincar\'e duality for the open $4$-manifold $\operatorname{int}\A(V)$, and additivity of $\chi_c$ for $V=(V\setminus C)\sqcup C$ gives the last formula. The converse statement follows from Corollary~\ref{TC:C:mass} and Definition~\ref{H:D:simple}.
\end{proof}

The question whether every Harnack surface is simple has a negative answer: real planes are Harnack surfaces which are not simple (Theorem~\ref{H:T:planes}). The reason is a local phenomenon at real points, to which we turn now.

\subsection{Real points of real surfaces}\label{H:S:realpoints}

In this section $V$ is as in Section~\ref{H:S:setting}. By Lemma~\ref{H:L:real} every real point is a critical point of rank two. We describe $\Log|_V$ near a real point.

\begin{lemma}\label{H:L:chart}
Let $p\in\R V$. There is a biholomorphism $\Gamma$ from a neighbourhood of $0$ in $\C^2$ onto a neighbourhood of $p$ in $V$ with $\Gamma(0)=p$ and $\sigma(\Gamma(t))=\Gamma(\bar t)$.
\end{lemma}

\begin{proof}
The real part $\R V$ is the fixed point set of the real analytic involution $\sigma$, and by Lemma~\ref{H:L:real} and Kobayashi's theorem \cite{Kob} it is a closed real analytic submanifold of dimension two, totally real in $V$. Let $\gamma$ be a real analytic parametrization of $\R V$ near $p$ with $\gamma(0)=p$ and injective differential, defined on a neighbourhood of $0$ in $\R^2$, and let $\Gamma$ be its holomorphic extension to a neighbourhood of $0$ in $\C^2$. If $f$ is a local holomorphic defining function of $V$ in $(\C^*)^4$, then $f\circ\Gamma$ is holomorphic and vanishes on real points, so it vanishes identically, and $\Gamma$ takes values in $V$. The tangent space $T_p\R V$ is the fixed space of the antilinear involution $d\sigma_p$ of $T_pV$, so $T_pV=T_p\R V\oplus iT_p\R V$ and the complex linear extension $d\Gamma_0$ of $d\gamma_0$ is an isomorphism; hence $\Gamma$ is a local biholomorphism. Finally $t\mapsto\sigma(\Gamma(\bar t))$ is holomorphic, takes values in $V$, and coincides with $\Gamma$ on real points, since $\sigma$ fixes $\gamma(s)$; so it equals $\Gamma$.
\end{proof}

We write $t=s+iy$ with $s,y\in\R^2$, $F(s,y)=\Log\Gamma(s+iy)$, and $\mathcal J(s,y)$ for the determinant of $dF(s,y)$ with respect to the coordinates $(s_1,s_2,y_1,y_2)$. Since $\Log\circ\sigma=\Log$, we have $F(s,-y)=F(s,y)$, hence $\mathcal J(s,-y)=\mathcal J(s,y)$, and $\mathcal J(s,0)=0$ because real points are critical. A smooth function which is even in $y$ and vanishes for $y=0$ has a Taylor expansion in $y$ without terms of degree $0$, $1$ and $3$, so
$$\mathcal J(s,y)=J_s(y)+O(|y|^4)$$
uniformly for $s$ near $0$, where $J_s(y)=\frac12\partial_y^2\mathcal J(s,0)[y,y]$ is a quadratic form in $y$ depending smoothly on $s$. The map $\psi(s)=F(s,0)=\Log\gamma(s)$ is an immersion near $0$: the kernel of $d(\Log|_V)_p$ is $i\ell_p$ by Lemma~\ref{H:L:crit}, and in logarithmic coordinates the real tangent directions of $\R V$ at $p$ form the real plane $\ell_p=T_p\cap\R^4$, on which $\operatorname{Re}$ is injective.

\begin{definition}\label{H:D:elliptic}
A real point $p$ is elliptic if the quadratic form $J_0$ is definite, and hyperbolic if $J_0$ is indefinite and nondegenerate.
\end{definition}

This does not depend on the chart: two charts as in Lemma~\ref{H:L:chart} differ by a biholomorphism $h$ with $h(\bar t)=\overline{h(t)}$, so that $s'=h(s)+O(|y|^2)$ and $y'=dh_s\,y+O(|y|^3)$ with $dh_s$ real; the Jacobian of the change of coordinates at $y=0$ is $(\det dh_s)^2>0$, and therefore $J'_{h(s)}(dh_sy)=(\det dh_s)^{-2}J_s(y)$, a positive multiple of the pull back by a linear isomorphism.

\begin{lemma}\label{H:L:quad}
Let $H\colon\R^2\to\R^2$ be a quadratic map, that is, both components are quadratic forms, let $j(y)=\det dH(y)$, a quadratic form, and let $\mathcal E(\theta)=H(\cos\theta,\sin\theta)$. Then $\mathcal E(\theta)=c+u\cos2\theta+v\sin2\theta$ for some $c,u,v\in\R^2$, and $j(\cos\theta,\sin\theta)=2\det(\mathcal E(\theta),\mathcal E'(\theta))$.

\noindent(a) If $j$ is definite, then $H(y)\neq0$ for $y\neq0$, the curve $\mathcal E|_{[0,\pi]}$ is a nondegenerate ellipse traversed once, with the origin in its interior, the winding number of $\mathcal E|_{[0,2\pi]}$ around $0$ is $\pm2$, and every $w\neq0$ has exactly two preimages under $H$, of the form $y$ and $-y$.

\noindent(b) If $j$ is indefinite and nondegenerate, then $H$ has a fold at every $y\neq0$ with $j(y)=0$: there $dH(y)$ has rank one, and the derivative of $j$ in the direction of the kernel of $dH(y)$ is not zero.
\end{lemma}

\begin{proof}
Writing $H(y)=(y^{\mathsf T}G_1y,y^{\mathsf T}G_2y)$ and using $\cos^2\theta=\frac12(1+\cos2\theta)$, $\sin^2\theta=\frac12(1-\cos2\theta)$ and $2\cos\theta\sin\theta=\sin2\theta$ gives the form of $\mathcal E$. Let $\omega(\theta)=(\cos\theta,\sin\theta)$, so that $\omega'=(-\sin\theta,\cos\theta)$ and $\det(\omega,\omega')=1$. Euler's formula gives $dH(\omega)\omega=2H(\omega)=2\mathcal E$, and $dH(\omega)\omega'=\frac d{d\theta}H(\omega(\theta))=\mathcal E'$. Hence $j(\omega)=j(\omega)\det(\omega,\omega')=\det(dH(\omega)\omega,dH(\omega)\omega')=2\det(\mathcal E,\mathcal E')$. Put $f(\theta)=\det(\mathcal E(\theta),\mathcal E'(\theta))$; then $f'=\det(\mathcal E,\mathcal E'')$, since $\det(\mathcal E',\mathcal E')=0$.

(a) If $j$ is definite, $f$ has constant sign, so $\mathcal E(\theta)\neq0$ for all $\theta$, and $H(y)\neq0$ for $y\neq0$ by homogeneity. The argument of $\mathcal E(\theta)$ is strictly monotone, since its derivative is $f/|\mathcal E|^2$. The curve $\theta\mapsto\mathcal E(\theta)$, $\theta\in[0,\pi]$, is the image of the circle $(\cos2\theta,\sin2\theta)$, traversed once, under the affine map $X\mapsto c+X_1u+X_2v$. Along a closed curve with strictly monotone argument the total variation of the argument is a nonzero multiple of $2\pi$, so the winding number of $\mathcal E|_{[0,\pi]}$ around $0$ is not zero. If $u$ and $v$ were linearly dependent, the curve would be contained in a line; if this line passed through $0$, then $\mathcal E$ and $\mathcal E'$ would be parallel and $f$ would vanish, and otherwise the winding number around $0$ would be zero. So the curve is a nondegenerate ellipse traversed once, the winding number of such a curve around a point off it is $0$ or $\pm1$, hence it is $\pm1$ and $0$ lies inside. Over $[0,2\pi]$ the ellipse is traversed twice, which gives $\pm2$. A point $w=\rho e^{i\phi}\neq0$ has a preimage $\lambda\omega(\theta)$, $\lambda>0$, if and only if the argument of $\mathcal E(\theta)$ equals $\phi$ modulo $2\pi$ and $\lambda^2|\mathcal E(\theta)|=\rho$; as the argument is strictly monotone with total variation $\pm4\pi$ over $[0,2\pi]$, there are exactly two such $\theta$, differing by $\pi$, which gives the preimages $y$ and $-y$.

(b) Let $y=\lambda\omega(\theta_0)\neq0$ with $j(y)=0$; by homogeneity we may assume $\lambda=1$. If $\mathcal E(\theta_0)=0$, then $f(\theta_0)=f'(\theta_0)=0$, so $\theta_0$ would be a double zero of $\theta\mapsto j(\omega(\theta))$ and $j$ would have a double root, which is excluded. So $\mathcal E(\theta_0)\neq0$, $dH(\omega)\omega=2\mathcal E\neq0$, and $dH(\omega)$ has rank one since $j(\omega)=0$. As $f(\theta_0)=0$, we have $\mathcal E'=\kappa\mathcal E$ for some $\kappa\in\R$, and $v=\omega'-\frac\kappa2\omega$ spans the kernel of $dH(\omega)$. Since $dj_\omega(\omega)=2j(\omega)=0$, we get $dj_\omega(v)=dj_\omega(\omega')=\frac d{d\theta}j(\omega(\theta))|_{\theta_0}=2f'(\theta_0)$. A nonzero quadratic form with two distinct real null lines vanishes to first order along each of them on the circle, so $f'(\theta_0)\neq0$. A map germ between surfaces of corank one whose Jacobian has nonzero derivative along the kernel is a fold, by Whitney's criterion \cite{Wh}, see also \cite{GG}.
\end{proof}

\begin{lemma}\label{H:L:reduced}
Let $p\in\R V$ and let $\Gamma$, $F$ and $\psi$ be as above. There are $u_0,r_0>0$, a diffeomorphism $\Xi\colon(s,y)\mapsto(u,y)$ from a neighbourhood of $0$ onto $\{|u|<u_0\}\times\{|y|<r_0\}$, with inverse $(u,y)\mapsto(s(u,y),y)$ and $s(u,-y)=s(u,y)$, and a diffeomorphism $\Theta$ from a neighbourhood of $x_0=\Log p$ onto a neighbourhood of $0$ in $\R^2\times\R^2$, such that
$$\Theta\circ F\circ\Xi^{-1}(u,y)=(u,g(u,y)),$$
where $g(u,0)=0$, $g(u,-y)=g(u,y)$, and $g(u,y)=\frac12H_u(y)+R(u,y)$ with $H_u=\partial_y^2g(u,0)$ a quadratic map depending continuously on $u$ and $|R|\le K|y|^4$, $|\partial_yR|\le K|y|^3$, $|\partial_y^2R|\le K|y|^2$ for a constant $K$. Moreover $\det dH_u(y)=c(u)J_{s(u,0)}(y)$ with $c$ continuous and nowhere zero. The real points of the neighbourhood correspond to $y=0$, and their images to $\{w=0\}$ in the coordinates $(u,w)$ given by $\Theta$.
\end{lemma}

\begin{proof}
Let $\mathcal T_0=d\psi_0(\R^2)$, a plane in $\R^4$, let $\Pi_0\colon\R^4\to\R^2$ be a linear map whose restriction to $\mathcal T_0$ is an isomorphism and whose kernel is $\mathcal T_0^\perp$, and let $E_\perp$ be a $4\times2$ matrix whose columns form an orthonormal basis of $\mathcal T_0^\perp$. Put $u(s,y)=\Pi_0(F(s,y)-x_0)$. Since $\partial_su(0,0)=\Pi_0\,d\psi_0$ is invertible, the map $\Xi(s,y)=(u(s,y),y)$ is a local diffeomorphism, and its inverse has the form $(u,y)\mapsto(s(u,y),y)$; as $F$ is even in $y$, so are $u$ and, by uniqueness, $s(u,y)$. Let $w_0(u)=E_\perp^{\mathsf T}(\psi(s(u,0))-x_0)$ and $\Theta(x)=\bigl(\Pi_0(x-x_0),\ E_\perp^{\mathsf T}(x-x_0)-w_0(\Pi_0(x-x_0))\bigr)$, a diffeomorphism near $x_0$ because its differential at $x_0$ is invertible. Then $\Theta\circ F\circ\Xi^{-1}(u,y)=(u,g(u,y))$ with $g(u,y)=E_\perp^{\mathsf T}\bigl(F(s(u,y),y)-\psi(s(u,0))\bigr)$, which is even in $y$ and vanishes for $y=0$. Taylor's formula in $y$, in which the terms of odd degree vanish, gives the expansion and the estimates.

The Jacobian determinant of $(u,y)\mapsto(u,g(u,y))$ is $\det\partial_yg(u,y)$. By the chain rule it equals $c_1(u,y)\,\mathcal J(s(u,y),y)$ with $c_1=\det d\Theta\cdot\det(\partial_s u)^{-1}$, which is continuous, nowhere zero and even in $y$, so $c_1(u,y)=c_1(u,0)+O(|y|^2)$. On the one hand $\det\partial_yg(u,y)=\det\bigl(\frac12dH_u(y)+\partial_yR\bigr)=\frac14\det dH_u(y)+O(|y|^4)$. On the other hand $s(u,y)-s(u,0)=O(|y|^2)$, so $\mathcal J(s(u,y),y)=J_{s(u,0)}(y)+O(|y|^4)$. Comparing the parts of degree two in $y$ gives $\det dH_u(y)=4c_1(u,0)J_{s(u,0)}(y)$. The last statement holds because $g(u,0)=0$.
\end{proof}

\begin{proposition}\label{H:P:elliptic}
Let $p\in\R V$ be elliptic and $x_0=\Log p$.

\noindent(a) There is a neighbourhood $W$ of $p$ in $V$ such that $C\cap W=\R V\cap W$, the Jacobian of $\Log|_V$ has constant sign $\epsilon_p$ on $W\setminus\R V$, and $\Log$ maps every neighbourhood of $p$ onto a neighbourhood of $x_0$. In particular $x_0\in\operatorname{int}\A(V)$ is a critical value in the interior of the amoeba.

\noindent(b) Shrinking $W$, every point of $\Log(W)\setminus\Log(\R V\cap W)$ close to $x_0$ has exactly two preimages in $W$, exchanged by $\sigma$, and the points of $\Log(\R V\cap W)$ have exactly one preimage in $W$. The map $\Log|_W$ is a double covering branched along $\R V\cap W$, and $\Log(\R V\cap W)$ is an embedded surface.

\noindent(c) If $V$ is a Harnack surface, then it is not simple. If moreover there is a neighbourhood $U$ of $x_0$ with $\Log(C)\cap U=\Log(\R V\cap W)\cap U$, then the class $w^{\epsilon_p}(V)$ is nonzero: the monodromy of the covering $V^{\epsilon_p}\to\Areg$ along a small loop around $\Log(\R V\cap W)$ is $\sigma$.
\end{proposition}

\begin{proof}
We use Lemma~\ref{H:L:reduced}. Since $J_0$ is definite, there are $\rho>0$ and $c_0>0$ with $|J_s(y)|\ge c_0|y|^2$ for $|s|\le\rho$, so $|\mathcal J(s,y)|\ge c_0|y|^2-O(|y|^4)>0$ for $0<|y|$ small. The set $\{|s|<\rho,\ 0<|y|<\rho\}$ is connected, which gives the first two statements of (a) for a small $W$. The quadratic maps $H_u$ have definite Jacobian forms $\det dH_u=c(u)J_{s(u,0)}$, so by Lemma~\ref{H:L:quad}(a) and continuity there is $m>0$ with $|H_u(y)|\ge m|y|^2$ for $|u|\le u_0$, after shrinking $u_0$, and the winding number of $H_u$ on circles around $0$ is $\pm2$, independent of $u$. Let $0<r<r_0$ with $Kr^4<\frac14mr^2$ and let $|u|<u_0$, $|w|<\frac14mr^2$. On the circle $|y|=r$ the homotopy $(1-\tau)\frac12H_u(y)+\tau g(u,y)-w$, $\tau\in[0,1]$, does not vanish, since its norm is at least $\frac12mr^2-Kr^4-|w|>0$. So the winding number of $g(u,\cdot)|_{\{|y|=r\}}$ around $w$ equals that of $\frac12H_u$ around $w$, which equals its winding number around $0$, namely $\pm2$, because the segment from $0$ to $w$ stays in the disc of radius $\frac14mr^2$, which $\frac12H_u$ does not meet on the circle. A continuous map from a closed disc whose boundary loop has nonzero winding number around $w$ takes the value $w$; hence $(u,w)$ is in the image of $\{|u|<u_0,\ |y|<r\}$, which proves (a).

For (b), the equation $g(u,y)=w$ has no solution with $|y|=r$, and for $w=0$ its only solution with $|y|<r$ is $y=0$, because $|g(u,y)|\ge\frac12m|y|^2-K|y|^4>0$ for $0<|y|<r$. For $w\neq0$ all the solutions have $y\neq0$, where the Jacobian $\det\partial_yg$ has constant sign; so the number of solutions equals the absolute value of the degree of $g(u,\cdot)$ on the disc over $w$, which is the winding number $\pm2$. The two solutions are $y$ and $-y$, since $g$ is even, that is, they are exchanged by $\sigma$. Over $\{w=0\}$ the only preimage is the real point. The image of the real points is $\{w=0\}$, an embedded surface, and $\Log|_W$ is a double covering of the complement of $\{w=0\}$ which extends to the branch locus as the model $y\mapsto\frac12H_u(y)$, up to the estimates above.

For (c), $p$ is critical and $x_0$ is interior, so $V$ is not simple. Under the additional hypothesis the loop $\gamma(\tau)=\Theta^{-1}(0,\eta e^{i\tau})$, $\tau\in[0,2\pi]$, lies in $\Areg$ for $\eta>0$ small, its two preimages in $W$ have the sign $\epsilon_p$, and since the fibre of the two sheeted covering $V^{\epsilon_p}\to\Areg$ has only two points, these are all the points of $V^{\epsilon_p}$ over $\gamma(\tau)$. For $\lambda\in[0,1]$ put $G_\lambda=(1-\lambda)\frac12H_0+\lambda g(0,\cdot)$. Each $G_\lambda$ satisfies the estimates used in (b), so for $\eta$ small the set $X=\{(\lambda,y):|y|<r,\ |G_\lambda(y)|=\eta\}$ is compact, and $(\lambda,y)\mapsto(\lambda,G_\lambda(y))$ is a proper local diffeomorphism from $X$ onto $[0,1]\times\{|w|=\eta\}$ whose fibres have exactly two points, that is, a two sheeted covering. The monodromy of a covering of $[0,1]\times S^1$ along $\{\lambda\}\times S^1$ does not depend on $\lambda$. For $\lambda=0$, by Lemma~\ref{H:L:quad}(a) the argument of $H_0(\omega(\theta))$ is strictly monotone with total variation $\pm4\pi$, so lifting the circle once moves $\theta$ by $\pi$, from $y$ to $-y$. Hence for $\lambda=1$ the lift of $\gamma$ starting at a preimage $z$ ends at $\sigma(z)$, and the covering $V^{\epsilon_p}\to\Areg$ is not trivial along $\gamma$.
\end{proof}

\begin{proposition}\label{H:P:hyperbolic}
Let $p\in\R V$ be hyperbolic. There is a neighbourhood $W$ of $p$ such that every critical point of $\Log|_V$ in $W\setminus\R V$ is a fold point, and $p$ is a limit of such fold points. More precisely, in the coordinates of Lemma~\ref{H:L:reduced} the critical points with $0<|y|<r_0$ lie close to the cone $\{y:\det dH_u(y)=0\}$, and for every small $r>0$ there are critical points with $|y|=r$.
\end{proposition}

\begin{proof}
Shrinking $u_0$, the forms $\det dH_u=c(u)J_{s(u,0)}$ are indefinite and nondegenerate for $|u|\le u_0$, since this is an open condition. For $0<r\le r_0$ put $\hat g_r(u,\hat y)=r^{-2}g(u,r\hat y)=\frac12H_u(\hat y)+r^{-2}R(u,r\hat y)$ on $\mathcal K_0=\{|u|\le u_0,\ \frac12\le|\hat y|\le2\}$. By the estimates of Lemma~\ref{H:L:reduced}, $\hat g_r$ converges to $\frac12H_u$ as $r\to0$ in the $C^2$ topology in $\hat y$, uniformly in $u$. Let $j_r(u,\hat y)=\det\partial_{\hat y}\hat g_r(u,\hat y)=r^{-2}\det\partial_yg(u,r\hat y)$; it converges in $C^1$ to $j_0=\frac14\det dH_u$. A point $(u,y)$ with $y=r\hat y$ is critical for $(u,y)\mapsto(u,g(u,y))$ if and only if $j_r(u,\hat y)=0$; the kernel of the differential is $\{0\}\times\ker\partial_yg(u,y)=\{0\}\times\ker\partial_{\hat y}\hat g_r(u,\hat y)$, and the derivative of the Jacobian $\det\partial_yg$ along a kernel vector $v$ is $r\,\partial_{\hat y}j_r(u,\hat y)(v)$. A critical point of corank one is a fold if and only if this derivative is nonzero \cite{Wh}, \cite{GG}, and this is the criterion of Lemma~\ref{H:L:crit}.

Suppose that there are $r_n\to0$ and critical points $(u_n,r_n\hat y_n)$, $(u_n,\hat y_n)\in\mathcal K_0$, which are not folds; then either $\partial_{\hat y}\hat g_{r_n}(u_n,\hat y_n)=0$, or there is a unit vector $v_n$ in its kernel with $\partial_{\hat y}j_{r_n}(u_n,\hat y_n)(v_n)=0$. Passing to a subsequence, $(u_n,\hat y_n,v_n)\to(u,\hat y,v)$ with $j_0(u,\hat y)=0$, and either $dH_u(\hat y)=0$ or $v$ is a unit vector in the kernel of $dH_u(\hat y)$ with $\partial_{\hat y}j_0(u,\hat y)(v)=0$. Both contradict Lemma~\ref{H:L:quad}(b). Hence there is $r_1>0$ such that every critical point with $0<|y|<r_1$ and $|u|\le u_0$ is a fold, since every such $y$ can be written as $r\hat y$ with $r=|y|$ and $|\hat y|=1$. Finally, for each $u$ the function $j_0(u,\cdot)$ changes sign on the unit circle with nonzero derivative at its zeros, so by the $C^1$ convergence $j_r(u,\cdot)$ vanishes on the unit circle for $r$ small, which gives critical points with $|y|=r$.
\end{proof}

\subsection{Folds off the real part}\label{H:S:folds}

For $x\in\R^4$ let $\sigma_x(z)=(e^{2x_j}/\bar z_j)_j$, the antiholomorphic involution of $(\C^*)^4$ whose fixed point set is $\Log^{-1}(x)$. The fibre of $\Log|_V$ over $x$ is the fixed point set of $\sigma_x$ on $V\cap\sigma_x(V)$, and by Lemma~\ref{H:L:beta}, for $x$ outside a closed null set the intersection $V\cap\sigma_x(V)$ is transverse and has exactly $\beta(V)$ points.

\begin{lemma}\label{H:L:Gx}
Let $p\in V$, $x_0=\Log p$, and let $t\mapsto z(t)$ be a holomorphic chart of $V$ near $p$ with $z(t_0)=p$. Let $\varphi(t)=\log z(t)$, a branch of the logarithm in each coordinate, $\bar\varphi(v)=\overline{\varphi(\bar v)}$, and $G_x(u,v)=\varphi(u)+\bar\varphi(v)-2x$, a holomorphic map from a neighbourhood of $(t_0,\bar t_0)$ in $\C^2\times\C^2$ to $\C^4$, depending on the parameter $x\in\R^4$.

\noindent(a) For $x$ near $x_0$, the map $(u,v)\mapsto z(u)$ is a bijection from the zeros of $G_x$ near $(t_0,\bar t_0)$ onto the points of $V\cap\sigma_x(V)$ near $p$, under which the zeros with $v=\bar u$ correspond to the points of the fibre of $\Log|_V$ over $x$, and nondegenerate zeros correspond to transverse intersection points.

\noindent(b) The zero $(t_0,\bar t_0)$ of $G_{x_0}$ is nondegenerate if and only if $p\notin C$.

\noindent(c) Let $p\in C\setminus C_2$, let $\alpha_0\in\C^2$ with $e=d\varphi(t_0)\alpha_0$ spanning $\ell_p=T_p\cap\R^4$, and let $n\in\R^4\setminus0$ be orthogonal, for the bilinear pairing, to $T_p+\overline{T_p}$. Then $(t_0,\bar t_0)$ is an isolated zero of $G_{x_0}$ of multiplicity exactly two if and only if $\langle n,\operatorname{Re}D^2\varphi(t_0)(\alpha_0,\alpha_0)\rangle\neq0$, and this holds if and only if $p$ is a fold point of $\Log|_V$.

\noindent(d) If $p$ is a fold point, then for every $x$ close to $x_0$ the map $G_x$ has exactly two zeros near $(t_0,\bar t_0)$, counted with multiplicity.
\end{lemma}

\begin{proof}
(a) A point $q$ of $V$ near $p$ is $z(u)$ for a unique $u$ near $t_0$. Since $\sigma_{x_0}(p)=p$, for $x$ near $x_0$ the point $\sigma_x(q)$ is near $p$, and $q\in\sigma_x(V)$ if and only if $\sigma_x(q)\in V$, that is $\sigma_x(q)=z(v')$ for a unique $v'$ near $t_0$. Taking logarithms, $\log\sigma_x(q)=2x-\overline{\log q}$, so the condition is $\varphi(v')=2x-\overline{\varphi(u)}$, which for $v=\bar v'$ reads $G_x(u,v)=0$. The point $q$ is fixed by $\sigma_x$ if and only if $v'=u$. The two surfaces $V$ and $\sigma_x(V)$ are parametrized in logarithmic coordinates near $\log q$ by $\varphi$ and by $v\mapsto2x-\bar\varphi(v)$, so their intersection is transverse at $q$ if and only if the differential of the difference $G_x$ is invertible.

(b) The differential of $G_{x_0}$ at $(t_0,\bar t_0)$ is $(B,\bar B)$ with $B=d\varphi(t_0)$, whose columns span $T_p$; its determinant vanishes if and only if $\delta(p)=0$, that is, $p\in C$, by Lemma~\ref{H:L:crit}.

(c) The kernel of $(B,\bar B)$ consists of the $(\alpha,\beta)$ with $B\alpha=-\bar B\beta\in T_p\cap\overline{T_p}=\C e$, because $T_p\cap\overline{T_p}$ is the complexification of $\ell_p$. Since $\bar B\bar\alpha_0=\bar e=e$, it is spanned by $k=(\alpha_0,-\bar\alpha_0)$. The image is $T_p+\overline{T_p}$, a complex hyperplane defined over $\R$, so it is the annihilator of a real vector $n$. By the Lyapunov--Schmidt reduction, the zeros of $G_{x_0}$ near $(t_0,\bar t_0)$ correspond to the zeros of the holomorphic function of one variable $\gamma(\tau)=n^{\mathsf T}G_{x_0}((t_0,\bar t_0)+\tau k+h(\tau))$, where $h(\tau)=O(\tau^2)$ takes values in a complement of $\C k$ and solves the other three equations, and the multiplicity of the zero equals the order of $\gamma$ at $0$ \cite{AGV}. Since $n^{\mathsf T}$ kills the image of the differential, $\gamma(\tau)=\frac12n^{\mathsf T}D^2G_{x_0}(k,k)\tau^2+O(\tau^3)$, and
$$D^2G_{x_0}(k,k)=D^2\varphi(t_0)(\alpha_0,\alpha_0)+D^2\bar\varphi(\bar t_0)(\bar\alpha_0,\bar\alpha_0)=2\operatorname{Re}D^2\varphi(t_0)(\alpha_0,\alpha_0),$$
because the two terms are complex conjugate. So, with $\varrho_0=\operatorname{Re}D^2\varphi(t_0)(\alpha_0,\alpha_0)$, the zero is isolated of multiplicity two if and only if $\langle n,\varrho_0\rangle\neq0$. On the other hand $\Log\circ z=\operatorname{Re}\varphi$, the kernel of its differential at $t_0$ is spanned by $i\alpha_0$, since $\operatorname{Re}(B\,i\alpha_0)=\operatorname{Re}(ie)=0$, and its image $\operatorname{Re}(T_p)$ is annihilated by $n$, since $\langle n,\operatorname{Re}B\alpha\rangle=\operatorname{Re}\langle n,B\alpha\rangle=0$. For a map germ of corank one with kernel spanned by $\kappa$ and cokernel detected by $n$, the fold condition is $\langle n,D^2f(\kappa,\kappa)\rangle\neq0$ \cite{GG}; here $D^2(\operatorname{Re}\varphi)(i\alpha_0,i\alpha_0)=-\operatorname{Re}D^2\varphi(t_0)(\alpha_0,\alpha_0)$, which gives the equivalence with the fold condition.

(d) The multiplicity of an isolated zero of a holomorphic map is its local topological degree, which is invariant under small perturbations without zeros on the boundary of a small ball around it \cite{AGV}.
\end{proof}

\begin{proposition}\label{H:P:foldsoff}
Let $V\subset(\C^*)^4$ be a smooth irreducible surface with $\overline V=V$ and $\beta(V)\le7$, and let $p\in C\setminus\R V$ be a fold point of $\Log|_V$. Then $\Log(p)\in\partial\A(V)$.
\end{proposition}

\begin{proof}
Let $x_0=\Log p$ and suppose that $x_0\in\operatorname{int}\A(V)$. The point $\sigma(p)\neq p$ is also a fold point, since $\sigma$ is a diffeomorphism of $V$ with $\Log\circ\sigma=\Log$, and the two folds have the same image germ $H$ and open to the same side of it. Choose disjoint small neighbourhoods $W$ of $p$ and $\sigma(W)$ of $\sigma(p)$ on which the fold normal form holds; then $\Log$ maps $W$ and $\sigma(W)$ into the closed side of $H$ to which the folds open, and the other side, which we call the empty side, contains no image of $W\cup\sigma(W)$. Since $x_0$ is interior, the points of the empty side near $x_0$ belong to $\A(V)$; among them, those which are regular values, which avoid the null set of Lemma~\ref{H:L:beta} over which $V\cap\sigma_y(V)$ is not transverse with $\beta(V)$ points, and which are close enough to $x_0$ for Lemma~\ref{H:L:Gx}(d) to apply at $p$ and at $\sigma(p)$, form a nonempty set. Let $y$ be such a point. Then $N(y)\geq1$ and $N(y)\equiv0\bmod4$ by Theorem~\ref{n0:T:mod4}, so $y$ has at least four preimages, none of them in $W\cup\sigma(W)$. By Lemma~\ref{H:L:Gx}(a) and~(d), the intersection $V\cap\sigma_y(V)$ has two points in $W$, counted with multiplicity, hence two distinct points because the intersection is transverse, and they are not fixed by $\sigma_y$ because $W$ contains no preimage of $y$; similarly it has two points in $\sigma(W)$. Together with the at least four preimages of $y$, which are points of $V\cap\sigma_y(V)$ outside $W\cup\sigma(W)$, we get at least eight points in $V\cap\sigma_y(V)$, which contradicts $\beta(V)\le7$.
\end{proof}

By Proposition~\ref{H:P:hyperbolic} a hyperbolic real point is a limit of non real fold points; so, when $\beta(V)\le7$, Proposition~\ref{H:P:foldsoff} and the closedness of $\partial\A(V)$ show that every hyperbolic real point of a smooth irreducible surface with $\overline V=V$ is mapped into $\partial\A(V)$.

\subsection{Folds without a bound on $\beta$}\label{H:S:foldsG}

Proposition~\ref{H:P:foldsoff} uses only the number $\beta(V)$. For Harnack surfaces the four-to-one property gives much more information on a hypothetical interior fold value, which leads to a version without any bound on $\beta(V)$.

\begin{proposition}\label{H:P:interiorfold}
Let $V$ be a Harnack surface satisfying (H), and let $p\in C\setminus\R V$ be a fold point with $\Log p\in\operatorname{int}\A(V)$. Then there are fold points $p_1$ arbitrarily close to $p$ and $q_1\notin\{p_1,\sigma p_1\}$ such that $x_1=\Log p_1=\Log q_1$ lies in $\operatorname{int}\A(V)$, the fibre over $x_1$ is exactly $\{p_1,\sigma p_1,q_1,\sigma q_1\}$, the four points are non real fold points with the same image germ $H$ at $x_1$, the folds at $p_1$ and $\sigma p_1$ open to one side of $H$ and those at $q_1$ and $\sigma q_1$ to the other side. Moreover, for $y$ close to $x_1$ outside a null set, $V\cap\sigma_y(V)$ has at least eight points close to this fibre; in particular $\beta(V)\ge8$.
\end{proposition}

\begin{proof}
The fold points form an open subset of $C_{\mathrm{reg}}$, on which $\Log$ is an immersion, so the images of the fold points close to $p$ form an embedded real analytic hypersurface $H$ through $x_0=\Log p$, and $H\cap\operatorname{int}\A(V)$ is a nonempty open subset of $H$, of positive $\Hm^3$-measure. Let $\mathcal B_0$ be the set of Lemma~\ref{H:L:boundarygeneric}; choose $x_1\in(H\cap\operatorname{int}\A(V))\setminus\mathcal B_0$ and let $p_1$ be the fold point close to $p$ with $\Log p_1=x_1$. The fibre over $x_1$ is finite, its critical points are fold points with image germ $H$, and it may contain regular points. Let $F_+$ and $F_-$ be the sets of fold points of the fibre whose folds open to the side $O_+$ of $H$ of the fold at $p_1$, respectively to the other side $O_-$, and $R$ the set of regular points of the fibre. By properness, near $x_1$ the regular values on $O_\pm$ have $2|F_\pm|+|R|$ preimages, and since $x_1$ is interior these regular values lie in $\Omega$, where $N=4$. The point $\sigma p_1$ is a fold point with the same image germ opening to the same side, since $\sigma$ is a diffeomorphism of $V$ with $\Log\circ\sigma=\Log$, and $\sigma p_1\neq p_1$; so $|F_+|\ge2$, hence $|F_+|=2$, $R=\emptyset$ and $|F_-|=2$. The set $F_-$ is $\sigma$-invariant and contains no real point, since $x_1\notin\Log(C_2)\supset\Log(\R V)$, so $F_-=\{q_1,\sigma q_1\}$ with $q_1\neq\sigma q_1$. For the last statement, by Lemma~\ref{H:L:Gx}(a) and~(d) applied at the four fold points, for $y$ close to $x_1$ the intersection $V\cap\sigma_y(V)$ has two points close to each of them, counted with multiplicity, and for $y$ outside the null set of Lemma~\ref{H:L:beta} the intersection is transverse, so these are eight distinct points, and $\beta(V)\ge8$.
\end{proof}

So an interior fold value of a Harnack surface forces a coincidence of fold images: the folds of two distinct $\sigma$-orbits of fold points have the same image on an open piece of a hypersurface, with opposite opening directions. We say that $V$ satisfies condition (G) if there are no non real fold points $p,q$ with $q\notin\{p,\sigma p\}$, $\Log p=\Log q$, whose fold image germs at $\Log p$ coincide.

\begin{theorem}\label{H:T:foldsG}
Let $V$ be a Harnack surface satisfying (H). If $V$ satisfies (G) or $\beta(V)\le7$, then every non real fold point is mapped into $\partial\A(V)$, and every hyperbolic real point is mapped into $\partial\A(V)$.
\end{theorem}

\begin{proof}
If a non real fold point $p$ had $\Log p\in\operatorname{int}\A(V)$, Proposition~\ref{H:P:interiorfold} would give fold points $p_1,q_1$ violating (G), and $\beta(V)\ge8$. A hyperbolic real point is a limit of non real fold points by Proposition~\ref{H:P:hyperbolic}, and $\partial\A(V)$ is closed.
\end{proof}

\subsection{Separating and non separating critical points}\label{H:S:separating}

We now ask which critical points of a Harnack surface can be mapped into the interior of the amoeba.

\begin{definition}\label{H:D:separating}
A critical point $p$ of $\Log|_V$ is separating if the Jacobian of $\Log|_V$ takes both signs in every neighbourhood of $p$, and non separating otherwise.
\end{definition}

\begin{lemma}\label{H:L:sep}
(a) Every point of $C_{\mathrm{reg}}$ is separating, and a limit of separating points is separating; so $\overline{C_{\mathrm{reg}}}$ consists of separating points.

\noindent(b) If $V$ satisfies (H2), the set of separating points is $\overline{C_{\mathrm{reg}}}$, and every non separating point lies in $C_{\mathrm{sing}}\cup C_2$.

\noindent(c) Elliptic real points are non separating, and hyperbolic real points are separating. A non separating real point $p$ has a semidefinite form $J_p$.
\end{lemma}

\begin{proof}
(a) At $p\in C_{\mathrm{reg}}$ the function $\delta$, which has the sign of the Jacobian up to a constant sign, vanishes to first order, so it takes both signs near $p$. If $p$ is a limit of separating points, every neighbourhood of $p$ contains a separating point and hence points of both signs.

(b) Let $p\notin\overline{C_{\mathrm{reg}}}$ and let $B$ be a small open ball around $p$, in a chart, disjoint from $\overline{C_{\mathrm{reg}}}$. Then $C\cap B\subset C_{\mathrm{sing}}\cup C_2$ is a closed semianalytic subset of $B$ of dimension at most $2$, hence of topological dimension at most $2$, and its complement in the ball $B$ is connected \cite[Chapters~IV and~VII]{HW}. The Jacobian does not vanish on $B\setminus C$, so it has a constant sign there, and $p$ is non separating.

(c) If $p$ is elliptic, Proposition~\ref{H:P:elliptic}(a) shows that the Jacobian has constant sign on $W\setminus\R V$. If $p$ is hyperbolic, Proposition~\ref{H:P:hyperbolic} shows that $p$ is a limit of fold points, which lie in $C_{\mathrm{reg}}$, so $p$ is separating by (a). A binary quadratic form which is indefinite is nondegenerate, so a real point whose form $J_p$ is not semidefinite is hyperbolic.
\end{proof}

\begin{theorem}\label{H:T:nonsep}
Let $V\subset(\C^*)^4$ be any smooth irreducible surface with $\Vol(\A(V))>0$, and let $p$ be a non separating critical point which is isolated in its fibre. Then $\Log p\in\operatorname{int}\A(V)$, and there is an integer $k\ge1$ such that every regular value close to $\Log p$ has exactly $k$ preimages close to $p$, all of the same sign; the local degree of $\Log|_V$ at $p$ is $\pm k$.
\end{theorem}

\begin{proof}
Let $x_0=\Log p$, and choose a closed ball $\bar B$ around $p$, in a chart, on whose interior $B$ the Jacobian does not take both signs, say it is nonnegative, and with $\bar B\cap\Log^{-1}(x_0)=\{p\}$. The compact set $\Log(\partial B)$ does not contain $x_0$, so there is a ball $U$ around $x_0$ disjoint from it, and the Brouwer degree $\deg(\Log|_B,B,x)$ is defined and constant, equal to some integer $k$, for $x\in U$. For a regular value $x\in U$ all the preimages in $B$ are regular points, where the Jacobian is positive, so $k$ is their number. The Jacobian is a real analytic function on the connected manifold $V$ which is not identically zero, so regular points are dense in $B$; the image of a regular point of $B$ close to $p$ which is not over $\Log(C)$, a closed null set, is a regular value in $U$ with a preimage in $B$. So $k\ge1$, and as the degree is not zero, every $x\in U$ has a preimage in $B$; hence $U\subset\A(V)$.
\end{proof}

\begin{theorem}\label{H:T:criterion}
Let $V$ be a smooth real surface with $\Vol(\A(V))>0$ satisfying (H2) and the following three conditions: the set $\Sigma$ of non fold points of $C_{\mathrm{reg}}$ is nowhere dense in $C_{\mathrm{reg}}$; every non separating critical point is isolated in its fibre, which holds under (F); and either $\beta(V)\le7$, or $V$ is a Harnack surface satisfying (G). Then
$$\Log^{-1}(\partial\A(V))=\overline{C_{\mathrm{reg}}},$$
the set of separating critical points, and $\Log(C)\cap\operatorname{int}\A(V)$ is the image of the set of non separating critical points, which is contained in $C_{\mathrm{sing}}\cup C_2$. In particular a Harnack surface satisfying these conditions is simple if and only if all its critical points are separating, that is, if and only if $C_{\mathrm{reg}}$ is dense in $C$.
\end{theorem}

\begin{proof}
The set $C_{\mathrm{reg}}$ does not meet $\R V\subset C_2$, so its fold points are non real; by Proposition~\ref{H:P:foldsoff} or Theorem~\ref{H:T:foldsG} they are mapped into $\partial\A(V)$. They are dense in $C_{\mathrm{reg}}$, and $\partial\A(V)$ is closed, so $\Log(\overline{C_{\mathrm{reg}}})\subset\partial\A(V)$. By Lemma~\ref{H:L:sep}(b), $\overline{C_{\mathrm{reg}}}$ is the set of separating points, and the non separating points lie in $C_{\mathrm{sing}}\cup C_2$; by Theorem~\ref{H:T:nonsep} they are mapped into $\operatorname{int}\A(V)$. Every point over a boundary point is critical, hence separating. This gives both statements, and the last one follows from Definition~\ref{H:D:simple}.
\end{proof}

\begin{corollary}\label{H:C:criterion}
Let $V$ be a Harnack surface satisfying the hypotheses of Theorem~\ref{H:T:criterion}, and let $p$ be a non separating critical point, of local degree $\pm k$ as in Theorem~\ref{H:T:nonsep}.

\noindent(a) If $p$ is real, then $k=2$ and $J_p$ is semidefinite; elliptic points are of this kind. If $p$ is not real, then $k=1$.

\noindent(b) Suppose that $\beta(V)\le7$ and that every point of the fibre over $\Log p$ is an isolated point of $V\cap\sigma_{\Log p}(V)$. Then $p$ is real.

\noindent Consequently, under the hypotheses of (b) at every interior critical value, every critical value of $V$ in the interior of the amoeba is the image of a real point of local degree two at which $J_p$ is semidefinite, the hyperbolic points are mapped to the boundary, and $V$ is simple if and only if none of its real points is non separating; in particular a Harnack surface with an elliptic point is never simple.
\end{corollary}

\begin{proof}
(a) Let $x_0=\Log p$ and let $\epsilon$ be the sign of the Jacobian near $p$. If $p$ is real, choose the ball $B$ of the proof of Theorem~\ref{H:T:nonsep} invariant under $\sigma$, which is possible because $\sigma$ is an isometry for the metric $\sum_j|dz_j|^2/|z_j|^2$ fixing $p$. The preimages in $B$ of a regular value close to $x_0$ are regular, hence not real, and $\sigma$ permutes them without fixed points, so $k$ is even; they have the sign $\epsilon$, and a regular fibre has exactly two points of each sign, so $k\le2$, hence $k=2$; $J_p$ is semidefinite by Lemma~\ref{H:L:sep}(c). If $p$ is not real, $\sigma p$ is a non separating point with the same image, the same local count $k$ and the same sign, and disjoint small neighbourhoods of $p$ and $\sigma p$ contain $2k$ preimages of sign $\epsilon$ of a regular value close to $x_0$; so $2k\le2$ and $k=1$.

(b) Suppose that $p$ is not real, so $k=1$. Let $\mu_p$ be the multiplicity of $(t_0,\bar t_0)$ as an isolated zero of $G_{x_0}$, in the notation of Lemma~\ref{H:L:Gx}. Since $p$ is critical, the zero is degenerate, so $\mu_p\ge2$. For $y$ close to $x_0$ the zeros of $G_y$ close to $(t_0,\bar t_0)$ have total multiplicity $\mu_p$ \cite{AGV}. They correspond to the points of $V\cap\sigma_y(V)$ close to $p$; the fixed points of $\sigma_y$ among them are the preimages of $y$ close to $p$, of which there is exactly one when $y$ is a regular value, and the others are exchanged in pairs by $\sigma_y$, because $\sigma_y$ maps points close to $p$ to points close to $\sigma_{x_0}(p)=p$. So, for $y$ outside the null set of Lemma~\ref{H:L:beta} and regular, $\mu_p-1$ is even, and $\mu_p\ge3$. The same holds at $\sigma p$. The two remaining preimages of $y$, of sign $-\epsilon$, lie close to other points of the fibre over $x_0$, which contribute at least two further points of $V\cap\sigma_y(V)$. Altogether $V\cap\sigma_y(V)$ has at least $3+3+2=8$ points, which contradicts $\beta(V)\le7$. The final statements follow from (a), (b), Theorem~\ref{H:T:criterion} and Lemma~\ref{H:L:sep}(c).
\end{proof}

Corollary~\ref{H:C:criterion} proves the second half of Conjecture~\ref{FT:C:interior} for the Harnack surfaces which satisfy its hypotheses, and it gives the precise sense in which interior critical values come from points of the type of the points inside the conic of a real plane: real points at which the amoeba map is a double branched covering, with a semidefinite quadratic Jacobian. Real planes satisfy all the hypotheses (Section~\ref{H:S:planes}). Without the bound $\beta(V)\le7$, two kinds of non separating points remain possible in principle: real points of local degree two with degenerate $J_p$, and non real points of local degree one, at which $\Log|_V$ is critical and yet locally one to one over the regular values. We do not know examples of either kind. Theorem~\ref{H:T:pentagram} shows that the pentagram products have neither, although $\beta(V)=24$ for them.

\subsection{Real planes: the critical locus and the critical values}\label{H:S:planes}

The five lines $x=0$, $y=0$, $z=0$, $x+y+z=0$ and $ax+by+z=0$ of $\PP^2$ are in general position if and only if no three are concurrent, that is, $ab(1-a)(1-b)(a-b)\neq0$, as one checks on the ten triples. A plane which is real up to translation is defined by five real lines, and a real projective transformation and a real translation bring it to $L=\Pi_{a,b}=\{z_3=1+z_1+z_2,\ z_4=a+bz_1+z_2\}$, with $z_1=y/x$, $z_2=z/x$, $z_3=(x+y+z)/x$, $z_4=(ax+by+z)/x$, and
$$a,b\in\R,\qquad\kappa_{a,b}=ab(1-a)(1-b)(a-b)\neq0 .$$
In this section and the next, $D_e$ denotes the elliptic disc defined below, not the domain $D=H\times H$ of Section~\ref{S:converse}. We use the affine coordinates $t=(t_1,t_2)=(y/x,z/x)\in\C^2$, the rows $a_1=(1,0)$, $a_2=(0,1)$, $a_3=(1,1)$, $a_4=(b,1)$ of the $4\times2$ matrix $A$, the vector $c=(0,0,1,a)$, and the affine functions $\ell_j(t)=a_j\cdot t+c_j$, so that $L=\{\ell(t):\ell_j(t)\neq0\text{ for all }j\}$, identified with this open subset of $\C^2$; the real structure is $\sigma(t)=\bar t$. We write $t=s+iy$ with $s,y\in\R^2$, $\eta=Ay$, $R_j=\{s\in\R^2:\ell_j(s)=0\}$ for $j=1,\dots,4$, $R_0$ for the line at infinity of $\RP^2\supset\R^2$, so that $\R L=\R^2\setminus(R_1\cup\dots\cup R_4)$, $\omega^\perp=(-\omega_2,\omega_1)$ and $\epsilon_e=\operatorname{sign}\kappa_{a,b}$.

\begin{proposition}\label{H:P:Phi}
For $t=s+iy\in L$ and the frame $B=\operatorname{diag}(\ell(t))^{-1}A$ of the logarithmic tangent space $T_t$,
$$\prod_{j=1}^4|\ell_j(t)|^2\,\delta(t)=4\,\Phi_s(y),\qquad\Phi_s(y)=\det\bigl(\operatorname{diag}(\ell(s))A,\ \operatorname{diag}(\eta)A\bigr),$$
and $\Phi_s(y)=b(a-1)s_2\,y_1^2+h(s)\,y_1y_2+(b-a)s_1\,y_2^2$ with $h(s)=a(1-b)+b(1-a)s_1+(a-b)s_2$. The Jacobian of $\Log|_L$ with respect to the complex orientation and the Lebesgue measure of the coordinate $t$ is $-\Phi_s(y)/\prod_j|\ell_j(t)|^2$. In particular $C=\{t\in L:\Phi_s(y)=0\}$.
\end{proposition}

\begin{proof}
Since $d\log z=\operatorname{diag}(z)^{-1}dz$ and $dz=A\,dt$ on $L$, the columns of $B$ span $T_t$. Write $X=\operatorname{diag}(\ell(s))A$ and $Y=\operatorname{diag}(\eta)A$, so that $\operatorname{diag}(\ell(t))A=X+iY$ and $(B,\bar B)=\operatorname{diag}(|\ell_j(t)|^{-2})_j\,(X-iY,X+iY)$. Adding the first two columns to the last two and then subtracting half of the last two from the first two transforms $(X-iY,X+iY)$ into $(-iY,2X)$, whose determinant is $(-i)^2\,2^2\det(Y,X)=-4\det(X,Y)$, the exchange of the two blocks of two columns being an even permutation. Hence $\det(B,\bar B)=-4\prod_j|\ell_j(t)|^{-2}\Phi_s(y)$, and $\delta=-\det(B,\bar B)$ for $k=2$ gives the first formula.

The determinant $\Phi_s(y)$ is quadratic in $y$, and it is affine in $s$. Indeed its part of degree two in $s$ is $\det(\operatorname{diag}(As)A,\operatorname{diag}(Ay)A)$, which is the function $\Phi$ of the plane $\{At\}$ through the origin; the logarithmic tangent space of that plane at $At$ contains the real vector $\operatorname{diag}(At)^{-1}At=(1,1,1,1)$, so its function $\delta$ vanishes identically, and so does its $\Phi$ by the identity just proved. To compute $\Phi$ we expand along the first two columns by Laplace's rule. With $d_{jk}=\det(a_j,a_k)$, that is $d_{12}=d_{13}=d_{14}=1$, $d_{23}=-1$, $d_{24}=-b$ and $d_{34}=1-b$, we get
$$\Phi_s(y)=(1-b)s_1s_2\eta_3\eta_4+bs_1\ell_3\eta_2\eta_4-s_1\ell_4\eta_2\eta_3-s_2\ell_3\eta_1\eta_4+bs_2\ell_4\eta_1\eta_3+(1-b)\ell_3\ell_4\eta_1\eta_2,$$
with $\ell_j=\ell_j(s)$ and $\eta=(y_1,y_2,y_1+y_2,by_1+y_2)$. The products of the $\eta_j$ are $\eta_3\eta_4=by_1^2+(1+b)y_1y_2+y_2^2$, $\eta_2\eta_4=by_1y_2+y_2^2$, $\eta_2\eta_3=y_1y_2+y_2^2$, $\eta_1\eta_4=by_1^2+y_1y_2$, $\eta_1\eta_3=y_1^2+y_1y_2$ and $\eta_1\eta_2=y_1y_2$, and $\ell_3=1+s_1+s_2$, $\ell_4=a+bs_1+s_2$. The coefficient of $y_1^2$ is $b(1-b)s_1s_2-bs_2\ell_3+bs_2\ell_4=bs_2\bigl((1-b)s_1-\ell_3+\ell_4\bigr)=b(a-1)s_2$, and that of $y_2^2$ is $(1-b)s_1s_2+bs_1\ell_3-s_1\ell_4=s_1\bigl((1-b)s_2+b\ell_3-\ell_4\bigr)=(b-a)s_1$. The coefficient of $y_1y_2$ is $(1-b^2)s_1s_2+b^2s_1\ell_3-s_1\ell_4-s_2\ell_3+bs_2\ell_4+(1-b)\ell_3\ell_4$. Its part of degree two in $s$ vanishes: the coefficients of $s_1^2$, $s_2^2$ and $s_1s_2$ are $b^2-b+b(1-b)=0$, $-1+b+(1-b)=0$ and $(1-b^2)+b^2-1-1+b^2+(1-b^2)=0$. Its part of degree one is $\bigl(b^2-a+(1-b)(a+b)\bigr)s_1+\bigl(-1+ab+(1-b)(a+1)\bigr)s_2=b(1-a)s_1+(a-b)s_2$, and its constant term is $(1-b)a$. The sum of these three terms is $h(s)$, which gives the stated formula.

For the Jacobian, $\Log\circ\ell=\operatorname{Re}\log\ell$ has differential $\operatorname{Re}(B\,dt)$, whose matrix in the real coordinates $(s_1,s_2,y_1,y_2)$ is $(\operatorname{Re}B,-\operatorname{Im}B)$, with determinant $\det(\operatorname{Re}B,\operatorname{Im}B)$. The same column operations as above give $\det(B,\bar B)=-4\det(\operatorname{Re}B,\operatorname{Im}B)$, so this determinant is $\frac14\delta=\Phi_s(y)/\prod_j|\ell_j(t)|^2$. The complex orientation is that of the coordinates $(s_1,y_1,s_2,y_2)$, which differ from $(s_1,s_2,y_1,y_2)$ by a transposition, hence the sign.
\end{proof}

We write $\Phi_s(\omega)=q_0(\omega)+s_1q_1(\omega)+s_2q_2(\omega)$ with
$$q_0(\omega)=a(1-b)\omega_1\omega_2,\quad q_1(\omega)=\omega_2\bigl(b(1-a)\omega_1+(b-a)\omega_2\bigr),\quad q_2(\omega)=\omega_1\bigl(b(a-1)\omega_1+(a-b)\omega_2\bigr),$$
and $M(s)$ for the symmetric matrix of the quadratic form $\Phi_s$, with diagonal entries $b(a-1)s_2$, $(b-a)s_1$ and off diagonal entry $\frac12h(s)$. We put $y^*=(a-b,\ b(1-a))$ and, for $\omega\in\R^2\setminus0$, $\lambda_\omega=\{s\in\R^2:\Phi_s(\omega)=0\}$.

\begin{lemma}\label{H:L:tangentlines}
(a) $(q_1(\omega),q_2(\omega))=0$ if and only if $\omega\in\R y^*$, and $\Phi_s(y^*)=\kappa_{a,b}$ for every $s$. For $\omega\notin\R y^*$ the set $\lambda_\omega$ is an affine line, and $\lambda_{\mu\omega}=\lambda_\omega$ for $\mu\neq0$.

\noindent(b) For $j=1,\dots,4$, $\Phi_s(a_j^\perp)$ is a nonzero multiple of $\ell_j(s)$, so $\lambda_{a_j^\perp}=R_j$: precisely $\Phi_s(a_1^\perp)=(b-a)\ell_1(s)$, $\Phi_s(a_2^\perp)=b(a-1)\ell_2(s)$, $\Phi_s(a_3^\perp)=a(b-1)\ell_3(s)$ and $\Phi_s(a_4^\perp)=b(b-1)\ell_4(s)$.

\noindent(c) The five directions $\R y^*$, $\R a_1^\perp,\dots,\R a_4^\perp$ are pairwise distinct.

\noindent(d) $M(s)\neq0$ for every $s$. The null directions of $\Phi_s$ are the directions $\R\omega$ with $s\in\lambda_\omega$. Hence, with $\mathfrak d(s)=4\det M(s)$, the form $\Phi_s$ is definite if and only if $\mathfrak d(s)>0$, if and only if no line $\lambda_\omega$ passes through $s$; it has exactly one null direction if and only if $\mathfrak d(s)=0$, and exactly two if and only if $\mathfrak d(s)<0$. On the set $D_e=\{\mathfrak d>0\}$ the sign of $\Phi_s$ is $\epsilon_e$.
\end{lemma}

\begin{proof}
(a) If $\omega_1=0$, then $q_1=(b-a)\omega_2^2$ vanishes only for $\omega=0$; if $\omega_2=0$, then $q_2=b(a-1)\omega_1^2$ vanishes only for $\omega=0$; if $\omega_1\omega_2\neq0$, both vanish if and only if $b(1-a)\omega_1+(b-a)\omega_2=0$, since the second factor of $q_2$ is the negative of the first factor of $q_1$, that is, if and only if $\omega\in\R y^*$. Then $\Phi_s(y^*)=q_0(y^*)=a(1-b)(a-b)b(1-a)=\kappa_{a,b}$. The rest is clear since $\Phi_s(\omega)$ is affine in $s$ and quadratic in $\omega$.

(b) Substitute $\omega=(0,1)$, $(-1,0)$, $(-1,1)$ and $(-1,b)$ in the formula of Proposition~\ref{H:P:Phi}: for instance $\Phi_s(-1,b)=b(a-1)s_2-bh(s)+(b-a)b^2s_1=-ab(1-b)+b^2(b-1)s_1+b(b-1)s_2=b(b-1)(a+bs_1+s_2)$, and the other three are similar.

(c) The directions $a_j^\perp$ are distinct since the $a_j$ are pairwise independent. The direction $y^*$ equals $a_1^\perp$, $a_2^\perp$, $a_3^\perp$ or $a_4^\perp$ exactly when $a=b$, $b(1-a)=0$, $a(1-b)=0$ or $b^2=b$ respectively, which general position excludes.

(d) If $M(s)=0$, then $s_1=s_2=0$ and $h(0)=a(1-b)=0$, which is excluded. A real quadratic form in two variables, not zero, is definite if its determinant is positive, has one null direction if its determinant vanishes and two if it is negative, and $\omega$ is a null vector of $\Phi_s$ if and only if $s\in\lambda_\omega$. On $D_e$ the form $\Phi_s$ is definite and takes the value $\kappa_{a,b}$ at $y^*$.
\end{proof}

\begin{proposition}\label{H:P:conic}
(a) $\mathfrak d(s)=4b(a-1)(b-a)s_1s_2-h(s)^2$. Its homogenization is a nondegenerate quadratic form, whose symmetric matrix has determinant $4a^2b^2(1-a)^2(1-b)^2(a-b)^2$, and its quadratic part is $-\bigl(b(1-a)s_1-(a-b)s_2\bigr)^2$. So $\Gamma=\{\mathfrak d=0\}$ is a parabola, whose projective closure $\overline\Gamma$ meets $R_0$ only at the point $[y^*]$.

\noindent(b) Each line $\lambda_\omega$ is contained in $\{\mathfrak d\le0\}$. On $R_j$ one has $\Phi_s(y)=(a_j\cdot y)(m_j(s)\cdot y)$ and $\mathfrak d(s)=-\det(a_j,m_j(s))^2$, where $\det(a_j,m_j(s))$ is a nonconstant affine function on $R_j$, with
$$m_1(s)=\bigl(b(a-1)s_2,\ a(1-b)+(a-b)s_2\bigr),\qquad m_2(s)=\bigl(a(1-b)+b(1-a)s_1,\ (b-a)s_1\bigr),$$
$$m_3(s)=\bigl(b(1-a)(1+s_1),\ (b-a)s_1\bigr),\qquad m_4(s)=\bigl((1-a)(a+bs_1),\ (b-a)s_1\bigr).$$
So $R_j$ is tangent to $\overline\Gamma$ at the single point $\tau_j$, where $\tau_1=\bigl(0,\frac{a(1-b)}{b-a}\bigr)$, $\tau_2=\bigl(\frac{a(b-1)}{b(1-a)},0\bigr)$, $\tau_3=(\theta_3,-1-\theta_3)$ with $\theta_3=\frac{b(1-a)}{a(b-1)}$, and $\tau_4=(\theta_4,-a-b\theta_4)$ with $\theta_4=\frac{a(1-a)}{b(b-1)}$. The line at infinity $R_0$ is tangent to $\overline\Gamma$ at $\tau_0=[y^*]$.

\noindent(c) The set $D_e=\{\mathfrak d>0\}$ is a nonempty open convex set, bounded by $\Gamma$, disjoint from $R_1,\dots,R_4$, and contained in $\R L$. It lies in a single region $P_5$ of the arrangement of the five lines $R_0,\dots,R_4$ in $\RP^2$, and $P_5$ is a pentagon, with one side on each of the five lines; the closure of $D_e$ in $\RP^2$ meets the boundary of $P_5$ exactly at $\tau_0,\dots,\tau_4$. The arrangement has eleven regions, five triangles, five quadrilaterals and the pentagon $P_5$ \cite{Gr}.
\end{proposition}

\begin{proof}
(a) The formula is $4\det M(s)$. The homogenization is $4b(a-1)(b-a)s_1s_2-(a(1-b)w+b(1-a)s_1+(a-b)s_2)^2=v^{\mathsf T}(K-uu^{\mathsf T})v$ with $v=(s_1,s_2,w)$, $u=(b(1-a),a-b,a(1-b))$ and $K$ the symmetric matrix with entries $K_{12}=K_{21}=2b(a-1)(b-a)$ and zeros elsewhere. The matrix determinant lemma gives $\det(K-uu^{\mathsf T})=\det K-u^{\mathsf T}\operatorname{adj}(K)u=u_3^2K_{12}^2=4a^2b^2(1-a)^2(1-b)^2(a-b)^2$, since $\det K=0$ and the only nonzero entry of $\operatorname{adj}K$ is $-K_{12}^2$ in position $(3,3)$. The quadratic part of $\mathfrak d$ is $4b(a-1)(b-a)s_1s_2-(b(1-a)s_1+(a-b)s_2)^2=-(b(1-a)s_1-(a-b)s_2)^2$, and it vanishes exactly in the direction $y^*$. A nondegenerate conic whose quadratic part is the negative of a square is a parabola, and its point at infinity is the null direction $[y^*]$ of the quadratic part.

(b) If $s\in\lambda_\omega$, then $\omega$ is a real null vector of $\Phi_s$, so $\Phi_s$ is not definite and $\mathfrak d(s)\le0$. On $R_j$ the row $j$ of $\operatorname{diag}(\ell(s))A$ vanishes, so the row $j$ of the matrix defining $\Phi_s(y)$ is $(0,0,\eta_ja_j)$, and $\Phi_s(y)$ is the product of $\eta_j=a_j\cdot y$ with a determinant which is linear in $y$; the explicit factorizations are obtained from the formula of Proposition~\ref{H:P:Phi} by substituting $s_1=0$, $s_2=0$, $s_2=-1-s_1$ and $s_2=-a-bs_1$; for instance on $R_3$ one finds $\Phi_s(y)=(y_1+y_2)\bigl(b(1-a)(1+s_1)y_1+(b-a)s_1y_2\bigr)$. The symmetric matrix of a product $(u\cdot y)(m\cdot y)$ is $\frac12(um^{\mathsf T}+mu^{\mathsf T})$, of determinant $-\frac14\det(u,m)^2$. The functions $\det(a_j,m_j(s))$ are $a(1-b)+(a-b)s_2$ on $R_1$, $-(a(1-b)+b(1-a)s_1)$ on $R_2$, $a(b-1)s_1-b(1-a)$ on $R_3$ and $b(b-1)s_1-a(1-a)$ on $R_4$, which are nonconstant affine functions of the coordinate along the line and vanish at the points $\tau_j$. A line on which $\mathfrak d\le0$, with exactly one zero, is tangent to $\Gamma$ there. At infinity, the restriction of the homogenized form to $w=0$ is the negative of a square vanishing at $[y^*]$, so $R_0$ is tangent to $\overline\Gamma$ at $[y^*]$.

(c) The function $\mathfrak d$ is a quadratic polynomial with negative semidefinite quadratic part, hence concave, so $D_e$ is convex. Along a line $s_0+\tau y^*$ the function $\mathfrak d$ is affine in $\tau$, with a slope which does not depend on $s_0$, because $y^*$ is in the radical of the quadratic part; if the slope were zero, $\mathfrak d$ would be invariant under translations by $y^*$, hence a function of one linear coordinate, and its homogenization would be degenerate. So $\mathfrak d$ takes positive values and $D_e\neq\emptyset$. By (b), $D_e$ is disjoint from $R_1,\dots,R_4$, so $D_e\subset\R L$, and being connected it lies in one region $P_5$ of the arrangement. The closure of $D_e$ contains $\Gamma$, hence the points $\tau_1,\dots,\tau_4$, and its projective closure contains $\tau_0$. The point $\tau_j$ is not a vertex of the arrangement: if $\tau_j\in R_k$ with $k\neq j$, then $\tau_j$ would be a zero of $\mathfrak d$ on $R_k$, hence $\tau_j=\tau_k$, and two distinct tangent lines of a nondegenerate conic do not touch it at the same point; for $j=0$ this is (c) of Lemma~\ref{H:L:tangentlines}, since $[y^*]$ lies on $R_k$ only if $y^*$ is parallel to $a_k^\perp$. Hence the closure of $P_5$ contains a point in the relative interior of an edge on each of the five lines, so $P_5$ has a side on each of them. An arrangement of five lines in general position in $\RP^2$ has $10$ vertices, $20$ edges and, by Euler's formula $10-20+F=1$, eleven regions, and it is combinatorially unique: five triangles, five quadrilaterals and one pentagon \cite{Gr}.
\end{proof}

\begin{proposition}\label{H:P:Cstructure}
(a) $C=\R L\sqcup C_{\mathrm{nr}}$ with $C_{\mathrm{nr}}=\{s+iy\in L:y\neq0,\ \Phi_s(y)=0\}$, $C_2=\R L$, and $C_{\mathrm{nr}}\subset C_{\mathrm{reg}}$.

\noindent(b) Let $\Xi$ be the set of the ten unit vectors $\pm y^*/|y^*|$ and $\pm a_j^\perp/|a_j^\perp|$. The map $(\omega,s,r)\mapsto s+ir\omega$ is a homeomorphism from $\{(\omega,s,r):\omega\in S^1\setminus\Xi,\ s\in\lambda_\omega,\ r>0\}$ onto $C_{\mathrm{nr}}$. Consequently $C_{\mathrm{nr}}$ has ten connected components, each homeomorphic to an open interval times $\R\times(0,\infty)$, an open $3$-cell, labelled by the ten arcs of $S^1\setminus\Xi$; the real structure maps the component of an arc $I$ onto that of $-I$, so $C_{\mathrm{nr}}/\sigma$ consists of five open $3$-cells, labelled by the five arcs of $\RP^1$ minus the five directions of Lemma~\ref{H:L:tangentlines}(c).

\noindent(c) The set of real limit points of the component of an arc $I$ is $\R L\cap\bigcup_{\omega\in\bar I}\lambda_\omega$, and $\R L\cap\overline{C_{\mathrm{nr}}}=\R L\setminus D_e$.
\end{proposition}

\begin{proof}
(a) By Proposition~\ref{H:P:Phi}, $C=\{\Phi_s(y)=0\}$, which contains $\R L=\{y=0\}$; and $\R L\subset C_2$ by Lemma~\ref{H:L:real}. At a point of $C_{\mathrm{nr}}$ the gradient of $\Phi$ with respect to $s$ is $(q_1(y),q_2(y))$, which does not vanish because $y\notin\R y^*$, as $\Phi_s(y^*)=\kappa_{a,b}\neq0$ by Lemma~\ref{H:L:tangentlines}(a). Since $\prod_j|\ell_j|^2$ is smooth and positive, $d\delta\neq0$ on $C_{\mathrm{nr}}$. On $C_2$ the function $\delta$ vanishes to second order, by Lemma~\ref{H:L:crit}(b); so $C_{\mathrm{nr}}\cap C_2=\emptyset$, $C_2=\R L$, and $C_{\mathrm{nr}}\subset C_{\mathrm{reg}}$; in particular $L$ satisfies (H2).

(b) If $\omega\notin\Xi$, $s\in\lambda_\omega$ and $r>0$, then $\Phi_s(r\omega)=r^2\Phi_s(\omega)=0$, and $\ell_j(s+ir\omega)=\ell_j(s)+ir\,a_j\cdot\omega\neq0$, because $a_j\cdot\omega=0$ would mean $\omega\in\R a_j^\perp$. So $s+ir\omega\in C_{\mathrm{nr}}$. Conversely, for $s+iy\in C_{\mathrm{nr}}$ put $r=|y|$ and $\omega=y/r$; then $\omega\notin\pm y^*/|y^*|$ since $\Phi_s(y^*)\neq0$, and if $\omega$ were a multiple of $a_j^\perp$, then $\Phi_s(\omega)=0$ and Lemma~\ref{H:L:tangentlines}(b) would give $\ell_j(s)=0$, hence $\ell_j(s+iy)=0$, which is excluded. Both maps are continuous and inverse to each other. Over an arc $I$ of $S^1\setminus\Xi$ the lines $\lambda_\omega$ form a trivial bundle: with $g(\omega)=(q_1(\omega),q_2(\omega))\neq0$, the point $s=-q_0(\omega)g(\omega)/|g(\omega)|^2+\tau g(\omega)^\perp$ runs through $\lambda_\omega$ as $\tau$ runs through $\R$. The real structure changes $y$ into $-y$, that is $\omega$ into $-\omega$, and $\lambda_{-\omega}=\lambda_\omega$.

(c) If $s\in\R L\cap\lambda_\omega$ with $\omega\notin\Xi$, then $s+ir\omega\in C_{\mathrm{nr}}$ converges to $s$ as $r\to0$. Conversely, if $s_n+ir_n\omega_n\in C_{\mathrm{nr}}$ converges to $s\in\R L$, then $r_n\to0$ and, after passing to a subsequence, $\omega_n\to\omega$ with $s\in\lambda_\omega$; here $\omega\notin\R y^*$ since $\Phi_s(y^*)\neq0$, and $\omega\notin\R a_j^\perp$, since otherwise $s\in R_j$. The second statement follows from Lemma~\ref{H:L:tangentlines}(d), since a line $\lambda_\omega$ with $\omega\in\Xi$ is $R_j$ or empty, and $R_j$ does not meet $\R L$.
\end{proof}

\begin{theorem}\label{H:T:planes}
Let $L=\Pi_{a,b}$ be a real plane in general position.

\noindent(a) Every point of $D_e$ is an elliptic real point, every point of $\R L\setminus\overline{D_e}$ is a hyperbolic real point, and at the points of $\R L\cap\Gamma$ the form $J$ is degenerate.

\noindent(b) The set $\Sigma$ of the points of $C_{\mathrm{nr}}$ which are not fold points is a closed nowhere dense subset of $C_{\mathrm{nr}}$. A point $t\in C_{\mathrm{nr}}$ is a fold point if and only if $\sum_jn_je_j^2\neq0$, where $e$ spans $T_t\cap\R^4$ and $n\in\R^4\setminus0$ is orthogonal to $T_t+\overline{T_t}$.

\noindent(c) $\Log(C_{\mathrm{nr}})\cup\Log(\R L\setminus D_e)\subset\partial\A(L)$ and $\Log(D_e)\subset\operatorname{int}\A(L)$.

\noindent(d) $\Log(C)\cap\operatorname{int}\A(L)=\Log(D_e)=:K_e$, the map $\Log|_{D_e}$ is an embedding, and $K_e$ is a smooth open disc, closed in $\operatorname{int}\A(L)$, which is the graph of a smooth map over the open set $\{(\log|s_1|,\log|s_2|):s\in D_e\}$ of $\R^2$. Moreover $\Log^{-1}(\partial\A(L))=C\setminus D_e=C_{\mathrm{nr}}\sqcup(\R L\setminus D_e)$.

\noindent(e) The real plane $L$ is a Harnack surface which is not simple.
\end{theorem}

\begin{proof}
(a) In the chart $\Gamma(t)=\ell(t)$ of Lemma~\ref{H:L:chart}, Proposition~\ref{H:P:Phi} gives $\mathcal J(s,y)=\Phi_s(y)/\prod_j|\ell_j(s+iy)|^2$, and since $\prod_j|\ell_j(s+iy)|^2=\prod_j\ell_j(s)^2+O(|y|^2)$, the quadratic part is $J_s(y)=\Phi_s(y)/\prod_j\ell_j(s)^2$. So $J_s$ is definite, indefinite and nondegenerate, or degenerate according as $\mathfrak d(s)>0$, $<0$ or $=0$, by Lemma~\ref{H:L:tangentlines}(d).

(b) For a plane $\varphi_j(t)=\log\ell_j(t)$ and $D^2\varphi_j(t)(\alpha,\alpha)=-(a_j\cdot\alpha)^2/\ell_j(t)^2=-(B\alpha)_j^2$, so with $B\alpha_0=e$ the criterion of Lemma~\ref{H:L:Gx}(c) becomes $\sum_jn_je_j^2\neq0$. The vectors $e$ and $n$ can be chosen to depend real analytically on $t$ near any point of $C_{\mathrm{nr}}$: $e$ spans the kernel of the real $4\times4$ matrix expressing that $\operatorname{diag}(\ell(t))e$ is annihilated by the two vectors $k_1=(1,1,-1,0)$ and $k_2=(b,1,0,-1)$ spanning the left kernel of $A$, a real analytic matrix of rank three on $C_{\mathrm{nr}}$, and $n$ spans the kernel of the real $4\times4$ matrix $(\operatorname{Re}B,\operatorname{Im}B)^{\mathsf T}$, also of rank three on $C_{\mathrm{nr}}$; in both cases a nonzero column of the adjugate matrix gives a local real analytic choice. So $\Sigma$ is locally the zero set of a real analytic function on the real analytic $3$-manifold $C_{\mathrm{nr}}$, and it is closed. Let $Z$ be a component of $C_{\mathrm{nr}}$, labelled by an arc $I$. The set of points of $Z$ at which the germ of this function vanishes is open, and it is closed by the identity theorem; so it is empty or all of $Z$. Choose $\omega\in I$ and $s\in\lambda_\omega\cap\R L$ with $\mathfrak d(s)<0$, which is possible because $\lambda_\omega$ meets $\Gamma$ in at most one point and each $R_j$ in at most one point: the restriction of $\mathfrak d$ to $\lambda_\omega$ is a polynomial of degree at most two, not identically zero because the nondegenerate conic $\Gamma$ contains no line, and nowhere positive by Proposition~\ref{H:P:conic}(b), so it has at most one zero, and $\lambda_\omega\neq R_j$ because $\omega\notin\Xi$. The point $s$ is hyperbolic by (a), so by Proposition~\ref{H:P:hyperbolic} the points $s+ir\omega\in Z$ are fold points for $r$ small. Hence the germ is nowhere zero on $Z$, and $\Sigma\cap Z$ is nowhere dense.

(c) We have $\beta(L)=6$ by Theorem~\ref{H:T:betaHad}, proved in Section~\ref{H:S:betaHad} independently of the present section, since real planes are Hadamard products of two real lines with $\delta=2$; so by Proposition~\ref{H:P:foldsoff} the fold points of $C_{\mathrm{nr}}$ are mapped into $\partial\A(L)$. By (b) they are dense in $C_{\mathrm{nr}}$, and $\partial\A(L)$ is closed, so $\Log(C_{\mathrm{nr}})\subset\partial\A(L)$; by Proposition~\ref{H:P:Cstructure}(c), $\R L\setminus D_e\subset\overline{C_{\mathrm{nr}}}$, so $\Log(\R L\setminus D_e)\subset\partial\A(L)$. The points of $D_e$ are elliptic by (a), and Proposition~\ref{H:P:elliptic} gives $\Log(D_e)\subset\operatorname{int}\A(L)$.

(d) The first statement follows from (c) and $C=D_e\sqcup(\R L\setminus D_e)\sqcup C_{\mathrm{nr}}$. The set $D_e$ is disjoint from $R_1=\{s_1=0\}$ and $R_2=\{s_2=0\}$ and connected, so it lies in an open quadrant, on which $s\mapsto(\log|s_1|,\log|s_2|)$ is a diffeomorphism onto its image; hence $\Log|_{D_e}$ is an injective immersion whose image is the graph of $(x_1,x_2)\mapsto(\log|\ell_3(s)|,\log|\ell_4(s)|)$ with $s=(\pm e^{x_1},\pm e^{x_2})$, the signs being those of the quadrant. As $D_e$ is convex, $K_e$ is an open disc. If $\Log(s_n)\to x\in\operatorname{int}\A(L)$ with $s_n\in D_e$, then by properness a subsequence of $s_n$ converges in $L$ to a real point $s\in\overline{D_e}$; if $s\in\Gamma$, then $x=\Log(s)\in\partial\A(L)$ by (c), which is excluded, so $s\in D_e$ and $x\in K_e$. Every point over a boundary point is critical, and by (c) exactly the critical points outside $D_e$ are mapped to the boundary.

(e) $L$ is a Harnack surface by Proposition~\ref{P:plane}, and $K_e$ consists of critical values in the interior of the amoeba.
\end{proof}

\subsection{Real planes: topology}\label{H:S:planestop}

We keep the notation of Section~\ref{H:S:planes}, write $\A=\A(L)$, and put $U_0=\{s+iy\in L:\epsilon_e\Phi_s(y)>0\}$, $\Omega_0=U_0\cup D_e$ and $\Omega_\pm=\{s+iy\in L:\epsilon_e\Phi_s(y)<0,\ \pm\det(y^*,y)>0\}$.
By Proposition~\ref{H:P:Phi} the sign of a point of $U_0$ is $-\epsilon_e$, and the sign of a point of $\Omega_\pm$ is $\epsilon_e$.

\begin{theorem}\label{H:T:planestop}
Let $L=\Pi_{a,b}$ be a real plane in general position.

\noindent(a) The real part $\R L$ is the disjoint union of eleven open discs, the regions of the arrangement of $R_0,\dots,R_4$ in $\RP^2$, each of which is mapped by $\Log$ diffeomorphically onto a smooth surface, the graph of a smooth map defined on an open subset of the plane of the first two coordinates. The pentagon $P_5$ contains $D_e$, and $P_5\setminus D_e$ consists of $\Gamma\cap P_5$, which is $\Gamma$ minus the points $\tau_1,\dots,\tau_4$, and of the open set $P_5\setminus\overline{D_e}$; one has $\chi(\R L)=11$, $\chi_c(\R L\setminus D_e)=10$ and $\chi_c(P_5\setminus D_e)=0$.

\noindent(b) The critical locus off the real part, $C_{\mathrm{nr}}$, consists of ten open $3$-cells and $C_{\mathrm{nr}}/\sigma$ of five open $3$-cells; $\chi_c(C_{\mathrm{nr}})=-10$, $\chi_c(C)=1$.

\noindent(c) $L\setminus C=U_0\sqcup\Omega_+\sqcup\Omega_-$ and $L=\Omega_0\sqcup\Omega_+\sqcup\Omega_-\sqcup(C\setminus D_e)$. The open set $\Omega_0$ is star-shaped with respect to every point of $D_e$, so it is contractible; the sets $\Omega_\pm$ are diffeomorphic to $\R^4$, and $\sigma(\Omega_+)=\Omega_-$.

\noindent(d) Over a point $x\in\Areg$ the fibre consists of two points of $U_0$, exchanged by $\sigma$, one point of $\Omega_+$ and one point of $\Omega_-$. Over a point $x\in K_e$ it consists of one point $p\in D_e$, one point $q\in\Omega_+$ and the point $\sigma(q)\in\Omega_-$. Over $\Hm^3$-almost every point of $\partial\A$ it consists of two points of $C_{\mathrm{nr}}$ exchanged by $\sigma$.

\noindent(e) The maps $\Log|_{\Omega_\pm}\colon\Omega_\pm\to\operatorname{int}\A$ are diffeomorphisms; in particular $\operatorname{int}\A$ is diffeomorphic to $\R^4$. The map $\Log|_{\Omega_0}\colon\Omega_0\to\operatorname{int}\A$ is proper and surjective, it is a two sheeted covering with deck transformation $\sigma$ over $\Areg=\operatorname{int}\A\setminus K_e$, and it is branched along $D_e$, which it maps diffeomorphically onto $K_e$; the induced map $\Omega_0/\sigma\to\operatorname{int}\A$ is a homeomorphism. Consequently $\Lambda^{-1}(\operatorname{int}\A)$ is the disjoint union of the two open sets $\pi(\Omega_0)$ and $\pi(\Omega_+)$, each mapped homeomorphically onto $\operatorname{int}\A$.

\noindent(f) $H^1(\Areg;\Z/2)\cong\Z/2$, the set $V^{-\epsilon_e}=U_0$ is connected, so $w^{-\epsilon_e}(L)$ is the nonzero class, and $V^{\epsilon_e}=(\Omega_+\cup\Omega_-)\setminus\Log^{-1}(K_e)$ has two components, each mapped diffeomorphically onto $\Areg$, so $w^{\epsilon_e}(L)=0$.

\noindent(g) The boundary fibre $\Log^{-1}(\partial\A)=C_{\mathrm{nr}}\sqcup(\R L\setminus D_e)$ has $\chi_c=0$, and its quotient $\Lambda^{-1}(\partial\A)=\pi(C_{\mathrm{nr}})\sqcup(\R L\setminus D_e)$, the union of five open $3$-cells and of $\R L\setminus D_e$, has $\chi_c=5$. Up to a set of vanishing $\Hm^3$-measure, $\partial\A$ is the union of the images of the five $3$-cells of $\pi(C_{\mathrm{nr}})$, any two of which meet in a set of vanishing $\Hm^3$-measure.

\noindent(h) $\chi(L)=3$, $\chi(Q)=7$, $\chi(\operatorname{int}\A)=1$ and $\chi_c(\Areg)=0$, and these numbers satisfy $\chi(L)=\chi_c(\Omega_0)+\chi_c(\Omega_+)+\chi_c(\Omega_-)+\chi_c(C\setminus D_e)=1+1+1+0$ and $\chi(Q)=1+1+5$.
\end{theorem}

\begin{proof}
(a) Since $\R^2=\RP^2\setminus R_0$, the regions of the arrangement of $R_0,\dots,R_4$ in $\RP^2$ are exactly the connected components of $\R L=\R^2\setminus(R_1\cup\dots\cup R_4)$, the complement of four lines in general position in the affine plane, which has $1+4+6=11$ components, all open and convex, hence open discs. Each of them lies in an open quadrant, since $R_1$ and $R_2$ are coordinate axes, and the argument of Theorem~\ref{H:T:planes}(d) shows that $\Log$ maps it diffeomorphically onto a graph. The statements on $P_5\setminus D_e$ follow from Proposition~\ref{H:P:conic}(c). For the Euler characteristics, $\chi_c$ of an open disc is $1$, so $\chi(\R L)=\chi_c(\R L)=11$, and $\chi_c(P_5\setminus D_e)=\chi_c(P_5)-\chi_c(D_e)=1-1=0$, which gives $\chi_c(\R L\setminus D_e)=10$.

(b) By Proposition~\ref{H:P:Cstructure}(b), $C_{\mathrm{nr}}$ is a disjoint union of ten open $3$-cells, each with $\chi_c=(-1)^3=-1$, so $\chi_c(C_{\mathrm{nr}})=-10$, and $C_{\mathrm{nr}}/\sigma$ is the union of five of them. Since $C=\R L\sqcup C_{\mathrm{nr}}$, $\chi_c(C)=11-10=1$.

(c) The first decomposition holds because $L\setminus C=\{\Phi_s(y)\neq0\}$ and $\Phi_s(y)\neq0$ forces $y\notin\R y^*$ if $\epsilon_e\Phi_s(y)<0$, since $\epsilon_e\Phi_s(y^*)=|\kappa_{a,b}|>0$. The second follows from $C=D_e\sqcup(C\setminus D_e)$. For $y\neq0$ let $\mathcal U_y=\{s:\epsilon_e\Phi_s(y)>0\}$ and $\mathcal U'_y=\{s:\epsilon_e\Phi_s(y)<0\}$. By Lemma~\ref{H:L:tangentlines}, if $y\in\R y^*$ then $\mathcal U_y=\R^2$ and $\mathcal U'_y=\emptyset$, and otherwise $\mathcal U_y$ and $\mathcal U'_y$ are the two open half planes bounded by $\lambda_y$; in all cases $D_e\subset\mathcal U_y$, by the last statement of Lemma~\ref{H:L:tangentlines}(d), and $\mathcal U_{\mu y}=\mathcal U_y$ for $\mu>0$. The points $s+iy$ with $y\neq0$ and $s\in\mathcal U_y\cup\mathcal U'_y$ automatically lie in $L$: if $\ell_j(s+iy)=0$, then $y\in\R a_j^\perp$ and $s\in R_j=\lambda_y$, where $\Phi_s(y)=0$. So $U_0=\{s+iy:y\neq0,\ s\in\mathcal U_y\}$ and $\Omega_0=U_0\cup\{s+i0:s\in D_e\}$. Let $s_0\in D_e$ and $s+iy\in\Omega_0$. For $0<\tau\le1$ the point $(1-\tau)s_0+\tau s+i\tau y$ lies in $\Omega_0$: if $y\neq0$, both $s_0$ and $s$ lie in the convex set $\mathcal U_y=\mathcal U_{\tau y}$, and if $y=0$, both lie in the convex set $D_e$. So $\Omega_0$ is star-shaped with respect to $s_0$, hence contractible. Let $Y_\pm=\{y:\pm\det(y^*,y)>0\}$, an open half plane. The map $(s,y)\mapsto\bigl(y,\ \Phi_s(y),\ \det(g(y),s)\bigr)$ with $g(y)=(q_1(y),q_2(y))\neq0$ is a diffeomorphism of $\R^2\times Y_\pm$ onto $Y_\pm\times\R\times\R$, because for fixed $y$ the map $s\mapsto(q_0(y)+g(y)\cdot s,\det(g(y),s))$ is an affine isomorphism depending smoothly on $y$; it maps $\Omega_\pm$ onto $Y_\pm\times\{\rho:\epsilon_e\rho<0\}\times\R$, which is diffeomorphic to $\R^4$. Finally $\sigma$ changes $y$ into $-y$ and $Y_+$ into $Y_-$.

(d) Let $x\in\Areg$. By Theorem~\ref{n1:T:local} the fibre has two points of each sign, the points of sign $\epsilon_e$ are exchanged by $\sigma$ and lie in $\Omega_+\cup\Omega_-$, and $\sigma$ exchanges $\Omega_+$ and $\Omega_-$, so one lies in each; the two points of sign $-\epsilon_e$ lie in $U_0$. Let $x\in K_e$, $x=\Log p$ with $p\in D_e$, which is unique because $\Log|_{D_e}$ is injective and the other real points are mapped to the boundary. By Proposition~\ref{H:P:elliptic}(b), regular values close to $x$ have exactly two preimages near $p$, which lie in $U_0$, since $\epsilon_e\Phi_s(y)>0$ for $s$ near $D_e$ and $y\neq0$ small. The other two preimages, of sign $\epsilon_e$, converge by properness to points of the fibre other than $p$; these are not critical, since the only critical point over $x$ is $p$ by Theorem~\ref{H:T:planes}(d), and a regular point of the fibre accounts for exactly one preimage of each nearby value. So the fibre consists of $p$ and of exactly two regular points of sign $\epsilon_e$; they are not real, and the fibre is $\sigma$-invariant, so they are $q$ and $\sigma(q)$, one in $\Omega_+$ and one in $\Omega_-$. The statement on boundary points is Theorem~\ref{H:T:boundary}, which applies because $L$ satisfies (H) by (a) of Proposition~\ref{H:P:Cstructure}, together with Theorem~\ref{H:T:planes}(d).

(e) A point of $L\setminus C$ is mapped into $\operatorname{int}\A$, and by Theorem~\ref{H:T:planes}(d), $\Log^{-1}(\operatorname{int}\A)=L\setminus(C\setminus D_e)=\Omega_0\sqcup\Omega_+\sqcup\Omega_-$. By (d), $\Log|_{\Omega_+}$ is a bijective local diffeomorphism onto $\operatorname{int}\A$, hence a diffeomorphism, and similarly for $\Omega_-$; by (c), $\operatorname{int}\A$ is diffeomorphic to $\R^4$. The set $\Omega_0$ is closed in $\Log^{-1}(\operatorname{int}\A)$, since its complement $\Omega_+\cup\Omega_-$ is open, so $\Log|_{\Omega_0}$ is proper onto $\operatorname{int}\A$. By (d) its fibres are the pairs $\{z,\sigma z\}$ over $\Areg$ and single points of $D_e$ over $K_e$, so it is a two sheeted covering over $\Areg$ with deck transformation $\sigma$, and the induced map $\Omega_0/\sigma\to\operatorname{int}\A$ is a continuous proper bijection, hence a homeomorphism. Near $D_e$ it is the branched double covering of Proposition~\ref{H:P:elliptic}(b). Finally $\Lambda^{-1}(\operatorname{int}\A)=\pi(\Omega_0)\sqcup\pi(\Omega_+\cup\Omega_-)$ and $\pi(\Omega_+\cup\Omega_-)=\pi(\Omega_+)\cong\Omega_+$.

(f) By (e), $\Areg$ is diffeomorphic to $\Omega_+\setminus S_+$, where $S_+=\Omega_+\cap\Log^{-1}(K_e)$ is a smooth surface, closed in $\Omega_+\cong\R^4$ and diffeomorphic to $K_e$, an open disc. Its closure in the one point compactification $S^4$ of $\R^4$ is a $2$-sphere, so Alexander duality gives $H_1(\R^4\setminus S_+)\cong\tilde H^2(S^2)\cong\Z$ \cite[Chapter~VI]{Br}, and $H^1(\Areg;\Z/2)\cong\Z/2$. By (d), $V^{-\epsilon_e}=U_0=\Omega_0\setminus D_e$, and it is connected, since $\Omega_0$ is connected and $D_e$ is a closed submanifold of codimension two. A two sheeted covering of a connected space with connected total space is not trivial, so $w^{-\epsilon_e}(L)\neq0$, and $w^{-\epsilon_e}(L)$ is the generator. By (d) and (e), $V^{\epsilon_e}=(\Omega_+\setminus S_+)\sqcup(\Omega_-\setminus\sigma(S_+))$, and each of the two sets is mapped diffeomorphically onto $\Areg$; so the covering is trivial and $w^{\epsilon_e}(L)=0$. The class $w^{-\epsilon_e}(L)$ is detected by a small loop around $K_e$, in accordance with Proposition~\ref{H:P:elliptic}(c).

(g) The equality $\Log^{-1}(\partial\A)=C_{\mathrm{nr}}\sqcup(\R L\setminus D_e)$ is Theorem~\ref{H:T:planes}(d), its compactly supported Euler characteristic is $-10+10=0$, and since $\pi$ is injective on real points and two to one on $C_{\mathrm{nr}}$, $\chi_c(\Lambda^{-1}(\partial\A))=-5+10=5$. The set $\Log(\R L\setminus D_e)$ is a countable union of smooth surfaces, hence of vanishing $\Hm^3$-measure, and the last statement follows from (d): over $\Hm^3$-almost every boundary point there is exactly one point of $\pi(C_{\mathrm{nr}})$.

(h) $L$ is the complement of five lines in general position in $\PP^2$; the union of the five lines has Euler characteristic $5\cdot2-10=0$, so $\chi(L)=3$. By Proposition~\ref{H:P:quotient}, $\chi(Q)=\frac12(\chi(L)+\chi(\R L))=7$. By (e), $\chi(\operatorname{int}\A)=\chi(\R^4)=1$, and $\chi_c(\Areg)=\chi_c(\operatorname{int}\A)-\chi_c(K_e)=1-1=0$. The open sets $\Omega_\pm\cong\R^4$ have $\chi_c=1$, and $\Omega_0$, a contractible open $4$-manifold, has $\chi_c(\Omega_0)=\chi(\Omega_0)=1$ by Poincaré duality; together with (g) this gives the two identities, the second because $\Lambda^{-1}(\operatorname{int}\A)$ consists of two copies of $\operatorname{int}\A$.
\end{proof}

\begin{remark}\label{H:R:planesnumbers}
The sign $\epsilon_e=\operatorname{sign}\bigl(ab(1-a)(1-b)(a-b)\bigr)$ of the form $\Phi$ on the elliptic disc varies with the plane: it is the sign of the product of the five factors whose nonvanishing expresses general position. The components of $C_{\mathrm{nr}}/\sigma$ correspond to the five arcs of $\RP^1$ between consecutive directions among $y^*,a_1^\perp,\dots,a_4^\perp$, and the lines $\lambda_\omega$ attached to these five directions are $R_0,\dots,R_4$, the five sides of the pentagon $P_5$ which contains the elliptic disc.
\end{remark}

By Theorem~\ref{FT:T:plane} every fibre of $\Log|_\Pi$ has at most four points, so real planes satisfy condition (F), and with Proposition~\ref{H:P:Cstructure} and Theorem~\ref{H:T:planes}(b) all the hypotheses of Theorem~\ref{H:T:criterion} and of Corollary~\ref{H:C:criterion}(a) hold for them.

\subsection{Pentagram products are simple Harnack surfaces}\label{H:S:pentagram}

The pentagram products $V_{w,v}$ of Theorem~\ref{n6:T:pentagram} are Harnack surfaces for which the bound $\beta(V)\le7$ fails: $\beta(V)=24$ by Theorem~\ref{H:T:betaHad}. Nevertheless the arcs argument of Lemma~\ref{n6:L:arcs}, which gives the four-to-one property in the proof of Theorem~\ref{n6:T:pentagram}, can be applied to the kernel of the differential and to arbitrary fibres, and it gives a complete description of the critical locus. In this section $w_1<w_2<w_3<w_4$, $(w,v)$ is of pentagram type, $w_0=v_0=\infty$, and we use the notation $F$, $G=\Log\circ F$, $D=H\times H$, $\mathcal K$, $U$, $U'$ of Sections~\ref{S:converse} and~\ref{FT:SS:setting}, with $p_j(\lambda)=\lambda-w_j$ and $q_j(\mu)=\mu-v_j$; we write $\lambda=x+iy$, $\mu=x'+iy'$, and
$$A(\lambda)=\Bigl(\frac1{\lambda-w_j}\Bigr)_{j=1,\dots,4},\qquad B(\mu)=\Bigl(\frac1{\mu-v_j}\Bigr)_{j=1,\dots,4}.$$
By Proposition~\ref{n5:P:rank}, $V=V_{w,v}$ is a smooth hyperplane--quadric section and $F\colon U\to V$ is a biholomorphism, where $U=(\C\setminus\{w_j\})\times(\C\setminus\{v_j\})$; the real structure is $\sigma(F(\lambda,\mu))=F(\bar\lambda,\bar\mu)$, so that the real points are the images of the real parameters.

\begin{lemma}\label{H:L:arcfun}
Let $\varphi$ be a nonconstant real rational function of degree at most two on $\RP^1$ with at most one real pole, let $J_\varphi\subset\RP^1$ be the complement of its real pole, and let $t_0,\dots,t_4$ be distinct points of $J_\varphi$, labelled in their cyclic order on $\RP^1$. Then the sequence $c_j=\varphi(t_j)$ takes no value three times, and for every $c\in\R$ the sets $\{j:c_j\ge c\}$ and $\{j:c_j\le c\}$ consist of cyclically consecutive indices.
\end{lemma}

\begin{proof}
A nonconstant rational function of degree at most two takes every value at most twice on $\RP^1$, and by the Riemann--Hurwitz formula it has at most two critical points on $\PP^1$, counted with multiplicity; a pole of order two is one of them. If $\varphi$ has no real pole, it is a continuous function on the circle $\RP^1$; it has a maximum and a minimum, which are critical points, so these are its only critical points, and $\varphi$ is strictly monotone on the two arcs between them; hence every sublevel set and every superlevel set of $\varphi$ is an arc of the circle, a point, empty or the whole circle. If $\varphi$ has a simple real pole, it has degree one, since nonreal poles come in conjugate pairs, so it is a M\"obius transformation, strictly monotone on the open arc $J_\varphi$ from one end of $J_\varphi$ to the other, with limits $-\infty$ and $+\infty$; its sublevel and superlevel sets are again subarcs of $J_\varphi$. If $\varphi$ has a real pole of order two, it has degree two, the pole is a critical point, and $\varphi$ has at most one critical point on $J_\varphi$; it tends to the same infinite limit, say $+\infty$, at both ends of $J_\varphi$, so it has a minimum on $J_\varphi$, which is its only critical point there, and it is strictly monotone on the two sides; hence its sublevel sets are closed subarcs of $J_\varphi$ and its superlevel sets are complements in $J_\varphi$ of open subarcs. In all cases the points $t_j$ lying in an arc of $\RP^1$ are cyclically consecutive, and the complement of a set of cyclically consecutive indices is again such a set; the superlevel sets $\{j:c_j\ge c\}$ of the last case are of this form.
\end{proof}

Let $\mathcal U$ be the set of functions $\varphi=\Theta\circ\varphi_0$, where $\varphi_0$ is a nonconstant real rational function of degree at most two on $\RP^1$ with at most one real pole and $\Theta$ is a strictly monotone continuous function on an open interval $I_\Theta\subset\R$; we put $\varphi(t)=\Theta(\varphi_0(t))$ at the points $t$ of the complement $J_\varphi$ of the real pole of $\varphi_0$ at which $\varphi_0(t)\in I_\Theta$, and we say that $\varphi$ is defined at these points. It contains the rational functions themselves, with $\Theta=\mathrm{id}$ and $I_\Theta=\R$, and the logarithms of nonnegative ones, with $\Theta=\log$ and $I_\Theta=(0,\infty)$, which are defined at the points where the function does not vanish; multiplying by a nonzero constant preserves $\mathcal U$. Only the values at finitely many points at which $\varphi$ is defined enter the arguments below.

\begin{lemma}\label{H:L:pentkey}
Let $(\eta,\xi)$, with $\eta_0=\xi_0=\infty$ and distinct finite $\eta_1,\dots,\eta_4$, respectively $\xi_1,\dots,\xi_4$, be of pentagram type, that is, the cyclic orders of $\eta_0,\dots,\eta_4$ and of $\xi_0,\dots,\xi_4$ on $\RP^1$ are a pentagon and its pentagram. Let $\varphi$ and $\gamma$ be either identically zero or elements of $\mathcal U$, defined at the points $\eta_j$, respectively $\xi_j$, with $\varphi(\infty)=\gamma(\infty)=0$ and
$$\varphi(\eta_j)+\gamma(\xi_j)=0,\qquad j=1,\dots,4 .$$
Then $\varphi\equiv0$ and $\gamma\equiv0$.
\end{lemma}

\begin{proof}
For $\varphi=\Theta\circ\varphi_0\in\mathcal U$ and five distinct points of $J_\varphi$ at which $\varphi$ is defined, in their cyclic order, the values of $\varphi$ take no value three times and have cyclically consecutive superlevel and sublevel sets, by Lemma~\ref{H:L:arcfun} for $\varphi_0$, since $\Theta$ is injective and maps the sublevel sets of $\varphi_0$ to sublevel or superlevel sets of $\varphi$; and $\varphi$ cannot vanish at five points, since $\varphi_0$ would take the value $\Theta^{-1}(0)$ five times. Put $c_j=\varphi(\eta_j)=-\gamma(\xi_j)$ for $j=0,\dots,4$, with $c_0=0$. Suppose first that $\varphi$ is not identically zero. Then the sequence $(c_j)$ takes no value three times, and its superlevel sets are arcs of the Hamiltonian cycle $C$ of $K_5$ given by the cyclic order of $\eta_0,\dots,\eta_4$ on $\RP^1$. If $\gamma\equiv0$, then $c\equiv0$ and $\varphi$ vanishes at the five points $\eta_0,\dots,\eta_4$, which is impossible. So $\gamma\in\mathcal U$, and the superlevel sets of $c_j=-\gamma(\xi_j)$ are the sublevel sets of $j\mapsto\gamma(\xi_j)$, hence arcs of the Hamiltonian cycle $C'$ given by the cyclic order of $\xi_0,\dots,\xi_4$. As $(\eta,\xi)$ is of pentagram type, $C$ and $C'$ are a pentagon and its pentagram, without common edge. By Lemma~\ref{n6:L:arcs} the sequence $(c_j)$ is constant, hence identically $c_0=0$, and again $\varphi$ vanishes at five points, a contradiction. So $\varphi\equiv0$, then $\gamma(\xi_j)=0$ for $j=0,\dots,4$, and the same argument gives $\gamma\equiv0$.
\end{proof}

In the applications to $V_{w,v}$ below we take $\eta_j=w_j$ and $\xi_j=v_j$, which are of pentagram type by assumption, and rational functions of degree at most two with at most one real pole, which are zero or nonconstant and belong to $\mathcal U$ with $\Theta=\mathrm{id}$.

\begin{theorem}\label{H:T:pentagram}
Let $V=V_{w,v}$ be a Hadamard product of two real lines of pentagram type.

\noindent(a) For every $(\lambda_0,\mu_0)\in U$ the fibre of $\Log|_V$ through $F(\lambda_0,\mu_0)$ is $\{F(\lambda,\mu):\lambda\in\{\lambda_0,\bar\lambda_0\},\ \mu\in\{\mu_0,\bar\mu_0\}\}$. In particular every fibre has at most four points, and $V$ satisfies (F).

\noindent(b) The kernel of $dG$ at $(\lambda,\mu)$ is $\{(h,k)\in\C^2:h\in i\R\text{ if }\lambda\in\R,\ h=0\text{ if }\lambda\notin\R,\ k\in i\R\text{ if }\mu\in\R,\ k=0\text{ if }\mu\notin\R\}$. So the Jacobian $J$ of $G$ vanishes exactly on the parameters with a real coordinate, and $C=F(\{\lambda\in\R\}\cup\{\mu\in\R\})$.

\noindent(c) $C_2=\R V=F(\R^2\cap U)$, $C_{\mathrm{sing}}=\emptyset$, every point of $C_{\mathrm{reg}}=C\setminus\R V$ is a fold point, every real point is hyperbolic, and every critical point is separating. In particular $V$ satisfies (H2) and the set $\Sigma$ of non fold points of $C_{\mathrm{reg}}$ is empty.

\noindent(d) The function $\Delta$ of Proposition~\ref{n7:P:jac} has no zero on $U\cap\{yy'\neq0\}$, nor on $\{y=0,\ y'\neq0\}$ and $\{y'=0,\ y\neq0\}$. It is positive on $D$ for every configuration of the oriented cell $\sigma=(1,3,0,2)$ and negative on $D$ for every configuration of the oriented cell $\sigma=(2,0,3,1)$.

\noindent(e) The fibre over the image of a non real fold point $p$ is $\{p,\sigma p\}$, every non real fold point is mapped into $\partial\A(V)$, condition (G) holds, and $\Log(C)=\partial\A(V)$: $V$ is a simple Harnack surface.

\noindent(f) The four sets $F(\kappa D)$, $\kappa\in\mathcal K$, are the connected components of $V\setminus C$, each mapped diffeomorphically onto $\operatorname{int}\A(V)$, which is diffeomorphic to $\R^4$. The sign of $F(\kappa D)$ is $s(\lambda)s(\mu)$ times the sign on $D$; $V^\pm$ are trivial double coverings of $\Omega=\operatorname{int}\A(V)$, so $w^+(V)=w^-(V)=0$, and $\Lambda^{-1}(\operatorname{int}\A(V))$ consists of two copies of $\operatorname{int}\A(V)$.

\noindent(g) $\chi(V)=9$, $\chi(\R V)=25$, $\chi(Q)=17$, $\chi_c(C)=5$, and Theorem~\ref{H:T:simple}(c) reads $9=4\cdot1+5$.
\end{theorem}

\begin{proof}
(a) Let $(\lambda,\mu)\in U$ with $G(\lambda,\mu)=G(\lambda_0,\mu_0)$, that is, $|\lambda-w_j||\mu-v_j|=|\lambda_0-w_j||\mu_0-v_j|$ for $j=1,\dots,4$. Put
$$\varphi(t)=\frac{|t-\lambda_0|^2}{|t-\lambda|^2}-1,\qquad\gamma(s)=1-\frac{|s-\mu|^2}{|s-\mu_0|^2},$$
real rational functions of degree at most two, since numerators and denominators are real quadratic polynomials; their only possible real poles are $t=\lambda$ when $\lambda$ is real, of order two, and $s=\mu_0$ when $\mu_0$ is real, of order two; these are not among the $w_j$, respectively the $v_j$, since the parameters lie in $U$. Both vanish at $\infty$, and the equalities above give $\varphi(w_j)+\gamma(v_j)=0$. The numerator of $\varphi$, $|t-\lambda_0|^2-|t-\lambda|^2$, has degree at most one, so $\varphi$ is either identically zero or nonconstant; the same holds for $\gamma$. By Lemma~\ref{H:L:pentkey}, $\varphi\equiv0$, so $|t-\lambda_0|=|t-\lambda|$ for every real $t$; the real line is then contained in the set of points equidistant from $\lambda_0$ and $\lambda$, which forces $\lambda\in\{\lambda_0,\bar\lambda_0\}$. Likewise $\gamma\equiv0$ gives $\mu\in\{\mu_0,\bar\mu_0\}$. Conversely these four parameters have the same image under $G$, since $|\bar\lambda_0-w_j|=|\lambda_0-w_j|$. As $F$ is injective, the fibre is as stated.

(b) Since $d\log F_j=d\lambda/(\lambda-w_j)+d\mu/(\mu-v_j)$, a vector $(h,k)$ lies in $\ker dG$ if and only if $\operatorname{Re}(hA_j+kB_j)=0$ for $j=1,\dots,4$. Put $\varphi(t)=\operatorname{Re}\bigl(h/(\lambda-t)\bigr)$ and $\gamma(s)=\operatorname{Re}\bigl(k/(\mu-s)\bigr)$. If $\lambda\notin\R$, then $\varphi(t)=\operatorname{Re}\bigl(h(\bar\lambda-t)\bigr)/|\lambda-t|^2$ is a real rational function of degree at most two without real pole; if $\lambda\in\R$, then $\varphi(t)=\operatorname{Re}(h)/(\lambda-t)$ has degree at most one, with the simple pole $\lambda\notin\{w_j\}$; the same holds for $\gamma$. Both vanish at $\infty$, and the kernel condition is $\varphi(w_j)+\gamma(v_j)=0$. Each of them is identically zero or nonconstant, since a constant function vanishing at $\infty$ is zero. By Lemma~\ref{H:L:pentkey}, $\varphi\equiv0\equiv\gamma$. If $\lambda\notin\R$, $\varphi\equiv0$ means that $h/(\lambda-t)$ is imaginary for every real $t$; at two values of $t$ the numbers $\lambda-t$ have different arguments modulo $\pi$, so $h=0$. If $\lambda\in\R$, $\varphi\equiv0$ means $\operatorname{Re}h=0$. The same holds for $k$. Conversely these vectors are in the kernel. So $J(\lambda,\mu)=0$ exactly when one of the parameters is real, and $C=F(\{\lambda\in\R\}\cup\{\mu\in\R\})$.

(c) and (d). With respect to the coordinates $(x,y,x',y')$, which give the complex orientation, $\partial_xG=\operatorname{Re}A$, $\partial_yG=\operatorname{Re}(iA)=-\operatorname{Im}A$, and similarly for $\mu$, so
$$J=\det\bigl(\operatorname{Re}A,\ \operatorname{Im}A,\ \operatorname{Re}B,\ \operatorname{Im}B\bigr),$$
and with the frame $(A,B)$ of the logarithmic tangent space, writing $[\operatorname{Re}a,\operatorname{Im}a]=[a,\bar a]\bigl(\begin{smallmatrix}1/2&1/(2i)\\1/2&-1/(2i)\end{smallmatrix}\bigr)$, a matrix of determinant $i/2$, we get $J=-\frac14\det(A,\bar A,B,\bar B)$ and $\delta=-\det(A,B,\bar A,\bar B)=\det(A,\bar A,B,\bar B)=-4J$. Let $\lambda=x\in\R$ and $\mu\notin\R$. Then $A$ is real, $\operatorname{Im}A=0$, $\partial_y\operatorname{Re}A=\operatorname{Re}(iA')=0$ and $\partial_y\operatorname{Im}A=\operatorname{Re}A'=A'$, where $A'=(-1/(x-w_j)^2)_j$ is real; so
$$\partial_yJ(x,0,\mu)=\det\bigl(A,\ A',\ \operatorname{Re}B,\ \operatorname{Im}B\bigr).$$
If it vanished, there would be $(r,s,k)\in\R\times\R\times\C$, not zero, with $rA_j+sA'_j+\operatorname{Re}(kB_j)=0$ for all $j$, that is, $\psi(w_j)+\gamma(v_j)=0$ with $\psi(t)=r/(x-t)-s/(x-t)^2$ and $\gamma(s')=\operatorname{Re}\bigl(k/(\mu-s')\bigr)$. The function $\psi$ is identically zero or nonconstant of degree at most two with the single real pole $x$, $\gamma$ is as in (b), and both vanish at $\infty$; by Lemma~\ref{H:L:pentkey} both vanish identically, so $r=s=0$ and $k=0$. Hence $\partial_yJ\neq0$ at the points with $y=0\neq y'$, and symmetrically $\partial_{y'}J\neq0$ at the points with $y'=0\neq y$. In the same way, at a real parameter $(x,x')$ the function $J$ is odd in $y$ and in $y'$, since conjugating one parameter exchanges two columns of $\det(A,\bar A,B,\bar B)$ (Lemma~\ref{FT:L:jac}), so $J=yy'K$ with $K$ real analytic, and $K(x,0,x',0)=\partial_y\partial_{y'}J=\det(A,A',B,B')$, with $B'=(-1/(x'-v_j)^2)_j$, which does not vanish by Lemma~\ref{H:L:pentkey} applied to two functions of the type of $\psi$.

Consequently $\delta=-4J$ vanishes to first order at the points with exactly one real parameter, which are therefore in $C_{\mathrm{reg}}$, and the points with two real parameters, the real points, lie in $C_2$ by Lemma~\ref{H:L:real}; so $C_2=\R V$, $C_{\mathrm{sing}}=\emptyset$, and (H2) holds. At a point with $\lambda=x$ real and $\mu\notin\R$, the critical locus is $\{y=0\}$ near the point, and the kernel of $dG$ is spanned by $(i,0)$, that is, by $\partial/\partial y$, which is transverse to it; so the point is a fold by Lemma~\ref{H:L:crit}(c), and $\Sigma=\emptyset$. At a real point the quadratic part of $J$ in the imaginary directions is $K(x,0,x',0)\,yy'$, an indefinite nondegenerate form, so the point is hyperbolic. Every critical point is separating by Lemma~\ref{H:L:sep}.

For (d), Proposition~\ref{n7:P:jac} gives $J=yy'\Delta/\prod_jP_jQ_j$ on $D$, and the same algebraic identity holds on $U$; so $\Delta$ does not vanish where $yy'\neq0$, and on $\{y=0\neq y'\}$ we have $\Delta=\prod_jP_jQ_j\,\partial_yJ/y'\neq0$, and symmetrically. The set of data $(w,v,\lambda,\mu)$ with $w_1<\dots<w_4$, $v$ in a given oriented cell and $(\lambda,\mu)\in D$ is a product of convex sets, hence connected, and $\Delta$ is continuous and does not vanish on it, so it has a constant sign. For $w=(-3,-1,1,3)$, $v=(-1,3,-3,1)$, which lies in the oriented cell $(1,3,0,2)$, and $\lambda=\mu=i$, we have $P=(10,2,2,10)$, $Q=(2,10,10,2)$, and $\Delta=\det[w_jQ_j,Q_j,v_jP_j,P_j]$ is the determinant of the matrix with rows $(-6,2,-10,10)$, $(-10,10,6,2)$, $(10,10,-6,2)$ and $(6,2,10,10)$. Adding the second row to the third and the first row to the fourth gives the rows $(0,20,0,4)$ and $(0,4,0,20)$, and the Laplace expansion along the first and third columns gives $\Delta=-\det\bigl(\begin{smallmatrix}-6&-10\\-10&6\end{smallmatrix}\bigr)\det\bigl(\begin{smallmatrix}20&4\\4&20\end{smallmatrix}\bigr)=-(-136)\cdot384=52224>0$. The substitution $(v,\mu)\mapsto(-v,-\bar\mu)$ maps $D$ to itself, the oriented cell $(1,3,0,2)$ to $(2,0,3,1)$, preserves the $Q_j$ and changes the sign of the column $v_jP_j$, hence of $\Delta$.

(e) Let $p=F(x_0,\mu_0)$ with $x_0\in\R$ and $\mu_0\notin\R$. By (a) the fibre over $x_1=\Log p$ is $\{p,\sigma p\}$, with $\sigma p=F(x_0,\bar\mu_0)$, and both are fold points by (c), with the same image germ $H$ and opening to the same side, since $\Log\circ\sigma=\Log$. By properness the preimages of points close to $x_1$ lie close to $p$ or to $\sigma p$, so the points close to $x_1$ on the other side of $H$ are not in $\A(V)$, and $x_1\in\partial\A(V)$. Since the fibre contains only one $\sigma$-orbit of fold points, (G) holds. The fold points are dense in $C$, every real point being a limit of points with exactly one real parameter, and $\partial\A(V)$ is closed, so $\Log(C)\subset\partial\A(V)$; conversely every point over the boundary is critical. As $V$ is a Harnack surface by Theorem~\ref{n6:T:pentagram}, it is a simple Harnack surface; Theorem~\ref{H:T:criterion} applies as well, with no non separating point.

(f) By (b), $V\setminus C=F(U')$, and $U'$ is the disjoint union of the four connected sets $\kappa D$. By (a), $G$ is injective on $D$, and $J\neq0$ there, so $G|_D$ is a diffeomorphism onto an open subset $G(D)$ of $\A(V)$. Since $G\circ\kappa=G$, $\A(V)=G(D)\cup\Log(C)$, and $\Log(C)\subset\partial\A(V)$ by (e), so $G(D)=\operatorname{int}\A(V)$, which is diffeomorphic to $D\cong\R^4$; the same holds for each $\kappa D$. By Lemma~\ref{FT:L:jac}, $s(\lambda)s(\mu)J$ is invariant under $\mathcal K$, which gives the signs. The real structure is $\kappa_1\kappa_2$ in the parameters, and it maps $D$ to $\kappa_1\kappa_2D$, of the same sign; so $V^+$ and $V^-$ are each the union of two components exchanged by $\sigma$, each mapped diffeomorphically onto $\Omega$, and the coverings are trivial. The statement on $\Lambda$ is Theorem~\ref{H:T:simple}(a).

(g) $V\cong U$ is the product of two copies of $\C$ minus four points, so $\chi(V)=(-3)^2=9$, and $\R V$ is the product of two copies of $\R$ minus four points, a union of $25$ open squares, so $\chi(\R V)=\chi_c(\R V)=(-5)^2=25$. Proposition~\ref{H:P:quotient} gives $\chi(Q)=\frac12(9+25)=17$. By (b), $C$ is the union of $\{\lambda\in\R\}$ and $\{\mu\in\R\}$, each with $\chi_c=(-5)(-3)=15$, meeting along $\R V$, so $\chi_c(C)=15+15-25=5$; and $\chi(\operatorname{int}\A(V))=1$ by (f).

\end{proof}

Theorem~\ref{H:T:pentagram} proves both halves of Conjecture~\ref{FT:C:interior} for the pentagram products, although $\beta(V)=24$ by Theorem~\ref{H:T:betaHad}, so that the bound $\beta(V)\le7$ of Proposition~\ref{H:P:foldsoff} and Corollary~\ref{H:C:criterion} is far from necessary.

\subsection{Block products}\label{H:S:blocks}

In this section $V$ is a Hadamard product of real-rooted curves as in Section~\ref{FT:SS:setting}, in block position on both sides, with blocks of equal sizes, $\deg p_j=d$ and $\deg q_j=e$ for all $j$, and with the two block cycles of pentagram type; by Theorem~\ref{n7:T:classif} the parametrization $F\colon U\to V$ is birational, $\delta=1$, and by Theorem~\ref{T:bothblocks} $V$ is a Harnack surface, possibly singular. We write $R_j$, $S_j$ for the roots of $p_j$, $q_j$, $\hat R_j$, $\hat S_j$ for their convex hulls, which are pairwise disjoint compact intervals, and
$$A(\lambda)=\Bigl(\sum_{c\in R_j}\frac1{\lambda-c}\Bigr)_j,\qquad B(\mu)=\Bigl(\sum_{c\in S_j}\frac1{\mu-c}\Bigr)_j,$$
so that $d\log F_j=A_j\,d\lambda+B_j\,d\mu$. The difficulty pointed out in the first version of this section is that the kernel equations and the fibre equations involve sums of a function over the points of a block. The following observation removes it whenever the function has no pole in the hull of the block.

\begin{lemma}\label{H:L:meanvalue}
Let $\varphi$ be a real valued continuous function on a compact interval $I$ and $c_1,\dots,c_n\in I$. Then there is $\xi\in I$ with $\sum_{i=1}^n\varphi(c_i)=n\,\varphi(\xi)$.
\end{lemma}

\begin{proof}
The average $\frac1n\sum_i\varphi(c_i)$ lies between the minimum and the maximum of $\varphi$ on $I$, and $\varphi(I)$ is an interval by the intermediate value theorem.
\end{proof}

Lemma~\ref{H:L:pentkey} is stated for the class $\mathcal U$ of Section~\ref{H:S:pentagram}, which contains the logarithms of the positive rational functions which appear in the fibre equations below.

\begin{theorem}\label{H:T:blocks}
Let $V$ be as above.

\noindent(a) The Jacobian $J$ of $G=\Log\circ F$ does not vanish on $U'$, the set of parameters with two non real coordinates.

\noindent(b) At a parameter $(x,\mu)$ with $x$ real, $x\notin\bigcup_j\hat R_j$, and $\mu\notin\R$, the kernel of $dG$ is spanned by $\partial/\partial y$, $\partial_yJ\neq0$, and the point is a fold of $G$; symmetrically for $(\lambda,x')$ with $x'$ real, $x'\notin\bigcup_j\hat S_j$, $\lambda\notin\R$. If $d=1$, the first condition on $x$ is automatic.

\noindent(c) At a real parameter $(x,x')$ with $x\notin\bigcup_j\hat R_j$ and $x'\notin\bigcup_j\hat S_j$, $J=yy'K$ with $K(x,0,x',0)\neq0$, so the quadratic part of $J$ in the imaginary directions is indefinite and nondegenerate.

\noindent(d) Let $\zeta_0=(\lambda_0,\mu_0)$ and $\zeta=(\lambda,\mu)$ be parameters with $G(\zeta)=G(\zeta_0)$, none of whose four coordinates is a real number lying in one of the intervals $\hat R_j$, respectively $\hat S_j$. Then $\zeta\in\{\zeta_0,\kappa_1\zeta_0,\kappa_2\zeta_0,\kappa_1\kappa_2\zeta_0\}$.
\end{theorem}

\begin{proof}
(a) Let $\lambda,\mu\notin\R$ and $(h,k)\in\ker dG$, that is, $\operatorname{Re}(hA_j+kB_j)=0$ for all $j$. With $\varphi(t)=\operatorname{Re}\bigl(h/(\lambda-t)\bigr)$ and $\gamma(s)=\operatorname{Re}\bigl(k/(\mu-s)\bigr)$, continuous on $\RP^1$ and vanishing at $\infty$, this reads $\sum_{c\in R_j}\varphi(c)+\sum_{c\in S_j}\gamma(c)=0$. By Lemma~\ref{H:L:meanvalue} there are $\eta_j\in\hat R_j$ and $\xi_j\in\hat S_j$ with $d\varphi(\eta_j)+e\gamma(\xi_j)=0$. The intervals $\hat R_j$ are pairwise disjoint and appear on $\RP^1$, together with $\infty$, in the cyclic order of the first block cycle, so $\eta_0=\infty,\eta_1,\dots,\eta_4$ are in this cyclic order, and likewise for $\xi$; so $(\eta,\xi)$ is of pentagram type. As in the proof of Theorem~\ref{H:T:pentagram}(b), $d\varphi$ and $e\gamma$ are zero or in $\mathcal U$, so Lemma~\ref{H:L:pentkey} gives $\varphi\equiv0\equiv\gamma$, hence $h=k=0$.

(b) At $\lambda=x$ real, $A$ is real and the computation of the proof of Theorem~\ref{H:T:pentagram}(c) gives $\partial_yJ(x,0,\mu)=\det(A,A',\operatorname{Re}B,\operatorname{Im}B)$ with $A'=\bigl(-\sum_{c\in R_j}(x-c)^{-2}\bigr)_j$. A relation $rA+sA'+\operatorname{Re}(kB)=0$ reads $\sum_{c\in R_j}\psi(c)+\sum_{c\in S_j}\gamma(c)=0$ with $\psi(t)=r/(x-t)-s/(x-t)^2$, whose only pole $x$ lies outside the intervals $\hat R_j$; Lemma~\ref{H:L:meanvalue} on each $\hat R_j$ and $\hat S_j$ and Lemma~\ref{H:L:pentkey} give $r=s=0$ and $k=0$. So $\partial_yJ\neq0$, the critical set is $\{y=0\}$ near the point, and the kernel, which contains $\partial/\partial y$ because $\operatorname{Re}(iA)=0$, is spanned by it since the corank is one; it is transverse to $\{y=0\}$, which is the fold condition. If $d=1$, the intervals $\hat R_j=\{w_j\}$ are points, and $x\notin\{w_j\}$ for parameters in $U$.

(c) As in the proof of Theorem~\ref{H:T:pentagram}(c), $K(x,0,x',0)=\det(A,A',B,B')$, and a relation among these four real vectors is excluded by Lemmas~\ref{H:L:meanvalue} and~\ref{H:L:pentkey} applied to two functions of the type of $\psi$, whose poles $x$ and $x'$ are outside the hulls.

(d) The equality $G(\zeta)=G(\zeta_0)$ reads
$$\sum_{c\in R_j}\log\frac{|c-\lambda_0|^2}{|c-\lambda|^2}=\sum_{c\in S_j}\log\frac{|c-\mu|^2}{|c-\mu_0|^2},\qquad j=1,\dots,4.$$
Put $f(t)=|t-\lambda_0|^2/|t-\lambda|^2$ and $g(s)=|s-\mu|^2/|s-\mu_0|^2$, nonconstant or identically one, real rational of degree at most two, whose real zeros and poles are among the real coordinates of $\zeta_0$ and $\zeta$. By hypothesis $\log f$ is continuous on each $\hat R_j$ and $\log g$ on each $\hat S_j$, so Lemma~\ref{H:L:meanvalue} gives points $\eta_j\in\hat R_j$, $\xi_j\in\hat S_j$ with $d\log f(\eta_j)=e\log g(\xi_j)$. The functions $d\log f$ and $-e\log g$ are zero or belong to $\mathcal U$, with $\Theta=d\log$, respectively $-e\log$, and $I_\Theta=(0,\infty)$; they are defined at the points $\eta_j$, $\xi_j$ and at $\infty$, where they vanish, even when $f$ or $g$ has a real zero, since such a zero is a real coordinate of $\zeta_0$ or of $\zeta$ and lies outside the hulls by hypothesis. Lemma~\ref{H:L:pentkey} gives $f\equiv1$ and $g\equiv1$, hence $\lambda\in\{\lambda_0,\bar\lambda_0\}$ and $\mu\in\{\mu_0,\bar\mu_0\}$ as in the proof of Theorem~\ref{H:T:pentagram}(a).
\end{proof}

For line $\times$ blocks, $d=1$, the parameters left open by the mean value argument are those with a real coordinate between two roots of the same $q_j$; they are treated in Theorem~\ref{H:T:lineblocks}. For $d,e\ge2$ the following remark records what is needed.

\begin{remark}\label{H:R:blockcond}
Let $V$ be as in Section~\ref{FT:SS:setting} with $\delta=1$ and $|I|=B$, and suppose that the Jacobian $J$ of $G$ does not vanish on $U'$, that $\partial_yJ\neq0$ on $\{y=0\neq y'\}$, $\partial_{y'}J\neq0$ on $\{y'=0\neq y\}$ and $\partial_y\partial_{y'}J\neq0$ at the real parameters, and that the fibre of $G$ through every parameter with exactly one real coordinate consists of this parameter and its image under $\kappa_1\kappa_2$. Then the critical points of $G$ are the parameters with a real coordinate, those with exactly one real coordinate are folds whose images lie on $\partial\A(V)$, the real parameters are hyperbolic, the set of critical values of $G$ is $\partial\A(V)$, and $G$ maps each of the four sets $\kappa D$, $\kappa\in\mathcal K$, diffeomorphically onto $\operatorname{int}\A(V)$. Indeed, the first two hypotheses give, as in the proof of Theorem~\ref{H:T:pentagram}(c), that $J$ vanishes exactly to first order on the parameters with one real coordinate, with kernel transverse to the critical set, which gives folds; the third gives the hyperbolicity of the real parameters; the fourth replaces Theorem~\ref{H:T:pentagram}(a) at the folds and gives the boundary property as in (e) of that theorem. The last statement is Theorem~\ref{H:T:param}(b) together with the boundary property.
\end{remark}

\subsection{Hadamard products through their parametrization}\label{H:S:param}

Hadamard products of real-rooted curves may be singular: Section~\ref{n6:S:lineconic} exhibits a line $\times$ conic surface with a double point in the torus, and Section~\ref{SS:bothblocks} shows that the closure of a line $\times$ blocks surface with $e\ge2$ is never normal. The results of this appendix are stated for smooth surfaces, but most of them only use a proper real analytic map from a $4$-manifold to $\R^4$, and they apply to the parametrization $G=\Log\circ F\colon U\to\R^4$, which is proper by the proof of Theorem~\ref{FT:T:integral}. We call critical points, folds, separating points and fibres of $G$ the corresponding notions for this map, and we write $N_G(x)=\#G^{-1}(x)$. The real structure lifts to $\hat\sigma=\kappa_1\kappa_2$, $\hat\sigma(\lambda,\mu)=(\bar\lambda,\bar\mu)$, and $G\circ\kappa=G$ for $\kappa\in\mathcal K$.

\begin{theorem}\label{H:T:param}
Let $V$ be a Hadamard product of real-rooted curves as in Section~\ref{FT:SS:setting} with $\delta=1$ and $|I|=B$, so that $V$ is a Harnack surface by Theorem~\ref{T:bothblocks}, and suppose that $J\neq0$ on $U'$, which holds for blocks of equal sizes in pentagram position by Theorem~\ref{H:T:blocks}(a).

\noindent(a) Every regular value $x$ of $G$ in $\A(V)$ has $N_G(x)=4$, and $G^{-1}(x)$ is a single $\mathcal K$-orbit, with one point in each of the four sets $\kappa D$.

\noindent(b) $G$ maps each set $\kappa D$ diffeomorphically onto an open set $\Omega_G\subset\operatorname{int}\A(V)$, the same for the four sets, and $\Omega_G=\A(V)\setminus G(U\setminus U')$. So the critical values of $G$ in the interior of the amoeba form the closed null set $\operatorname{int}\A(V)\setminus\Omega_G$, and $\Omega_G$ is diffeomorphic to $\R^4$.

\noindent(c) Let $\zeta'$ be a fold of $G$ with $x'=G(\zeta')\in\operatorname{int}\A(V)$. Then the fibre $G^{-1}(x')$ contains a point $\zeta''\notin\mathcal K\zeta'$ of $U\setminus U'$ which is a limit of points of $D$ whose images lie on the side of the fold image of $\zeta'$ opposite to the side covered near $\zeta'$. If moreover $x'$ lies outside the null set of Lemma~\ref{H:L:boundarygeneric}, applied to $G$, then $\zeta''$ is a fold whose image germ coincides with that of $\zeta'$ and opens to the opposite side.
\end{theorem}

\begin{proof}
(a) The regular values of $G$ form an open set $R_G$ on which $N_G$ is locally constant. The singular locus of $V$ and the set where $F$ is not injective are contained in a proper subvariety, of real dimension at most two, whose image under $\Log$ is null; off this image $N_G=N_V$, and $N_V=4$ on $\Omega$ by Theorem~\ref{T:bothblocks}. Every component of $R_G\cap\A(V)$ is open, hence of positive measure, so $N_G=4$ on $R_G\cap\A(V)$. A parameter with a real coordinate is critical, because then $A$ or $B$ is a real vector of the logarithmic tangent plane; so the points of a regular fibre lie in $U'$, on which $\mathcal K$ acts freely, and the fibre, which is $\mathcal K$-invariant, is one orbit.

(b) By (a), $G$ is injective on $D$ over the regular values; as $J\neq0$ on $D$, $G|_D$ is a local diffeomorphism, and if two points of $D$ had the same image, a neighbourhood of this image would consist of values with two preimages in $D$, among which there are regular values, since $G(U\setminus U')$ is the image of a set of dimension three and is null. So $G|_D$ is a diffeomorphism onto the open set $\Omega_G=G(D)$, and $\Omega_G=G(\kappa D)$ since $G\circ\kappa=G$. Let $\zeta\in D$ and $\zeta'\in U\setminus U'$ with $G(\zeta)=G(\zeta')=x$. A neighbourhood $W$ of $\zeta$ in $D$ is mapped onto a neighbourhood of $x$, and every neighbourhood of $\zeta'$ contains points of $D$, as $\zeta'$ lies in the closure of each $\kappa D$; so there are points of $D$ close to $\zeta'$, outside $W$, with images in $G(W)$, and among them points with regular images, which then have two preimages in $D$, a contradiction. Hence $\Omega_G\cap G(U\setminus U')=\emptyset$; since $\A(V)=G(U)=G(D)\cup G(U\setminus U')$, we get $\Omega_G=\A(V)\setminus G(U\setminus U')$, and as $\Omega_G$ is open, $\Omega_G\subset\operatorname{int}\A(V)$.

(c) Near the fold $\zeta'$, say with $\lambda$ real, the critical set is $\{y=0\}$ and $G$ maps both half spaces $\{y>0\}$ and $\{y<0\}$ diffeomorphically onto the same side $O_+$ of the fold image $H$; one of them is contained in $D$ or in $\kappa_2D$, and after applying $\kappa_2$ we may assume $\zeta'\in\overline D$ with $D$ on the side $y>0$. Since $x'$ is interior, the points of the other side $O_-$ close to $x'$ belong to $\A(V)$, and those which are regular values of $G$, which have full measure, belong to $\Omega_G$ by (b). Let $y_n\to x'$ be such points and $\zeta_n\in D$ their preimages. By properness a subsequence converges to a point $\zeta''$ of the fibre over $x'$, which lies in $\overline D\cap U$, and not in $D$, since $x'\in G(U\setminus U')$ is not in $\Omega_G$. The points of $D$ close to $\zeta'$ are mapped to $O_+$, so $\zeta''$ is not close to $\zeta'$; and $\zeta''\notin\mathcal K\zeta'$, because the points of $D$ close to $\kappa\zeta'$, $\kappa\neq\mathrm{id}$, are mapped, by $G\circ\kappa=G$, to the images of points of $\kappa^{-1}D$ close to $\zeta'$, which also lie in $O_+$. If $x'$ avoids the null set of Lemma~\ref{H:L:boundarygeneric}, whose proof applies to $G$, then all critical points of the fibre are folds with the same image germ $H$, so $\zeta''$ is such a fold, and as it is a limit of points of $D$ with images in $O_-$, it opens to $O_-$.

\end{proof}

For the real double point of the line $\times$ conic surface of Section~\ref{n6:S:lineconic}, $\zeta_1=(\frac{33}{10}i,\frac{11}5i)\in D$ and $\hat\sigma\zeta_1$ have the same real image, the real structure exchanges the two transverse branches, $J(\zeta_1)\neq0$, and $x_*=G(\zeta_1)$ is a regular interior value with $N_G(x_*)=4$ but $N_V(x_*)=3$. This is why the parametrization, on which $\hat\sigma$ acts freely off the real parameters, is the right object for singular Hadamard products.

\subsection{The number $\beta$ for Hadamard products}\label{H:S:betaHad}

\begin{theorem}\label{H:T:betaHad}
Let $V$ be as in Section~\ref{FT:SS:setting}, with $p_j$ of degree $d_j$ and $q_j$ of degree $e_j$, and let $T=\sum\omega_{jk|lm}$ be the sum of the six weights of Section~\ref{SS:unequal}. Then
$$\delta^2\beta(V)=4T .$$
In particular $\beta(V)=4T\ge24$ when $\delta=1$, and Proposition~\ref{H:P:foldsoff} never applies to these surfaces. For two real lines, $T=6$, and $\beta=24$ off the affine locus, while $\beta=6$ for the real planes, for which $\delta=2$; for the line $\times$ conic surfaces $\beta=96$, and for products of blocks of sizes $d$ and $e$ in every position, $\beta=24d^2e^2/\delta^2$.
\end{theorem}

\begin{proof}
Since $V$ is real, $\overline V^{-1}=V^{-1}$, and the points of $V\cap uV^{-1}$ are the points $F(\lambda,\mu)$ with $u_j/F_j(\lambda,\mu)=F_j(\lambda',\mu')$, that is, the images of the solutions of the system
$$P_j(\lambda,\mu,\lambda',\mu')=p_j(\lambda)q_j(\mu)p_j(\lambda')q_j(\mu')=u_j,\qquad j=1,\dots,4,\eqno(\diamond)$$
in $U\times U$. Translating each of the four variables by a generic real constant we may assume that $0$ is not a root of any $p_j$ or $q_j$, so that the four factors have nonzero constant terms and the Newton polytope of $P_j-u_j$ is the box $\mathcal B_j=[0,d_j]\times[0,e_j]\times[0,d_j]\times[0,e_j]$; a solution has no vanishing coordinate after a further generic translation, since there are finitely many solutions for generic $u$, as we show now.

We check that for $u$ outside a proper Zariski closed set the system has no root at infinity in the sense of Bernstein. Let $\xi\in\R^4\setminus0$. The initial form of a product is the product of the initial forms, and the initial form of a univariate polynomial with nonzero constant term for a nonzero weight is a monomial, while for the weight zero it is the polynomial itself. Suppose first that some coordinate of $\xi$ is negative. Then the minimal weight on the support of $P_j$ is negative, smaller than the weight $0$ of the constant $u_j$, so $\inn_\xi(P_j-u_j)$ is the product of the four initial forms of the factors, and it vanishes at a point of the torus only if one of the factors in a variable of weight zero vanishes there. At most three variables have weight zero, and a given variable can annihilate the factors of at most one index $j$, because the roots of $p_1,\dots,p_4$ are pairwise distinct, and so are those of $q_1,\dots,q_4$; so the four initial forms have no common zero in the torus. Suppose now that $\xi\ge0$ coordinatewise. Then the minimal weight $0$ is attained by $u_j$ and by the monomials in the variables of weight zero, and $\inn_\xi(P_j-u_j)=c_j\prod_{\text{weight zero}}(\text{factors})-u_j$, with $c_j\neq0$ the product of the constant terms of the other factors. The map from the torus of the $m\le3$ variables of weight zero to $\C^4$ given by the four products $c_j\prod(\text{factors})$ has an image of dimension at most three, so for $u$ outside the closure of the union of these finitely many images the initial system has no root. By Bernstein's Theorem~B \cite{Be}, for such $u$ all roots of $(\diamond)$ in the torus are isolated and their number, counted with multiplicity, is the mixed volume $\MV(\mathcal B_1,\dots,\mathcal B_4)$.

For boxes $\mathcal B_j=\prod_k[0,a_{jk}]$ the volume of $\sum_jt_j\mathcal B_j$ is $\prod_k\sum_jt_ja_{jk}$, so the mixed volume, the coefficient of $t_1t_2t_3t_4$, is the permanent of the matrix $(a_{jk})$, with rows $(d_j,e_j,d_j,e_j)$; this is the multihomogeneous B\'ezout number, see \cite[Chapter~IV]{Sh} and \cite{MS87}. A permutation contributing to the permanent sends the two columns $d$ to a pair of rows $\{j,k\}$ and the two columns $e$ to the complementary pair $\{l,m\}$, in $2\cdot2$ ways, so the permanent is $4\sum d_jd_ke_le_m=4T$.

Finally, for $u$ outside a proper Zariski closed set the $\beta(V)$ points of $V\cap uV^{-1}$ are transverse (Lemma~\ref{H:L:beta}) and avoid the images of the set over which $F$ does not have exactly $\delta$ preimages and of its image under $z\mapsto u/z$, a set of dimension at most three; then each of them gives exactly $\delta^2$ solutions of $(\diamond)$, all simple. So $\delta^2\beta(V)=4T$. For lines $T=6$; for equal degrees $T=6d^2e^2$; the plane case is the affine locus, where $\delta=2$ by Proposition~\ref{n5:P:rank}, and the line $\times$ conic case has $d=1$, $e=2$ and $\delta=1$ by Lemma~\ref{n6:L:delta}.
\end{proof}

Since $\beta(V)\ge24$ for these surfaces, the bound $\beta(V)\le7$ of Proposition~\ref{H:P:foldsoff} is never available for them.

\subsection{Line $\times$ blocks: the parameters inside the hulls}\label{H:S:lineblocks}

In this section $V$ is a Hadamard product of four real lines $p_j(\lambda)=\lambda-w_j$ with real-rooted polynomials $q_j$ of the same degree $e\ge2$ in block position of pentagram type, for instance a line $\times$ conic surface. We treat the parameters with a real coordinate between two roots of the same $q_j$, left open in Theorem~\ref{H:T:blocks}. The arcs argument needs only that the superlevel sets of the sequence of block averages be cyclically consecutive, and this holds as soon as the function is unimodal in a suitable affine chart.

We say that a real valued function $\vartheta$ defined on a subset $X$ of an open interval of $\R$ is quasi-convex if every set $\{x\in X:\vartheta(x)\le t\}$ and every set $\{x\in X:\vartheta(x)<t\}$ is the trace on $X$ of an interval, and quasi-concave if $-\vartheta$ is quasi-convex. A monotone function is both.

\begin{lemma}\label{H:L:sites}
Let $\omega\in\RP^1$ and let $u$ be an affine coordinate on $\RP^1\setminus\{\omega\}$. Let $E_0,\dots,E_m$ be nonempty finite subsets of $\RP^1$, the sites, whose convex hulls, the smallest closed arcs containing them which contain no point of another site, are pairwise disjoint, labelled in their cyclic order on $\RP^1$. Let $\vartheta$ be a real function on $X=\bigcup_kE_k$ whose restriction to $X\setminus\{\omega\}$ is quasi-convex in the coordinate $u$, and, if $\omega\in X$, with $\vartheta(\omega)\ge\vartheta(x)$ for all $x\in X$. Let $d_k$ be the average of $\vartheta$ over $E_k$. Then for every $t$ the sets $\{k:d_k\le t\}$, $\{k:d_k<t\}$, $\{k:d_k\ge t\}$ and $\{k:d_k>t\}$ are cyclically consecutive.
\end{lemma}

\begin{proof}
It suffices to treat $\{k:d_k\le t\}$ and $\{k:d_k<t\}$, since the complement of a cyclically consecutive set is cyclically consecutive. We treat the first; the second is the same with strict inequalities. Let $S=\{x\in X\setminus\{\omega\}:\vartheta(x)\le t\}$, the trace of an interval $I$ of $\R_u$. At most one hull contains $\omega$; call this site, if it exists, the outer site $E_{\mathrm{out}}$. The hulls of the other sites do not contain $\omega$, so in the coordinate $u$ they are compact intervals, pairwise disjoint and ordered from left to right in their cyclic order, the outer site being cyclically adjacent to the first and to the last of them; the points of $E_{\mathrm{out}}$ other than $\omega$ lie in $\R_u$ outside the hulls of all the other sites. Let $K$ be the set of non outer sites with $d_k\le t$. If $d_k\le t$, some point of $E_k$ has $\vartheta\le t$, so it lies in $I$ or is $\omega$; for a non outer site it lies in $I$. Suppose $k_1<k_2<k_3$ are non outer sites, in the left to right order, with $k_1,k_3\in K$ and $k_2\notin K$. Then $I$ contains a point of $E_{k_1}$ and a point of $E_{k_3}$, hence the whole hull of $E_{k_2}$, which lies between them, and $d_{k_2}\le t$, a contradiction. So $K$ is a set of consecutive non outer sites. If there is no outer site, or if $d_{\mathrm{out}}>t$, the set $\{k:d_k\le t\}$ is $K$, cyclically consecutive. If $d_{\mathrm{out}}\le t$, some point $q\in E_{\mathrm{out}}$ has $\vartheta(q)\le t$. If $q=\omega$, then $\vartheta\le t$ on all of $X$, every $d_k\le t$, and the set is everything. Otherwise $q\in I$, and $q$ lies to the right, say, of all the non outer hulls. If $K$ is nonempty, $I$ contains a point of some $E_k$, $k\in K$, and $q$, hence all the hulls between them, in particular the last non outer site, which therefore belongs to $K$; so $K$ is a final segment, and $K\cup\{\mathrm{out}\}$ is cyclically consecutive, the outer site being adjacent to the last one. If $K$ is empty, the set is $\{\mathrm{out}\}$.
\end{proof}

\begin{lemma}\label{H:L:siteschart}
Let $\vartheta$ be one of the following functions on $\RP^1$, evaluated on a finite set $X$ avoiding its poles and zeros where it takes infinite values. Then there is $\omega$ such that $\vartheta$ or $-\vartheta$ satisfies the hypothesis of Lemma~\ref{H:L:sites}.

\noindent(i) $\vartheta=\Theta\circ\vartheta_0$, where $\vartheta_0$ is a real rational function of degree at most two without real pole and $\Theta$ is strictly increasing.

\noindent(ii) $\vartheta(t)=r/(x'-t)-s/(x'-t)^2$ with $x'\in\R$ and $r,s\in\R$.

\noindent(iii) $\vartheta=\log g$ with $g(s)=|s-\mu|^2/|s-\mu_0|^2$, $\mu\neq\mu_0$, where $\mu_0$ is real, or where $\mu$ is real, or where neither is real.
\end{lemma}

\begin{proof}
(i) If $\vartheta_0$ is constant there is nothing to prove. Otherwise, by the proof of Lemma~\ref{H:L:arcfun}, $\vartheta_0$ has exactly one local maximum and one local minimum on the circle and is strictly monotone on the two arcs between them. Take for $\omega$ the point of maximum and for $u$ an affine coordinate on its complement; then $\vartheta_0$ decreases and then increases in $u$, so its sublevel sets are intervals, and $\vartheta(\omega)$ is the largest value. (ii) Put $\omega=x'$ and $u=1/(x'-t)$, so that $\vartheta=ru-su^2$, a polynomial of degree at most two in $u$, which is quasi-convex if $s\le0$ and quasi-concave if $s\ge0$. (iii) If $\mu_0$ is real, put $\omega=\mu_0$ and $u=1/(\mu_0-s)$; then $s-\mu=((\mu_0-\mu)u-1)/u$ and $s-\mu_0=-1/u$, so $g=|(\mu_0-\mu)u-1|^2$, a quadratic polynomial in $u$ with positive leading coefficient $|\mu_0-\mu|^2$, hence convex, and $\log g$ is quasi-convex. If $\mu$ is real and $\mu_0$ is not, put $\omega=\mu$; the same computation gives $g=1/|(\mu-\mu_0)u-1|^2$, so $\log g$ is quasi-concave. If neither is real, $g$ is of the type (i) with $\Theta=\log$.
\end{proof}

\begin{lemma}\label{H:L:siteszero}
Let $\vartheta$ be as in Lemma~\ref{H:L:siteschart}, not identically zero, with $\vartheta(\infty)=0$ and with at most one zero on $\R$. Let $S_1,\dots,S_4$ be the four blocks, sets of $e\ge2$ points of $\R$ with pairwise disjoint hulls, at which $\vartheta$ is finite. Then the averages of $\vartheta$ over $S_1,\dots,S_4$ are not all zero.
\end{lemma}

\begin{proof}
Suppose they all vanish. Each block has at least two points, at most one of which is a zero of $\vartheta$, so each block contains a point where $\vartheta<0$ and a point where $\vartheta>0$. Replacing $\vartheta$ by $-\vartheta$ if necessary, let $\omega$ and $u$ be as in Lemma~\ref{H:L:siteschart}, with $\vartheta$ quasi-convex in $u$. The set $\{\vartheta<0\}$ is the trace of an interval $I$ of $\R_u$, and $\omega$, where $\vartheta$ is maximal or infinite, is not in it. At most one block hull contains $\omega$; the other three or four hulls are disjoint compact intervals of $\R_u$, and $I$ meets the first and the last of them, so it contains the hull of a block between them, on which $\vartheta<0$ everywhere, and the average there is negative, a contradiction.
\end{proof}

\begin{theorem}\label{H:T:lineblocks}
Let $V$ be a Hadamard product of four real lines and of real-rooted polynomials $q_j$ of the same degree $e\ge2$, in block position of pentagram type.

\noindent(a) For all $\zeta,\zeta_0\in U$, $G(\zeta)=G(\zeta_0)$ if and only if $\zeta\in\mathcal K\zeta_0$. In particular every fibre of $\Log|_V$ has at most four points.

\noindent(b) $J\neq0$ on $U'$, every parameter with exactly one real coordinate is a fold of $G$, and every real parameter is a hyperbolic point of $G$, at which $J=yy'K$ with $K\neq0$.

\noindent(c) $G$ has no fold collision; its set of critical values is $\partial\A(V)$, and $G$ maps each of the four sets $\kappa D$ diffeomorphically onto $\operatorname{int}\A(V)$, which is diffeomorphic to $\R^4$.

\noindent(d) $F$ is an immersion on $U$. If $e=2$, two distinct parameters have the same image under $F$ only if they are $\zeta$ and $\hat\sigma\zeta$ with $\zeta\in U'$ and $F(\zeta)$ real; so the singular points of $V$ in the torus are real double points, mapped into $\operatorname{int}\A(V)$.

\noindent(e) If $e=2$, Conjecture~\ref{FT:C:interior} holds for $V$: every fibre of $\Log|_V$ has at most four points, and every point of $\Log(\Crit\cup\Sing V)$ in the interior of the amoeba is the image of a real point.
\end{theorem}

\begin{proof}
(a) Let $\zeta_0=(\lambda_0,\mu_0)$ and $\zeta=(\lambda,\mu)$ with $G(\zeta)=G(\zeta_0)$, that is,
$$\log f(w_j)=\sum_{c\in S_j}\log g(c),\qquad f(t)=\frac{|t-\lambda_0|^2}{|t-\lambda|^2},\quad g(s)=\frac{|s-\mu|^2}{|s-\mu_0|^2},\qquad j=1,\dots,4,$$
where $S_j$ is the set of roots of $q_j$. The function $f$ is real rational of degree at most two, with at most one real pole; if it is not identically one, the function $\log f$ belongs to $\mathcal U$ with $\Theta=\log$ and is defined at the points $w_j$, which are not real coordinates of $\zeta_0$ or $\zeta$ since these lie in $U$, and the sequence $c_j=\log f(w_j)$, $j=0,\dots,4$, $w_0=\infty$, $c_0=0$, takes no value three times and its superlevel sets are arcs of the cycle $C$ of the $w_j$, by Lemma~\ref{H:L:arcfun}, $\log$ being increasing. The sequence $d_j=\frac1e\sum_{c\in S_j}\log g(c)$, $d_0=\log g(\infty)=0$, is the sequence of averages of $\vartheta=\log g$ over the sites $S_1,\dots,S_4$ and $\{\infty\}$, whose hulls are pairwise disjoint and appear in the order of the cycle $C'$ of the blocks; by Lemmas~\ref{H:L:siteschart}(iii) and~\ref{H:L:sites} its superlevel sets are cyclically consecutive. As $c_j=e\,d_j$, Lemma~\ref{n6:L:arcs} shows that $(c_j)$ is constant, hence zero; then $f=1$ at five points, so $f\equiv1$, and $\lambda\in\{\lambda_0,\bar\lambda_0\}$ as in the proof of Theorem~\ref{H:T:pentagram}(a). If $f\equiv1$ from the start, the same conclusion holds. Then all the averages $d_j$ vanish, and $\log g$ has at most one zero on $\R$, the point equidistant from $\mu$ and $\mu_0$, unless $\mu\in\{\mu_0,\bar\mu_0\}$; by Lemma~\ref{H:L:siteszero}, $\log g\equiv0$, that is $\mu\in\{\mu_0,\bar\mu_0\}$. The converse is clear. Since $F$ is onto $V$, the fibres of $\Log|_V$ are the images of the fibres of $G$, which have at most four points.

(b) The first statement is Theorem~\ref{H:T:blocks}(a), and the folds with $\lambda$ real are Theorem~\ref{H:T:blocks}(b). Let $\lambda\notin\R$ and $\mu=x'$ real. Then $B(x')$ is real, $\partial/\partial y'$ lies in the kernel of $dG$, and as in the proof of Theorem~\ref{H:T:pentagram}(c), $\partial_{y'}J=\det(\operatorname{Re}A,\operatorname{Im}A,B,B')$ with $B'=\bigl(-\sum_{c\in S_j}(x'-c)^{-2}\bigr)_j$. A relation $\operatorname{Re}(hA_j)+rB_j+sB'_j=0$, $j=1,\dots,4$, reads $\varphi(w_j)+\sum_{c\in S_j}\psi(c)=0$ with $\varphi(t)=\operatorname{Re}\bigl(h/(\lambda-t)\bigr)$ and $\psi(t)=r/(x'-t)-s/(x'-t)^2$, both vanishing at $\infty$. If $\varphi$ is not identically zero, the sequence $\varphi(w_j)$ takes no value three times and has superlevel sets which are arcs of $C$ (Lemma~\ref{H:L:arcfun}); the sequence of the averages of $\psi$ over the sites $S_j$ and $\{\infty\}$ has cyclically consecutive superlevel and sublevel sets along $C'$, by Lemmas~\ref{H:L:siteschart}(ii) and~\ref{H:L:sites}, whatever the position of the pole $x'$; and $\varphi(w_j)=-e\cdot(\text{average of }\psi\text{ over }S_j)$. Lemma~\ref{n6:L:arcs} gives a contradiction, as in (a). So $\varphi\equiv0$, which means $h=0$ since $\lambda\notin\R$, and then all the averages of $\psi$ vanish. The function $\psi$, whose numerator $r(x'-t)-s$ is affine, has at most one zero on $\R$ unless $r=s=0$; Lemma~\ref{H:L:siteszero} gives $r=s=0$. So $\partial_{y'}J\neq0$, and the point is a fold, as in the proof of Theorem~\ref{H:T:blocks}(b). At a real parameter $(x,x')$, $J$ is odd in $y$ and in $y'$, so $J=yy'K$ with $K(x,0,x',0)=\det(A,A',B,B')$, $A'=(-(x-w_j)^{-2})_j$, and a relation among these vectors reads $\psi_1(w_j)+\sum_{c\in S_j}\psi_2(c)=0$ with $\psi_1$ of the type (ii) with pole $x$ and $\psi_2$ of the type (ii) with pole $x'$; the same argument gives $K\neq0$, and the quadratic part $K\,yy'$ is indefinite and nondegenerate.

(c) Let $\zeta_0$ be a fold, say $\zeta_0=(x,\mu_0)$ with $x$ real. By (a) the fibre of $G$ through $\zeta_0$ is $\mathcal K\zeta_0=\{\zeta_0,\kappa_2\zeta_0\}$, two folds with the same image germ, opening to the same side because $G\circ\kappa_2=G$. By properness the preimages of points close to $G(\zeta_0)$ lie close to these two points, so the points on the other side are not in $\A(V)$, and $G(\zeta_0)\in\partial\A(V)$; the same holds for folds with $\mu$ real. A fold collision would require two folds in different $\mathcal K$-orbits with the same image, which (a) excludes. By (b) every parameter with a real coordinate is a fold or a limit of folds, so all critical values lie on $\partial\A(V)$, and since every point over the boundary is critical, the set of critical values is $\partial\A(V)$. By Theorem~\ref{H:T:param}(b), $G$ maps each $\kappa D$ diffeomorphically onto $\Omega_G=\A(V)\setminus G(U\setminus U')$, which contains $\operatorname{int}\A(V)$ and is contained in it, and $D\cong\R^4$.

(d) The differential of $F$ is injective at $\zeta$ if and only if $A$ and $B$ are linearly independent. On $U'$ a relation $B=cA$ would give $\det(A,\bar A,B,\bar B)=0$, that is $J=0$; at a parameter with $\lambda$ real it would give $\partial_yJ=\det(A,A',\operatorname{Re}B,\operatorname{Im}B)=0$, at one with $\mu$ real $\partial_{y'}J=0$, and at a real parameter $K=0$; all are excluded by (b). If $F(\zeta_1)=F(\zeta_2)$ with $\zeta_1\neq\zeta_2$, then $G(\zeta_1)=G(\zeta_2)$, so $\zeta_2=\kappa\zeta_1$ with $\kappa\neq\mathrm{id}$ and $\kappa\zeta_1\neq\zeta_1$. For $\kappa=\kappa_1$ this means $\bar\lambda-w_j=\lambda-w_j$, impossible for $\lambda\notin\R$. For $\kappa=\kappa_2$ it means that $q_j(\bar\mu)=q_j(\mu)$, that is $q_j(\mu)\in\R$, for all $j$, with $\mu\notin\R$; for $e=2$, writing $q_j(\mu)=(\mu-m_j)^2-r_j^2$ with $m_j$ the midpoint of the roots, $\operatorname{Im}q_j(\mu)=2\operatorname{Im}\mu\,(\operatorname{Re}\mu-m_j)$, so $\operatorname{Re}\mu=m_j$ for all $j$, impossible since the blocks are disjoint. For $\kappa=\kappa_1\kappa_2=\hat\sigma$, $F(\hat\sigma\zeta_1)=\overline{F(\zeta_1)}$, so $F(\zeta_1)$ is real, and $\zeta_1\in U'$ since otherwise $\hat\sigma\zeta_1$ would equal $\kappa_1\zeta_1$ or $\kappa_2\zeta_1$, already excluded, or $\zeta_1$. As $F$ is an immersion and proper onto $V$, the singular points of $V$ in the torus are among the multiple points, which are these real double points; their images are $G(\zeta_1)$ with $\zeta_1\in U'$, interior by (c).

(e) A smooth point of $V$ with a single preimage $\zeta$ is critical for $\Log|_V$ exactly when $\zeta$ is critical for $G$, since $F$ is an immersion, and its image lies on $\partial\A(V)$ by (c). The interior points of $\Log(\Crit\cup\Sing V)$ are therefore images of the real double points of (d).
\end{proof}

For the example of Section~\ref{n6:S:lineconic} the real double point is a point of the type (d). For $e\ge3$ part (d) leaves open a non real $\mu$ at which all $q_j(\mu)$ are real; then $V$ would be singular along the curve $F(\C\times\{\mu\})$.

\subsection{Blocks of unequal sizes}\label{H:S:unequalblocks}

Suppose now that $\deg p_j=d_j$ and $\deg q_j=e_j$ vary with $j$. The kernel equations of $dG$ at a parameter of $U'$ become $\sum_{c\in R_j}\varphi(c)+\sum_{c\in S_j}\gamma(c)=0$, and Lemma~\ref{H:L:meanvalue} turns them into $d_j\varphi(\eta_j)+e_j\gamma(\xi_j)=0$; the fibre equations become $d_j\log f(\eta_j)=e_j\log g(\xi_j)$. The weights can be absorbed exactly when the slopes $s_j=d_j/e_j$ do not depend on $j$.

\begin{proposition}\label{H:P:proportional}
Suppose that $d_j=s\,e_j$ for a constant $s>0$, the blocks being in block position of pentagram type on both sides. Then all six weights $\omega_{jk|lm}=d_jd_ke_le_m=s^2e_1e_2e_3e_4$ are equal, $|I|=B=4s^2e_1e_2e_3e_4$, $V$ is a Harnack surface, and the statements (a) to (d) of Theorem~\ref{H:T:blocks} hold, with the same proofs and with $s\varphi$ and $\gamma$, respectively $s\log f$ and $\log g$, in place of $d\varphi$ and $e\gamma$, respectively $d\log f$ and $e\log g$.
\end{proposition}

\begin{proof}
All six weights are equal to $\omega=s^2e_1e_2e_3e_4$, so $T=6\omega$ and $\omega_{\min}=\omega$. By Proposition~\ref{P:unequalI} and Theorem~\ref{T:unequalB}, every pentagram arrangement has $|I|=T-2\omega=4\omega=B$, and Theorem~\ref{T:bothblocks} applies. In the proofs of Theorem~\ref{H:T:blocks}, dividing the equation $d_j\varphi(\eta_j)+e_j\gamma(\xi_j)=0$ by $e_j$ gives $s\varphi(\eta_j)+\gamma(\xi_j)=0$, with the same function $s\varphi$ for all $j$, and Lemma~\ref{H:L:pentkey} applies; the same holds for the other equations.
\end{proof}

When the slopes are not all equal, the equations $s_j\varphi(\eta_j)+\gamma(\xi_j)=0$ involve four different functions and Lemma~\ref{n6:L:arcs} no longer applies; whether $J\neq0$ on $U'$ then holds is open.

{\footnotesize\setlength{\itemsep}{0pt}}

\end{document}